\documentclass[11pt, reqno]{article}

\usepackage[utf8]{inputenc}
\usepackage[T1]{fontenc}

\usepackage{setspace}
\usepackage[margin=1in]{geometry}
\usepackage{parskip}
\usepackage[sc]{mathpazo}
\usepackage[T1]{eulervm}
\usepackage[scaled]{helvet}

\usepackage{amsmath,amsthm, amssymb, amsfonts, mathtools}
\usepackage{tikz}
\usetikzlibrary{decorations.pathreplacing}
\usepackage[hidelinks]{hyperref}

\theoremstyle{plain}
\newtheorem{theorem}{Theorem}
\newtheorem{lemma}[theorem]{Lemma}
\newtheorem{proposition}[theorem]{Proposition}
\newtheorem{corollary}[theorem]{Corollary}

\newtheorem{conjecture}[theorem]{Conjecture}

\theoremstyle{definition}
\newtheorem{definition}[theorem]{Definition}

\newtheorem*{remark*}{Remark}

\newcommand{\R}{\mathbb{R}}
\newcommand{\Z}{\mathbb{Z}}
\newcommand{\E}{\mathbb{E}}
\newcommand{\PP}{\mathbb{P}}
\newcommand{\Var}{\operatorname{Var}}
\newcommand{\cL}{\mathcal{L}}
\newcommand{\cK}{\mathcal{K}}
\newcommand{\cD}{\mathcal{D}}
\newcommand{\cO}{\mathcal{O}}
\newcommand{\cG}{\mathcal{G}}
\newcommand{\cF}{\mathcal{F}}
\newcommand{\cA}{\mathcal{A}}
\newcommand{\cB}{\mathcal{B}}
\newcommand{\cP}{\mathcal{P}}
\newcommand{\fA}{\mathfrak{A}}

\newcommand{\bx}{\mathbf{x}}
\newcommand{\by}{\mathbf{y}}
\newcommand{\bz}{\mathbf{z}}
\newcommand{\osc}{\operatorname{osc}}
\newcommand{\GT}{\mathrm{GT}}
\newcommand{\eqd}{\overset{d}{=}}
\newcommand{\cW}{\mathcal{W}}

\newcommand{\fB}{\mathfrak{B}}
\newcommand{\fh}{\mathfrak{h}}
\newcommand{\bu}{\mathbf{u}}
\newcommand{\bv}{\mathbf{v}}

\title{The KPZ fixed point determines the directed landscape}
\author{Mustazee Rahman\thanks{\textsc{Department of Mathematical Sciences, Durham University}. \textit{Email}: \texttt{mustazee@gmail.com}}}
\date{}

\begin{document}
\maketitle

\begin{abstract}
\noindent The KPZ fixed point is obtained from the directed landscape $\mathcal L$ by a variational formula,
which couples all initial conditions through $\mathcal L$. We show that the formula can be inverted for certain initial conditions.
We prove that the directed landscape on the upper half-plane is a measurable function of the KPZ fixed point started from the narrow wedge,
namely $\mathcal L(0,0;x,t)$, and on any time strip it is determined by the increments of this function over the strip.
The same holds for the KPZ fixed point started from an independent two-sided Brownian motion.
On the whole plane, a single Busemann function measurably determines $\mathcal L$.
The proofs rest on a result of independent interest: the time-indexed Airy line ensemble at a given time is a measurable function
of the history of its top line.
\end{abstract}

\section{Introduction}
The directed landscape $$\mathcal{L}: \mathbb{R}^4_{\uparrow} \to \mathbb{R}$$
is a random continuous function defined over $\mathbb{R}^4_{\uparrow} = \{(x,s;y,t) \in \mathbb{R}^4: s < t\}$.
It is constructed in \cite{DOV}; see Definition~1.4 there.
The directed landscape is a random directed metric, and it is conjectured to be the scaling limit
of all ``metric-like'' models in the KPZ universality class.

The KPZ fixed point $$\mathfrak{h}(x,t): \R \times (0,\infty) \to \R$$ introduced in \cite{MQR}, is a Markov process on height functions $h: \R \to \R$ that describes the
scaling limit of growing interfaces in the KPZ universality class. Given an initial height function $h_0$, the evolution
of the KPZ fixed point starting from $h_0$ is described, as a process, according to
\begin{equation} \label{eqn:variationalrepresentation}
    \mathfrak{h}(x,t;h_0) = \sup_{y \in \R}\, \big[ h_0(y) + \cL(y,0;x,t)\big], \qquad x \in \R, t > 0.
\end{equation}
This is proven in \cite{DV21, NQR}. The variational representation \eqref{eqn:variationalrepresentation} couples
the evolution of the KPZ fixed point simultaneously for all initial conditions through a common noise given by $\mathcal{L}$.

It raises a natural question: given an $h_0$, can one invert \eqref{eqn:variationalrepresentation} to recover $\cL$ in terms of $\mathfrak{h}(x,t;h_0)$?

For certain models that converge to the KPZ fixed point, the answer is immediate. In lattice last passage percolation,
if $G(v)$ is the passage time from the origin to the site $v$, the weight at $v$ equals $G(v) - \max\{G(v-e_1), G(v-e_2)\}$.
So $G$ determines the random environment and hence all point-to-point last passage values.
This does not survive in the limit. There are no weights to solve for,
and the driving noise of any approximating model becomes independent of $\cL$ \cite{HP}.
If a single $\fh$ determines $\cL$, it must do so for a different reason.

We address this question with two results and a conjecture.
We will prove that if $h_0$ is the narrow wedge function or a two-sided Brownian motion (independent of $\cL$), then the answer is affirmative.
We will show that a single Busemann function $W$ of the directed landscape, which is a so-called eternal solution of the KPZ fixed point,
determines $\cL$ on the whole plane. Then we will state a conjecture, the local reconstruction conjecture, whose resolution should answer the question
in the affirmative for any (non-degenerate, deterministic) initial condition; see Section \ref{sec:locality}.

\subsection{The narrow wedge determines the landscape}
The narrow wedge initial condition is given by $h_{nw}(0)=0$ and $h_{nw}(x)=-\infty$ if $x \neq 0$.
So according to \eqref{eqn:variationalrepresentation}, the KPZ fixed point starting from it is
$$\mathfrak{h}^{nw}(x,t) = \mathfrak{h}(x,t;h_{nw}) = \cL(0,0;x,t).$$
We prove that knowledge of $\mathfrak{h}^{nw}$ alone is enough to recover $\cL$ on the
upper half-plane $\mathbb{H}^2_{\uparrow} = \{(x,s;y,t) \in \R^4: 0 \leq s < t \}$.

For the rest of the article, all generated $\sigma$-fields are understood to be completed by including all null events, and inclusions and equalities
between them are understood in this sense.

For $\tau \in (0,\infty]$, let
\begin{equation} \label{eqn:F_tau}
    \cF^{nw}_\tau = \sigma \Big( \mathfrak{h}^{nw}(x,t) : x \in \R,\ 0 < t \le \tau \Big)
\end{equation}
be the $\sigma$-field generated by the narrow wedge KPZ fixed point up to time $\tau$ (including $\tau= \infty$).

\begin{theorem} \label{thm:main}
For every $\tau \in (0,\infty]$,
$$ \sigma \Big( \cL(x,s;y,t) : x,y \in \R,\ 0 \le s<t \le \tau \Big) = \cF^{nw}_\tau .$$
In particular, for $\tau = \infty$,
$$ \sigma \Big( \cL(x,s;y,t) : (x,s;y,t) \in \mathbb{H}^2_{\uparrow} \Big) = \sigma \Big( \cL(0,0;x,t) : x \in \R,\ t > 0 \Big).$$
\end{theorem}

Theorem~\ref{thm:main} localises to time strips that do not start at time zero.

\begin{theorem} \label{thm:nwstrip}
For all $0<S<T$,
$$ \sigma \Big( \cL(x,s;y,t) : x,y \in \R,\ S \le s<t \le T \Big) \subset \sigma \Big( \mathfrak{h}^{nw}(p) - \mathfrak{h}^{nw}(p') : p,p' \in \R \times [S,T] \Big).$$
In fact, the right-hand side is generated by the left-hand side together with the profile $\mathfrak{h}^{nw}(\cdot,S) - \mathfrak{h}^{nw}(0,S)$, which is independent of it.
\end{theorem}

So the landscape in a time strip can be read off from the narrow wedge KPZ fixed point in that strip alone, and only the increments of the function are needed.

\paragraph{The Airy line ensemble.}
Theorem~\ref{thm:main} is a statement about the Airy line ensemble in disguise.
For every $\tau > 0$, $\mathfrak{h}^{nw}(\cdot,\tau)$ is the top line of an evolving line ensemble
$\fA_\tau = (\fA_{\tau,1}, \fA_{\tau,2}, \ldots)$ built from $\cL$ on the strip of times $[0,\tau]$;
we call it the time-indexed Airy line ensemble.
At time $\tau=1$ it is the parabolic Airy line ensemble of \cite{CH, PS}, as shown in \cite{DZ}.
By a continuum form of the RSK correspondence \cite{DV24}, $\fA_\tau$ determines $\cL$ on the strip $[0,\tau]$.
Theorem~\ref{thm:main} is therefore equivalent to the following, which is what we prove (Theorem~\ref{thm:ALE}):
\emph{the line ensemble $\fA_\tau$ is a measurable function of the history of its top line}.
At a fixed time the lower lines are not functions of the top line, by the Brownian Gibbs property \cite{CH};
they become so once the top line is observed over time. Section~\ref{sec:route} gives the precise definitions.

\subsubsection{Consequences of Theorem~\ref{thm:main}}
Let $\mathbf{X}$ be the space of continuous functions from $\mathbb{H}^2_{\uparrow}$ to $\R$, and $\mathbf{Y}$ be the space
of continuous functions from $\R \times (0,\infty)$ to $\R$. Endow both with the topology of uniform convergence on compact sets.
Then $\mathbf{X}$ and $\mathbf{Y}$ are both Polish spaces. The Doob--Dynkin lemma and Theorem~\ref{thm:main} imply that there is a Borel measurable map
$\Phi: \mathbf{Y} \to \mathbf{X}$ such that
\begin{equation} \label{eqn:Psimap}
    \cL \mid_{\mathbb{H}^2_{\uparrow}} = \Phi(\mathfrak{h}^{nw}) \quad \text{almost surely}.
\end{equation}

\begin{corollary} \label{cor:a}
    In the coupling \eqref{eqn:variationalrepresentation} provided by $\cL$, the KPZ fixed point
    $\mathfrak{h}(\cdot; h_0)$ started from an arbitrary $h_0$ is a measurable function of the one started
    from the narrow wedge $\mathfrak{h}^{nw}$.
\end{corollary}

Let $\pi(x,s;y,t)$ be the geodesic of $\cL$ from $(x,s)$ to $(y,t)$; this is almost surely unique for any fixed $(x,s;y,t)$ with $s < t$ \cite[Theorem~1.7]{DOV}.
Dauvergne \cite{DD} has shown that
\begin{equation} \label{eqn:DD}
    \sigma \Big( \pi(x,s;y,t): x,s,y,t \in \mathbb{Q}, 0 \leq s < t \leq \tau \Big) =
    \sigma \Big (\cL(x,s;y,t): (x,s;y,t) \in \mathbb{H}_{\uparrow}^2, s, t \leq \tau\Big).
\end{equation}
\begin{corollary} \label{cor:b}
    It holds that
    $$ \sigma \Big( \pi(x,s;y,t): x,s,y,t \in \mathbb{Q}, 0 \leq s < t \leq \tau \Big) =
    \sigma \Big(\cL(0,0;x,t): x \in \R, 0<t \leq \tau \Big).$$
\end{corollary}

Let $W^{\pm}_{\theta}(x,s;y,t)$ denote the Busemann process of $\cL$ as constructed in \cite{BSS}.
At a fixed time, it is described by the stationary horizon, a process introduced in \cite{Bus} and, independently, in \cite{SS}.
\begin{corollary} \label{cor:c}
    The Busemann process $W^{\pm}_{\theta}(x,s;y,t)$ for $\theta \in \R$, $x,y \in \R$ and $s,t \geq 0$
    is measurable with respect to the $\sigma$-field $\cF^{nw}_\infty$. In particular, the stationary horizon
    $(x,\theta) \mapsto W^+_{\theta}(x,s;0,s)$ for any fixed $s \geq 0$ is a measurable function of $\mathfrak{h}^{nw}$.
\end{corollary}

\subsection{A Busemann function determines the landscape}

Almost surely, the limit
\begin{equation} \label{eqn:W}
    W(x,t) = \lim_{s \to -\infty} \big[ \cL(0,s;x,t) - \cL(0,s;0,0) \big], \qquad (x,t) \in \R^2,
\end{equation}
exists, uniformly on compact sets; see (W) in Section~\ref{sec:Busemann} for references. This is the Busemann function of $\cL$ in direction zero with base point $(0,0)$,
first constructed in \cite{RV}. Note the direction of time: following \cite{DV24}, $W$ is built from the infinite past, whereas the Busemann process $W^{\pm}_{\theta}$
of Corollary~\ref{cor:c} is built from the infinite future. The two conventions are exchanged by the time-reversal symmetry of $\cL$; see (I2) in Section~\ref{sec:inputs}.

The function $W$ satisfies
\begin{equation} \label{eqn:Wevolution}
    W(y,t) = \max_{x \in \R}\, \big[ W(x,s) + \cL(x,s;y,t) \big] \qquad \text{for all } s<t,\ y \in \R,
\end{equation}
and for every fixed $s$ the function $x \mapsto W(x,s) - W(0,s)$ is a Brownian motion with diffusion coefficient $2$ that is independent of $\cL$ on times in $[s,\infty)$.
Here and throughout, a Brownian motion with diffusion coefficient $2$ is a two-sided Brownian motion $B$ with $B(0)=0$ and $\Var(B(x)-B(y)) = 2|x-y|$.

A continuous function $b: \R^2 \to \R$ is called an \emph{eternal solution} of the KPZ fixed point if
$$ b(y,t) = \sup_{x \in \R}\, \big[ b(x,s) + \cL(x,s;y,t) \big] \qquad \text{for all } s<t,\ y \in \R; $$
compare \eqref{eqn:variationalrepresentation}. By \eqref{eqn:Wevolution}, $W$ is an eternal solution, and it is stationary modulo additive constants: at every time its spatial increments are those of a Brownian motion.

For $T \in \R$, let
\begin{equation} \label{eqn:W_T} \cF^W_T = \sigma \Big( W(p) - W(p') : p,p' \in \R \times (-\infty,T] \Big), \end{equation}
the $\sigma$-field generated by the increments of the Busemann function up to time $T$.

\begin{theorem} \label{thm:landscape}
For every $T \in \R$,
$$ \sigma \Big( \cL(x,s;y,t) : x,y \in \R,\ s<t \le T \Big) = \cF^W_T .$$
Consequently
$$ \sigma \Big( \cL(x,s;y,t) : (x,s;y,t) \in \R^4_{\uparrow} \Big) = \sigma \Big( W(p) : p \in \R^2 \Big).$$
\end{theorem}

Thus a single Busemann function, which is an eternal solution of the KPZ fixed point, carries all the information in the directed landscape, and it does so causally: the landscape up to time $T$ is a function of the Busemann function up to time $T$.

Theorem~\ref{thm:landscape} is a statement about half-planes. It localises to time strips.

\begin{theorem} \label{thm:strip}
For all $S<T$,
$$ \sigma \Big( \cL(x,s;y,t) : x,y \in \R,\ S \le s<t \le T \Big) \subset \sigma \Big( W(p) - W(p') : p,p' \in \R \times [S,T] \Big).$$
In fact, the right-hand side is generated by the left-hand side together with the Brownian motion $W(\cdot,S) - W(0,S)$, which is independent of it.
\end{theorem}

Theorem~\ref{thm:strip} can be stated without reference to Busemann functions. It is the analogue of Theorem~\ref{thm:main} with the narrow wedge replaced by the stationary initial condition.

\begin{corollary} \label{cor:Brownian}
Let $b$ be a Brownian motion with diffusion coefficient $2$ that is independent of $\cL$, and let $\fh(x,t;b)$ be the KPZ fixed point started from $b$, given by \eqref{eqn:variationalrepresentation}.
Then for every $\tau > 0$, the directed landscape $\cL(x,s;y,t)$ on the strip $0 \le s < t \le \tau$ is a measurable function of $\fh(x,t;b)$, $x \in \R$, $0<t \le \tau$.
\end{corollary}
The initial condition need not be observed separately, because $\fh(x,t;b) \to b(x)$ as $t \downarrow 0$.

Theorem~\ref{thm:landscape} is proved in the same way as Theorem~\ref{thm:main}, with $\fA_\tau$ replaced by a stationary line ensemble $\fB_T$
whose top line is $W(\cdot,T) - W(0,T)$ and whose lines are independent Brownian motions \cite{DV24}.
We prove that $\fB_T$ is a measurable function of the increments of $W$ up to time $T$ (Theorem~\ref{thm:ensemble}).

\begin{remark*}[An intrinsic description of $W$]
The eternal solution $W$ has asymptotic slope zero: $W(x,0)/x \to 0$ as $|x| \to \infty$.
Bhattacharjee, Busani and Sorensen show that this property characterises it: almost surely, the eternal solution with asymptotic slope zero is unique up to an additive constant \cite[Corollary~1.4]{BBS25}.
So $W$ can be described without reference to Busemann limits, and Theorem~\ref{thm:landscape} says that the directed landscape and its eternal solution of slope zero determine each other.
\end{remark*}

\subsection{A local reconstruction conjecture} \label{sec:locality}

Theorem~\ref{thm:main} and Corollary~\ref{cor:Brownian} provide measurable maps that recover $\cL$
from a single KPZ fixed point, one for the narrow wedge and one for a Brownian initial condition.
The two maps come from separate arguments, and nothing in their construction relates them.
It is natural to ask whether they are instances of a universal rule: can $\cL$ be recovered from $\fh(\cdot\,;h_0)$
in a way that does not depend on $h_0$?

This question must be posed with some care.
A KPZ fixed point evolution determines its initial condition, because $\fh(\cdot,t;h_0) \to h_0$ as $t \downarrow 0$.
So evolutions started from different $h_0$ have mutually singular laws, and asking for a common map has little content.
Some universality is nevertheless automatic: a map that recovers $\cL$ from $\fh(\cdot\,;b)$ for a random $b$ independent of $\cL$
also does so for every initial condition whose law is absolutely continuous with respect to that of $b$, and for almost every realisation of $b$.

The question acquires its meaning when the evolution is observed only in a bounded region $U$ away from time zero.
There, evolutions from different initial conditions look alike: by coalescence of geodesics, around a typical point
the increments of $\fh(\cdot\,;h_0)$ agree with those of a narrow wedge from a base point just below.
On such an event the two evolutions present the same observations over $U$ and the same landscape inside $U$.
So a rule that recovers the landscape in $U$ from a KPZ fixed point evolution over $U$ alone cannot depend on the initial condition.
Universality of the reconstruction is thus a statement about locality, and we formulate it below for the narrow wedge.

Theorem~\ref{thm:nwstrip} shows that reconstruction of $\mathcal L$ is indeed local in time: on $\R \times [S,T]$,
$\cL$ is determined by the increments of $\mathfrak{h}^{nw}$ on $\R \times [S,T]$.
The question above then becomes whether it remains local when the observations are also restricted in space.

Write $\cL(p;q) = \cL(x,s;y,t)$ for points $p = (x,s)$ and $q = (y,t)$ with $s < t$.
A path from $(x,s)$ to $(y,t)$ is a continuous $\pi : [s,t] \to \R$ with $\pi(s) = x$ and $\pi(t) = y$. Its length is
\begin{equation} \label{eqn:length}
    \|\pi\|_{\cL} = \inf \sum_{i=1}^{\ell} \cL\big(\pi(t_{i-1}),t_{i-1};\pi(t_i),t_i\big),
\end{equation}
the infimum being over all partitions $s = t_0 < t_1 < \cdots < t_\ell = t$ and $\ell \geq 1$.
For an open set $U \subset \R^2$ and $p, q \in U$ as above, let
$$ \cL_U(p;q) = \sup_{\pi}\, \|\pi\|_{\cL},$$
the supremum being over all paths $\pi$ from $p$ to $q$ with $(\pi(u),u) \in U$ for every $u \in [s,t]$; set $\cL_U(p;q) = -\infty$ if there is no such path.
We call $\cL_U$ the landscape restricted to $U$.

\begin{conjecture}[Local reconstruction] \label{conj:locality}
    Let $U \subset \R \times (0,\infty)$ be a bounded open set. Then
    $$ \sigma \Big( \cL_U(p;q): p,q \in U \Big) \subset
    \sigma \Big( \mathfrak{h}^{nw}(q) - \mathfrak{h}^{nw}(q'): q, q' \in U \Big).$$
\end{conjecture}

Two remarks are in order. First, only the increments of $\mathfrak{h}^{nw}$ over the region are used. The landscape restricted to $U$ should not depend on the
height of the profile, only on its shape.
Second, the restriction to bounded sets loses nothing. If $U$ is open and unbounded then $\cL_U = \sup_n \cL_{U \cap (-n,n)^2}$,
because a path has a compact graph, so the conjecture for the bounded sets $U \cap (-n,n)^2$ gives the same inclusion for $U$.
Theorems~\ref{thm:main} and~\ref{thm:nwstrip} are this inclusion for the time strips $U = \R \times (S,T)$ with $0 \le S<T$, which are therefore proven cases of the conjecture.
Indeed, a path between two points of such a set stays in it, so $\cL_U = \cL$ there. For $S=0$ we have $\mathfrak{h}^{nw}(0,t) \to 0$ as $t \to 0$,
so over such a set the increments of $\mathfrak{h}^{nw}$ determine its values, and Theorem~\ref{thm:main} applies.
For $S>0$ we apply Theorem~\ref{thm:nwstrip} to the closed strips $\R \times [S',T']$ with $S<S'<T'<T$.

The conjecture is also natural from the point of view of noise theory. The directed landscape is a two-dimensional black noise \cite{GGH},
which provides a decomposition of its randomness into independent pieces associated with disjoint space-time rectangles.
Conjecture~\ref{conj:locality} is a statement in the same spirit: the randomness of the landscape inside a region should be visible
in the increments of $\mathfrak{h}^{nw}$ over that region.

\subsection{Related work}
Theorems~\ref{thm:main} and \ref{thm:landscape} fall under a category of recent results about recovering the directed landscape from seemingly less information.
Articles in this direction include, for instance, \cite{MB, DD, DV24, DZ24, RV24}.
In particular, \cite{DZ24} characterises the law of the directed landscape as the unique directed metric with independent increments whose
narrow wedge profiles, from every base point, are KPZ fixed points. Theorem~\ref{thm:main} is a statement of a different kind:
the landscape is a measurable function of the narrow wedge profile from a single base point.
The directed landscape can also be reconstructed from the shapes of its semi-infinite geodesics \cite{RV24}.
Also, \cite[Section~1.2]{MB} announces that the directed landscape is determined by a single geodesic tree together with the lengths of the geodesics in it.
For a survey on the directed landscape, the KPZ fixed point and related matters, see \cite{Gan} and references therein.

\subsection{Outline of the paper}
Section~\ref{sec:route} introduces the two line ensembles and states the results about them on which everything rests, Theorems~\ref{thm:ALE} and~\ref{thm:ensemble}.
It also derives Theorem~\ref{thm:main} from the first of these.
Section~\ref{sec:prelim} lists the external results that we use.
Sections~\ref{sec:strategy}--\ref{sec:partIII} prove Theorem~\ref{thm:ALE}: Section~\ref{sec:strategy} explains the strategy, Section~\ref{sec:partI} proves the key estimate, a statement about Brownian motions,
Section~\ref{sec:partII} transfers it to the Airy line ensemble, and Section~\ref{sec:partIII} completes the proof.
Sections~\ref{sec:setup}--\ref{sec:completion} prove Theorem~\ref{thm:ensemble} along the same lines.
Section~\ref{sec:consequences} proves Theorems~\ref{thm:nwstrip}, \ref{thm:landscape} and~\ref{thm:strip} and Corollary~\ref{cor:Brownian}.

\section{The route to proving Theorems~\ref{thm:main} and \ref{thm:landscape}} \label{sec:route}
The proofs of these theorems depend on an understanding of the extended directed landscape introduced by Dauvergne and Zhang \cite{DZ}
as well as analysis of the Airy and stationary line ensembles.

\subsection{The extended directed landscape} \label{sec:extDL}
We recall the extended directed landscape of \cite{DZ}. Paths and their lengths $\|\pi\|_{\cL}$ are defined in Section~\ref{sec:locality}; see \eqref{eqn:length}.

Set $$\R^k_{\le} = \{\mathbf{x} = (x_1, \ldots, x_k) \in \R^k: x_1 \le x_2 \le \cdots \le x_k\}.$$
\begin{definition}[{\cite[Definition~1.1]{DZ}}] \label{def:extL}
Let $k \ge 1$, $s < t$, and $\mathbf{x}, \mathbf{y} \in \R^k_\le$. Define
$$ \mathcal{L}(\mathbf{x},s;\mathbf{y},t) = \sup_{\pi_1,\ldots,\pi_k}\ \sum_{i=1}^k \|\pi_i\|_{\mathcal{L}},$$
where $\pi_i$ is a path from $(x_i,s)$ to $(y_i,t)$, and the paths are disjoint in the interior: $\pi_i(u) \ne \pi_j(u)$ for $i \ne j$ and $u \in (s,t)$. The function $\mathcal{L}$, on all such $(\mathbf{x},s;\mathbf{y},t)$, is the \emph{extended directed landscape}.
\end{definition}

Coincident endpoints are allowed; for instance $\mathcal{L}((0,0),0;(0,0),1)$ is the maximal length of two paths from $(0,0)$ to $(0,1)$ that are disjoint at all intermediate times. For $k = 1$ the definition gives back $\mathcal{L}$.

\subsection{Last passage across lines and the function $H_k$} \label{sec:lines}
For $x \in \R$ and $k \geq 1$ we write $x^k = (x, \ldots, x) \in \R^k_{\le}$ for the vector whose coordinates equal $x$.

The line ensembles of the next two subsections encode the extended directed landscape through last passage across their lines.
We recall the relevant definitions of \cite[Sections~1 and~2]{DZ}. Let $a=(a_1,\dots,a_k)$ be continuous functions on $\R$; we call $a_j$ \emph{line $j$}. For $x\le y$ and $1\le m\le n\le k$, a \emph{path} from $(x,n)$ to $(y,m)$ is a non-increasing right-continuous function $\pi:[x,y]\to\{m,\dots,n\}$ with $\pi(y)=m$. Its \emph{length} is
\[
\|\pi\|_a=\sum_{j=m}^n\big[a_j(s_j)-a_j(s_{j+1})\big],
\]
where $s_m=y$, $s_{n+1}=x$, and for $m<j\le n$, $s_j$ is the first time at which $\pi$ is less than $j$. So $\pi$ is on line $j$ during $[s_{j+1},s_j)$ and collects the increment of $a_j$ over that interval. A jump at the initial time $x$ contributes nothing.

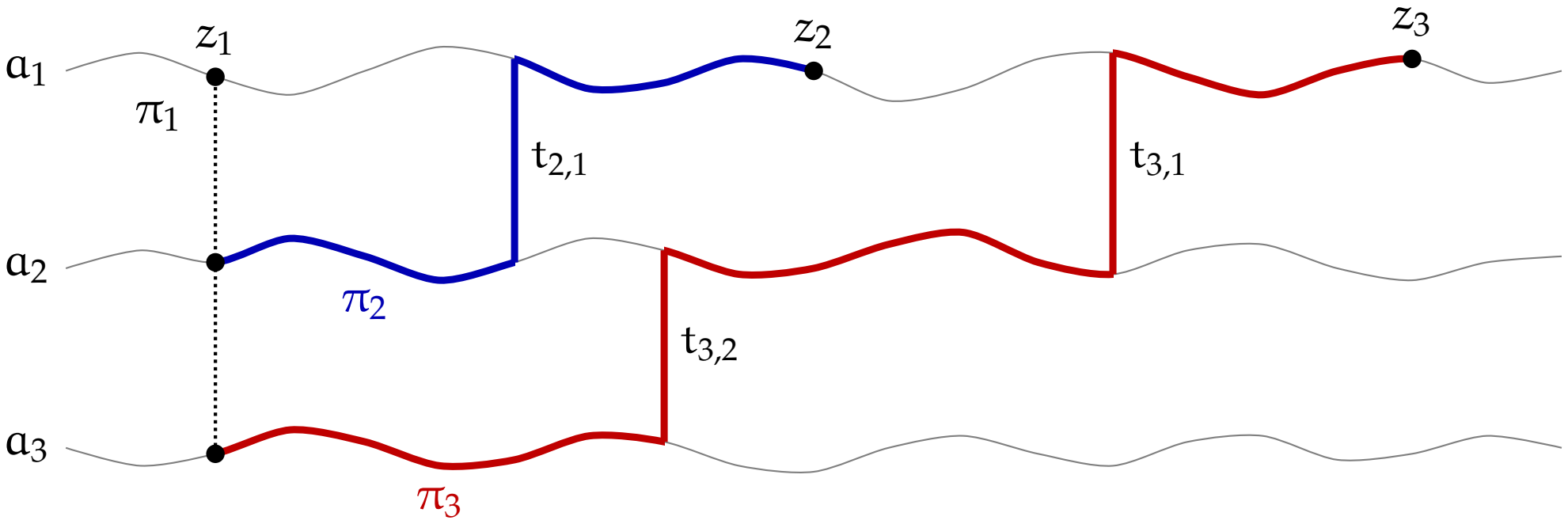
\begin{figure}[ht]
\centering
\begin{tikzpicture}[x=1.25cm,y=1cm,
  ln/.style={gray},
  ptwo/.style={line width=1.7pt,blue!70!black},
  pthree/.style={line width=1.7pt,red!75!black}]
\def\lineone{(0,4.20) (0.5,4.35) (1,4.15) (1.5,4.00) (2,4.20) (2.5,4.40) (3,4.30) (3.5,4.05) (4,4.10) (4.5,4.30) (5,4.20) (5.5,3.95) (6,4.05) (6.5,4.30) (7,4.35) (7.5,4.15) (8,4.00) (8.5,4.20) (9,4.30) (9.5,4.10) (10,4.20)}
\def\linetwo{(0,2.55) (0.5,2.70) (1,2.60) (1.5,2.80) (2,2.65) (2.5,2.45) (3,2.60) (3.5,2.80) (4,2.70) (4.5,2.50) (5,2.55) (5.5,2.75) (6,2.85) (6.5,2.60) (7,2.50) (7.5,2.70) (8,2.75) (8.5,2.55) (9,2.45) (9.5,2.60) (10,2.65)}
\def\linethree{(0,1.05) (0.5,0.90) (1,1.00) (1.5,1.20) (2,1.10) (2.5,0.90) (3,0.95) (3.5,1.15) (4,1.10) (4.5,0.90) (5,0.85) (5.5,1.05) (6,1.15) (6.5,1.00) (7,0.90) (7.5,1.10) (8,1.15) (8.5,0.95) (9,1.00) (9.5,1.15) (10,1.05)}
\draw[ln] plot[smooth] coordinates {\lineone};
\draw[ln] plot[smooth] coordinates {\linetwo};
\draw[ln] plot[smooth] coordinates {\linethree};
\node[left] at (0,4.20) {$a_1$};
\node[left] at (0,2.55) {$a_2$};
\node[left] at (0,1.05) {$a_3$};
\draw[densely dotted,thick] (1,1.00)--(1,4.15);
\begin{scope}\clip (1,2.1) rectangle (3,3.2); \draw[ptwo] plot[smooth] coordinates {\linetwo}; \end{scope}
\draw[ptwo] (3,2.60)--(3,4.30);
\begin{scope}\clip (3,3.7) rectangle (5,4.8); \draw[ptwo] plot[smooth] coordinates {\lineone}; \end{scope}
\begin{scope}\clip (1,0.5) rectangle (4,1.6); \draw[pthree] plot[smooth] coordinates {\linethree}; \end{scope}
\draw[pthree] (4,1.10)--(4,2.70);
\begin{scope}\clip (4,2.1) rectangle (7,3.2); \draw[pthree] plot[smooth] coordinates {\linetwo}; \end{scope}
\draw[pthree] (7,2.50)--(7,4.35);
\begin{scope}\clip (7,3.7) rectangle (9,4.8); \draw[pthree] plot[smooth] coordinates {\lineone}; \end{scope}
\foreach \p in {(1,1.00),(1,2.60),(1,4.15),(5,4.20),(9,4.30)}{\fill \p circle (2.2pt);}
\node[above] at (1,4.2) {$z_1$};
\node[above] at (5,4.25) {$z_2$};
\node[above] at (9,4.35) {$z_3$};
\node at (0.62,3.82) {$\pi_1$};
\node[below,blue!70!black] at (2,2.5) {$\pi_2$};
\node[below,red!75!black] at (2.5,0.85) {$\pi_3$};
\node[right] at (3,3.45) {\small $t_{2,1}$};
\node[right] at (4,1.9) {\small $t_{3,2}$};
\node[right] at (7,3.45) {\small $t_{3,1}$};
\end{tikzpicture}
\caption{The function $H_k$ for $k=3$. Line $1$ is drawn on top, and paths move to the right and upwards.
The three paths of a disjoint $3$-tuple from $(z_1^3,3)$ to $(\bz,1)$ start together at position $z_1$ on line $3$. The jumps at the initial time (dotted) have length zero, so in effect $\pi_i$ starts on line $i$.
The path $\pi_1$ is the single point $(z_1,1)$. The paths $\pi_2$ and $\pi_3$ end on line $1$ at $z_2$ and $z_3$, and they are never on the same line at the same time.
A path collects the increment of each line over the interval it spends there, and $H_3(a;\bz)$ is the largest possible total, plus $a_1(z_1)+a_2(z_1)+a_3(z_1)$.
The jump times $t_{2,1} \le t_{3,2} \le t_{3,1}$ interlace with the endpoints; see Lemma~\ref{lem:GT}.}
\label{fig:Hk}
\end{figure}

Let $\bz\in\R^k_\le$ and $u \le z_1$. A \emph{disjoint $k$-tuple} from $(u^k,k)$ to $(\bz,1)$ is a vector $\pi=(\pi_1,\dots,\pi_k)$ such that $\pi_i$ is a path from $(u,k)$ to $(z_i,1)$, $\pi_i\le\pi_{i'}$ for $i<i'$, and $\pi_i(t)\ne\pi_{i'}(t)$ for $i\neq i'$ and all $t$ in the interior of the common domain $(u,z_i)\cap(u,z_{i'})$. Thus all $k$ paths start at position $u$ on line $k$, the $i$-th ends at position $z_i$ on line $1$, and path $i$ lies above path $i'$ (on a line of smaller index) when $i<i'$. The \emph{multi-path last passage value} is
\[
a\big[(u^k,k)\to(\bz,1)\big]=\sup_\pi\ \sum_{i=1}^k\|\pi_i\|_a,
\]
the supremum being over disjoint $k$-tuples from $(u^k,k)$ to $(\bz,1)$. The important case is $u = z_1$, in which the paths start at the position of the first endpoint. Define
\begin{equation}\label{eq:Hk}
H_k(a;\bz)=\sum_{i=1}^ka_i(z_1)+a\big[(z_1^k,k)\to(\bz,1)\big].
\end{equation}
We call $H_k(a;\cdot)$ the \emph{high-paths function} of $a$; Figure~\ref{fig:Hk} illustrates it for $k=3$.
The first sum compensates for the common starting position: path $i$ in effect starts on line $i$ at $z_1$, as the proof of Lemma~\ref{lem:GT} shows.

The function $H_k$ involves only the lines $a_1,\dots,a_k$, so $H_k(a;\bz)$ is defined whenever $a$ consists of at least $k$ lines, in particular for a sequence $a = (a_i)_{i \ge 1}$ of continuous functions. For $k=1$ it is $H_1(a;z) = a_1(z)$.
If all the endpoints coincide, then every path is a single point and has length zero, so
\[
H_k(a;x^k) = \sum_{i=1}^k a_i(x), \qquad x \in \R;
\]
in particular $H_k(a;0^k)=0$ if $a_i(0)=0$ for all $i$. Lemma~\ref{lem:GT} expresses $H_k$ without reference to paths, as a minimum over Gelfand--Tsetlin patterns.
The function $H_k$ enters the paper through two high-paths identities, one for each line ensemble: (I3) in Section~\ref{sec:inputs} and (B3) in Section~\ref{sec:Busemann}.

\subsection{The time-indexed Airy line ensemble} \label{sec:ALE}

The time-indexed Airy line ensemble $\fA_\tau=(\fA_{\tau,i})_{i\ge1}$, $\tau>0$, is defined by
\[
\sum_{i=1}^k\fA_{\tau,i}(y)=\cL(0^k,0;y^k,\tau)\qquad(k\ge1,\ y\in\R).
\]
Its top line $$\mathfrak{h}^{nw}(y,t)=\fA_{t,1}(y)=\cL(0,0;y,t)$$ is the KPZ fixed point started from the narrow wedge.
At time 1, $\fA_1$ is the usual parabolic Airy line ensemble of \cite{CH, PS}; this is shown in \cite{DZ}, see (I3) in Section~\ref{sec:inputs}. The process
$\tau \mapsto \fA_{\tau}$ is Markovian and KPZ scale invariance of $\cL$ implies
$\fA_{\tau,i}(y) \eqd \tau^{1/3}\fA_{1,i}(\tau^{-2/3}y)$ as a line ensemble for every fixed $\tau$.

The ensemble $\fA_\tau$ and the landscape on the strip of times $[0,\tau]$ determine each other.
It follows from the definition that for any $\tau > 0$, $\fA_{\tau}$ is a measurable function of $\cL(x,s;y,t)$
restricted to the strip $s,t \in [0,\tau]$. Conversely, it is shown in \cite[Theorem 1.2]{DV24} that $\cL(x,s;y,t)$ on the strip $s,t \in [0,1]$
is a measurable function of $\fA_1$, and by KPZ scaling the same holds for $\fA_\tau$ and the strip $s,t \in [0,\tau]$, for every fixed $\tau > 0$. Thus
\begin{equation} \label{eqn:RSK}
    \sigma(\fA_\tau) = \sigma \Big( \cL(x,s;y,t) : x,y \in \R,\ 0 \le s<t \le \tau \Big) \qquad \text{for every } \tau > 0.
\end{equation}
This is a continuum analogue of the RSK correspondence. The map from the landscape to $\fA_\tau$ plays the role of the side which sends a permutation to a pair of tableaux,
and the map of \cite{DV24} that of the side which sends the tableaux back to the permutation.

Our key result is
\begin{theorem} \label{thm:ALE}
For every $\tau>0$, the line ensemble $\fA_\tau$ is a measurable function of the random variables
$\mathfrak{h}^{nw}(y,t),\; y \in \R, 0 < t \leq \tau$ (in other words, the history of its top line).
\end{theorem}

Theorem~\ref{thm:ALE} may be compared with a result of Dimitrov and Matetski \cite{DM}: the law of a Brownian Gibbsian line ensemble,
such as $\fA_1$, is determined by the finite-dimensional distributions of its top line; see also \cite{AH}.
That is a statement about laws at a fixed time. At a fixed time the lower lines are not functions of the top line,
as the Brownian Gibbs property \cite{CH} shows. Theorem~\ref{thm:ALE} says that they become functions of the top line once it is observed over time.

Theorem~\ref{thm:ALE} implies Theorem~\ref{thm:main}. Indeed, for finite $\tau$, Theorem~\ref{thm:ALE} says that $\sigma(\fA_\tau) \subset \cF^{nw}_\tau$, so by \eqref{eqn:RSK} the landscape
on the strip of times $[0,\tau]$ is measurable with respect to $\cF^{nw}_\tau$. The reverse inclusion is immediate, since $\mathfrak{h}^{nw}(x,t) = \cL(0,0;x,t)$.
The case $\tau = \infty$ follows from the cases of finite $\tau$.
Theorem~\ref{thm:nwstrip} is deduced from Theorem~\ref{thm:main} in Section~\ref{sec:nwstrip}.

\subsection{The stationary line ensemble}
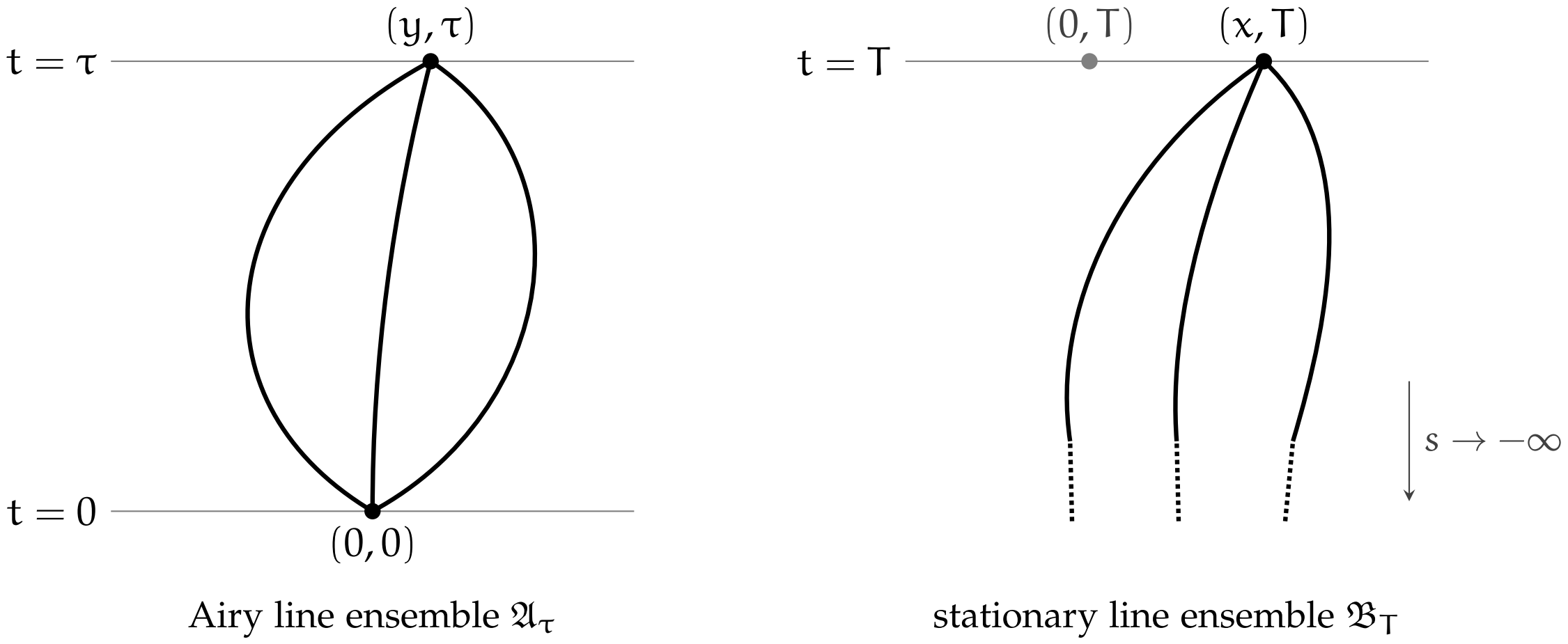
\begin{figure}[ht]
\centering
\begin{tikzpicture}[x=0.92cm,y=0.95cm,>=stealth,
  opt/.style={very thick,black},
  tail/.style={very thick,black,densely dotted}]
\begin{scope}
\foreach \y/\lab in {0/{$t=0$},4.5/{$t=\tau$}}{
  \draw[gray] (-2.7,\y)--(2.7,\y);
  \node[left] at (-2.7,\y) {\lab};
}
\draw[opt] (0,0) .. controls (-1.9,1.1) and (-1.7,3.3) .. (0.6,4.5);
\draw[opt] (0,0) .. controls (0.0,1.5) and (0.2,3.0) .. (0.6,4.5);
\draw[opt] (0,0) .. controls (1.9,1.0) and (2.3,3.4) .. (0.6,4.5);
\foreach \p in {(0,0),(0.6,4.5)}{\fill \p circle (2.2pt);}
\node[below] at (0,0) {$(0,0)$};
\node[above] at (0.6,4.5) {$(y,\tau)$};
\node[below] at (0,-0.75) {\small Airy line ensemble $\fA_\tau$};
\end{scope}
\begin{scope}[shift={(8.2,0)}]
\draw[gray] (-2.7,4.5)--(2.7,4.5);
\node[left] at (-2.7,4.5) {$t=T$};
\draw[opt] (-1.0,0.7) .. controls (-1.2,2.0) and (-0.5,3.5) .. (1.0,4.5);
\draw[opt] (0.1,0.7) .. controls (0.0,2.0) and (0.5,3.4) .. (1.0,4.5);
\draw[opt] (1.3,0.7) .. controls (1.7,2.0) and (2.0,3.6) .. (1.0,4.5);
\draw[tail] (-0.98,-0.1)--(-1.0,0.7);
\draw[tail] (0.12,-0.1)--(0.1,0.7);
\draw[tail] (1.22,-0.1)--(1.3,0.7);
\fill (1.0,4.5) circle (2.2pt);
\fill[gray] (-0.8,4.5) circle (2.2pt);
\node[above] at (1.0,4.5) {$(x,T)$};
\node[above,gray!50!black] at (-0.8,4.5) {$(0,T)$};
\draw[->,gray!50!black] (2.5,1.3)--(2.5,0.1);
\node[right,gray!50!black] at (2.5,0.7) {\small $s \to -\infty$};
\node[below] at (0,-0.75) {\small stationary line ensemble $\fB_T$};
\end{scope}
\end{tikzpicture}
\caption{The two line ensembles, for $k=3$; time runs upwards. Left: $k$ disjoint paths from the root $(0,0)$ to $(y,\tau)$. Their maximal total length is $\cL(0^k,0;y^k,\tau) = \sum_{i \le k} \fA_{\tau,i}(y)$, and for $k=1$ it is $\mathfrak{h}^{nw}(y,\tau)$.
Right: the root $(0,s)$ is sent to time $-\infty$; only the upper part of the paths is shown. The maximal total length of $k$ disjoint paths from $(0,s)$ to $(x,T)$, minus the same quantity for the endpoint $(0,T)$, converges to $\cW_k(x^k,T) = \sum_{i \le k} \fB_{T,i}(x)$, and for $k=1$ the limit is $W(x,T) - W(0,T)$.}
\label{fig:ensembles}
\end{figure}

Almost surely, for every $t \in \R$ the limits
\begin{equation} \label{eqn:Wk}
    \cW_k(\bz,t) = \lim_{s \to -\infty}\, \cL(0^k,s;\bz,t) - \cL(0^k,s;0^k,t), \qquad k \ge 1,\ \bz \in \R^k_\le,
\end{equation}
exist \cite{DV24}; see (B1) in Section~\ref{sec:Busemann}. We call $\cW_k(\cdot,t)$ the $k$-path Busemann function at time $t$; it is centred so that $\cW_k(0^k,t)=0$, and $\cW_1(x,t) = W(x,t)-W(0,t)$.
The \emph{stationary line ensemble} at time $t$ is the sequence $\fB_t = (\fB_{t,i})_{i \ge 1}$ of continuous functions on $\R$ defined by
\begin{equation} \label{eqn:fB}
    \sum_{i=1}^k \fB_{t,i}(x) = \cW_k(x^k,t) \qquad (k \ge 1,\ x \in \R).
\end{equation}
Its top line is $\fB_{t,1}(x) = W(x,t) - W(0,t)$. This ensemble can be obtained from the time-indexed Airy line ensemble with the root $(0,0)$ sent to time $-\infty$.
The function $\fB_{t,i}(x)$ is continuous in $(t,x)$ for every $i$ (Lemma~\ref{lem:highpaths}). Thus $t \mapsto \fB_t$ is a process with continuous paths.
Figure~\ref{fig:ensembles} illustrates the two line ensembles.

The following proposition collects the basic properties of $\fB_t$. Parts (i) and (iii) are due to Dauvergne and Vir\'ag \cite{DV24}.
Part (ii) involves the high-paths function $H_k$ of Section~\ref{sec:lines}. What matters here is that $H_k(\fB_t;\bz) = \cW_k(\bz,t)$; see (B3) in Section~\ref{sec:Busemann}.
So $H_k(\fB_t;\cdot)$ expresses the $k$-path Busemann function at time $t$ through the first $k$ lines of $\fB_t$.

\begin{proposition} \label{prop:ensemble}
\begin{enumerate}
\item[(i)] (Law.) For every $t$, the lines $\fB_{t,1}, \fB_{t,2}, \ldots$ are independent Brownian motions with diffusion coefficient $2$.
\item[(ii)] (Evolution.) Almost surely, for all $s<t$, $k \ge 1$ and $\bz \in \R^k_\le$,
\begin{equation} \label{eqn:evolution}
    H_k(\fB_t;\bz) = M_k(\bz) - M_k(0^k), \qquad M_k(\bz) = \max_{\bx \in \R^k_\le} \big[ H_k(\fB_s;\bx) + \cL(\bx,s;\bz,t) \big].
\end{equation}
Hence, for every $k$, the first $k$ lines of $\fB_t$ are a function of the first $k$ lines of $\fB_s$ and of $\cL$ on times in $[s,t]$, which are independent. In particular $t \mapsto (\fB_{t,i})_{i \le k}$ is a Markov process.
\item[(iii)] (The present determines the past.) For every $t$, the landscape $\cL$ restricted to times in $(-\infty,t]$ is a measurable function of $\fB_t$. In particular $\fB_s$ is a measurable function of $\fB_t$ for $s<t$.
\end{enumerate}
\end{proposition}

By (ii) and (iii), the ensemble evolves by a deterministic rule
driven by the landscape, and remembers all of the landscape's past. The key result about the stationary line ensemble is:

\begin{theorem} \label{thm:ensemble}
For every $T \in \R$, the stationary line ensemble $\fB_T$ is measurable with respect to $\cF^W_T$ from \eqref{eqn:W_T}.
That is, $\fB_T$ is a measurable function of the evolution of its top line up to time $T$.
\end{theorem}

By Proposition~\ref{prop:ensemble}(i), the lower lines of $\fB_T$ are independent of the top line at time $T$. Theorem~\ref{thm:ensemble} says that they are
nevertheless functions of the top line, once it is observed over the past.

Theorem~\ref{thm:ensemble} implies Theorem~\ref{thm:landscape}. Indeed, by Proposition~\ref{prop:ensemble}(iii), the landscape up to time $T$ is a function of $\fB_T$, hence of the increments of $W$ up to time $T$,
and the reverse inclusion is immediate from \eqref{eqn:W}. The details are in Section~\ref{sec:consequences}, together with the proofs of Theorem~\ref{thm:strip} and Corollary~\ref{cor:Brownian}.

\section{Preliminaries and external inputs} \label{sec:prelim}
This section introduces the objects we need and lists every external result that is used, with a label by which it is cited later.

Results of \cite{DZ}, \cite{Dau}, \cite{DOV}, \cite{DV24} and \cite{DSV} are numbered as in the arXiv versions.

Constants $C,c$ may change from line to line.
For vectors in $\R^k$, $\|\cdot\|$ is the Euclidean norm, and $\|\cdot\|_1$, $\|\cdot\|_\infty$ are the $\ell^1$ and $\ell^{\infty}$ norms.

\subsection{The directed landscape and Airy line ensembles} \label{sec:inputs}
\begin{description}
\item[(I1)] \cite{DZ}: $\cL$ has independent increments over disjoint time intervals. Metric composition holds: for $r<s<t$,
\[
\cL(\bx,r;\by,t)=\max_{\bz\in\R^k_\le}\big[\cL(\bx,r;\bz,s)+\cL(\bz,s;\by,t)\big].
\]
Optimisers and geodesics exist, and restrictions of optimisers are optimisers. Finally, the $k$-path value $\cL(\bx,s;\by,t)$ is at most $\sum_i\cL(x_i,s;y_i,t)$ and at least the total length of any $k$ disjoint paths with these endpoints.
\item[(I2)] \cite[Lemma~6.10]{DZ}: as processes in $(\bx,s;\by,t)$, with $T_c$ the shift of all coordinates by $c$ and $-\bx:=(-x_k,\dots,-x_1)$ for $\bx\in\R^k_\le$,
\begin{align*}
\text{stationarity:}\quad&\cL(\bx,s;\by,t)\eqd\cL(T_c\bx,s+r;T_c\by,t+r),\\
\text{flip:}\quad&\cL(\bx,s;\by,t)\eqd\cL(-\by,-t;-\bx,-s),\\
\text{rescaling:}\quad&\cL(\bx,s;\by,t)\eqd q\,\cL(q^{-2}\bx,q^{-3}s;q^{-2}\by,q^{-3}t).
\end{align*}
\item[(I3)] \cite[Proposition~5.9 and Theorem~1.4]{DZ}: $\fA_\tau\eqd\tau^{1/3}\fA_1(\tau^{-2/3}\,\cdot)$, $\fA_1$ is a parabolic Airy line ensemble $\cP$. We call $\cA(x)=\cP(x)+x^2$ a \emph{stationary Airy line ensemble}; it is stationary in $x$ and its lines have diffusion coefficient $2$. Moreover, for each fixed $\tau>0$, almost surely the high-paths identity $\cL(0^k,0;\bz,\tau)=H_k(\fA_\tau;\bz)$ holds for all $k$ and all $\bz\in\R^k_\le$, where $H_k$ is the high-paths function of Section~\ref{sec:lines}.
\item[(I4)] \cite[Corollary~1.3]{Dau}: let $\cP$ be a parabolic Airy line ensemble, $k\in\mathbb N$ and $t\ge1$. Let $\nu_{k,t}$ be the law of $(\cP_i(r)-\cP_i(0))_{i\le k,\,r\in[0,t]}$ and $\mu_{k,t}$ the law of $k$ independent Brownian motions on $[0,t]$ with diffusion coefficient $2$, started from $0$. Then there is a constant $C_{k,t}$ such that, for every Borel set $A$ of $k$-tuples of continuous functions on $[0,t]$ vanishing at $0$,
\[
\nu_{k,t}(A)\le C_{k,t}\,\mu_{k,t}(A).
\]
\item[(I5)] One-point tails for the stationary Airy line ensemble: $\PP(\cA_1(0)>m)\le Ce^{-cm^{3/2}}$ and $\PP(\cA_k(0)<-m)\le C_ke^{-c_km^{3/2}}$ for $m\ge0$. These are \cite[Lemma~2.1]{Dau} with $k=1$ and \cite[Lemma~2.2]{Dau}; the latter even has exponent $3$. Also reflection invariance, $\cA(-\,\cdot)\eqd\cA$, stated together with stationarity in \cite[Section~2]{Dau}.
\item[(I6)] \cite[Lemmas~6.7 and~6.8]{DZ}: with $\cK(\bx,s;\by,t)=\cL(\bx,s;\by,t)+\sum_i(x_i-y_i)^2/(t-s)$ and
\[
G(\bx,\by,s,t)=\Big(1+\frac{\|\bx\|_1+\|\by\|_1}{(t-s)^{2/3}}\Big)\Big(1+\frac{|s|}{t-s}\Big)\big(1+|\log(t-s)|\big),
\]
for every $\eta\in(0,1/30)$ and every $k$ there is a random $R>1$ with $\PP(R>m)<ce^{-dm}$ for all $m>0$ such that for all arguments: $|\cK(\bx,s;\by,t)|<RG(\bx,\by,s,t)^\eta(t-s)^{1/3}$; and if $\cL(\bx,r;\bz,s)+\cL(\bz,s;\by,t)=\cL(\bx,r;\by,t)$ then $\|\bz-\tilde\bz\|<cRG(\bx,\by,r,t)^\eta(t-s)^{1/3}(s-r)^{1/3}$, where $\tilde\bz$ is the linear interpolation. We call these the \emph{first bound} and the \emph{transversal bound}. (The first bound holds for every $\eta>0$; the proof of the transversal bound in \cite{DZ} takes $\eta<1/30$.)
\item[(I7)] Classical: Pitman's $2M-B$ theorem \cite{Pit}, the reflection principle, the Cameron--Martin formula and the Efron--Stein inequality \cite{ES, Ste}. Also the persistence estimate \cite[Corollary~21]{Bha} for a Brownian motion plus a Bessel process, stated as Lemma~\ref{lem:persist}.
\end{description}

\subsection{Busemann functions} \label{sec:Busemann}
We now describe what we use from the theory of Busemann functions of $\cL$, in the multi-path form developed in \cite[Section~6]{DV24}.
\begin{description}
\item[(W)] The single-path Busemann function; \cite[Theorem~6.1(4),(5)]{DV24}, which collects results of \cite{BSS} and \cite{RV}. Almost surely, the limit \eqref{eqn:W} exists for all $(x,t) \in \R^2$, uniformly on compact sets, and \eqref{eqn:Wevolution} holds for all $s<t$ and $y \in \R$.
(These results hold for directions outside a random countable set, which almost surely does not contain the direction zero.) In particular $W$ is continuous and $W(0,0) = 0$.
\item[(B1)] Existence; \cite[Proposition~6.2 and Corollary~6.5]{DV24}. Almost surely, the limit \eqref{eqn:Wk} exists for all $t \in \R$, $k \ge 1$ and $\bz \in \R^k_\le$.
In terms of the multi-path Busemann function $\mathfrak{b}^{\theta}(\bz,t)$ of \cite[Section~6.1]{DV24}, denoted $\mathfrak{B}^{\theta}(\bz,t;\cL)$ there, $\cW_k(\bz,t) = \mathfrak{b}^{0^k}(\bz,t) - \mathfrak{b}^{0^k}(0^k,t)$, and $\mathfrak{b}^{0^k}(0^k,0) = 0$.
\item[(B2)] Law and invertibility; \cite[Theorem~6.8(1),(2)]{DV24}. The lines of $\fB_0$ are independent Brownian motions with diffusion coefficient $2$, and there is a measurable map $f$ such that
almost surely $\cL$ restricted to $\{(x,s;y,t): s<t \le 0\}$ equals $f(\fB_0)$. (In \cite{DV24} the ensemble $\fB_0$ is denoted $B^0$ or $B^{\cL,0}$.)
\item[(B3)] The Brownian high-paths identity. Almost surely, for all $t \in \R$, $k \ge 1$ and $\bz \in \R^k_\le$,
\begin{equation} \label{eqn:highpaths}
    \cW_k(\bz,t) = H_k(\fB_t;\bz).
\end{equation}
Here $H_k$ is the high-paths function of Section~\ref{sec:lines}; recall that $H_k(a;0^k)=0$ if $a_i(0)=0$ for all $i$.
The identity \eqref{eqn:highpaths} is part of Lemma~\ref{lem:highpaths} below, which also shows that $\cW_k(\bz,t)$ is continuous in $(\bz,t)$.
\item[(B4)] Metric composition; \cite[Lemma~6.6]{DV24}. Almost surely, for all $s<t$, $k \ge 1$ and $\bz \in \R^k_\le$,
\[
\cW_k(\bz,t) = M_k(\bz) - M_k(0^k), \qquad M_k(\bz) = \max_{\bx \in \R^k_\le} \big[ \cW_k(\bx,s) + \cL(\bx,s;\bz,t) \big],
\]
and the maximum is attained. This follows from \cite[Lemma~6.6]{DV24}, which states that $\mathfrak{b}^{0^k}(\bz,t)$ is the maximum over $\bx$ of $\mathfrak{b}^{0^k}(\bx,s) + \cL(\bx,s;\bz,t)$, by subtracting the same identity at $\bz = 0^k$.
\end{description}
The limits in (W) and (B1) and the identities (B3) and (B4) hold for all times on a single almost sure event. The statements about laws are for fixed times: by (I2), (B2) holds at every fixed time $t$ in place of $0$, with $\cL$ restricted to times in $(-\infty,t]$; and $\fB_t$ is a function of this restriction by its definition.
The identity \eqref{eqn:highpaths} is the analogue for $\fB_t$ of the high-paths identity for the Airy line ensemble in (I3). It is contained in \cite{DV24}, though not stated there in this form.

\begin{lemma} \label{lem:highpaths}
Almost surely, the following hold for all $k \ge 1$.
\begin{enumerate}
\item[(i)] The function $(\bz,t) \mapsto \cW_k(\bz,t)$ is continuous on $\R^k_\le \times \R$. Consequently $(t,x) \mapsto \fB_{t,i}(x)$ is continuous for every $i \ge 1$.
\item[(ii)] The identity \eqref{eqn:highpaths} holds for all $t \in \R$ and $\bz \in \R^k_\le$.
\end{enumerate}
\end{lemma}

\begin{proof}
\emph{Fixed times.} We first show that for every fixed $t$, almost surely \eqref{eqn:highpaths} holds for all $k$ and $\bz$. By (I2) we may take $t=0$. Let $B = (B_i)_{i \ge 1}$ be independent Brownian motions with diffusion coefficient $2$, and for $u < \min(z_1,0)$ let $B[(u^k,k) \to (\bz,1)]$ be the last passage value
over disjoint $k$-tuples of paths from $(u,k)$ to $(z_i,1)$, defined as in Section~\ref{sec:lines}. On $(u,z_1)$ the $k$ disjoint paths occupy the $k$ lines, the $i$-th path being on line $i$, and from $z_1$ on they form a disjoint $k$-tuple from $(z_1^k,k)$ to $(\bz,1)$; see the proof of Lemma~\ref{lem:GT}.
Hence $B[(u^k,k) \to (\bz,1)] = H_k(B;\bz) - \sum_{i \le k} B_i(u)$, and since $H_k(B;0^k) = 0$,
\[
B[(u^k,k) \to (\bz,1)] - B[(u^k,k) \to (0^k,1)] = H_k(B;\bz) \qquad\text{for all } u < \min(z_1,0).
\]
By \cite[Lemma~5.10]{DV24} with $\theta = 0^k$, the limit of the left-hand side as $u \to -\infty$ is the Brownian multi-path Busemann function $\cB^{0^k}(\bz;B)$ of \cite[Section~5.1]{DV24}, almost surely for all $\bz$. So $\cB^{0^k}(\bz;B) = H_k(B;\bz)$.
By (B2), $\fB_0$ is such a sequence. By the Busemann isometry \cite[Theorem~6.8(1)]{DV24}, taken with $a=0$ and $\theta = 0^k$, almost surely $\cB^{0^k}(\bz;\fB_0) = \mathfrak{b}^{0^k}(\bz,0)$ for all $k$ and $\bz$, and this is $\cW_k(\bz,0)$ by (B1).

\emph{Continuity.} By the first step, almost surely $\cW_k(\bx,s) = H_k(\fB_s;\bx)$ for all integers $s$, all $k$ and all $\bx$, and by (B2) the lines of $\fB_s$ are Brownian motions. So $\cW_k(\cdot,s)$ is continuous by Lemma~\ref{lem:GT},
and $|\cW_k(\bx,s)| \le C(1+\|\bx\|)$ with a random $C$ depending on $s$ and $k$. Fix an integer $s$, and for $t>s$ let $M^s_k(\bz,t) = \max_{\bx} [\cW_k(\bx,s) + \cL(\bx,s;\bz,t)]$, so that $\cW_k(\bz,t) = M^s_k(\bz,t) - M^s_k(0^k,t)$ by (B4).
The function maximised is continuous in $(\bx,\bz,t)$. By the first bound of (I6) it is at most $C(1+\|\bx\|) - \|\bx-\bz\|^2/(t-s) + R\,G(\bx,\bz,s,t)^\eta(t-s)^{1/3}$, which tends to $-\infty$ as $\|\bx\| \to \infty$, uniformly for $(\bz,t)$ in compact subsets of $\R^k_\le \times (s,\infty)$;
and at $\bx = \bz$ it is bounded below on such subsets. So on each of them the maximum may be taken over a fixed compact set of $\bx$, and $M^s_k$ is continuous on $\R^k_\le \times (s,\infty)$. Hence so is $\cW_k$, and letting $s \to -\infty$ along the integers gives the first assertion of (i).
The second follows from \eqref{eqn:fB}.

\emph{All times.} By the first step, almost surely \eqref{eqn:highpaths} holds for all rational $t$, all $k$ and all $\bz$. The left-hand side is continuous in $(\bz,t)$ by (i). So is the right-hand side, by (i) and Lemma~\ref{lem:GT}, since $\GT(\bz)$ is compact and depends continuously on $\bz$.
Hence \eqref{eqn:highpaths} holds for all $t$.
\end{proof}

\begin{proof}[Proof of Proposition~\ref{prop:ensemble}]
Parts (i) and (iii) are (B2) at time $t$; the ensemble $\fB_s$, $s<t$, is a function of $\cL$ on times in $(-\infty,s]$. For (ii), the identity \eqref{eqn:evolution} is (B4), with $\cW_k(\cdot,t)$ and $\cW_k(\cdot,s)$ replaced by $H_k(\fB_t;\cdot)$ and $H_k(\fB_s;\cdot)$ according to (B3).
The first $k$ lines of $\fB_t$ are recovered from $H_j(\fB_t;x^j) = \sum_{i \le j} \fB_{t,i}(x)$, $j \le k$, and $H_j(\fB_s;\cdot)$ involves only the first $j$ lines of $\fB_s$. So the first $k$ lines of $\fB_t$ are a function of the first $k$ lines of $\fB_s$ and of $\cL$ on times in $[s,t]$.
The whole ensemble $\fB_s$ is a function of $\cL$ on times in $(-\infty,s]$, and is therefore independent of $\cL$ on times in $[s,t]$ by (I1). The Markov property follows.
\end{proof}

\section{Proof of Theorem~\ref{thm:ALE}: setup and strategy} \label{sec:strategy}
Since the lines in the time-indexed Airy line ensemble are continuous and determined by their partial sums,
the theorem is equivalent to: for all $k\ge2$, $y\in\R$ and $\tau>0$,
\begin{equation}\label{eq:goal}
X_k(y,\tau):=\cL(0^k,0;y^k,\tau)\quad\text{is $\cF^{nw}_\tau$-measurable}
\end{equation}
where $\cF^{nw}_\tau$ is the $\sigma$-field \eqref{eqn:F_tau} generated by the top line up to time $\tau$.

\paragraph{Organisation.} This section describes the strategy. The external results listed in Section~\ref{sec:prelim} are marked \textbf{(I$n$)} where they are used.
Section~\ref{sec:partI} proves the key estimate, a statement about $2k$ Brownian motions.
Section~\ref{sec:partII} transfers that estimate to the Airy line ensemble.
Section~\ref{sec:partIII} is the argument that turns said estimate into measurability, and ends with the proof of Theorem~\ref{thm:ALE}.

\subsection{Strategy}
Fix $k,y,\tau$ and write $X=X_k(y,\tau)$. Let $\pi=(\pi_1,\dots,\pi_k)$ be an optimiser, that is, $k$ disjoint paths from $(0,0)$ to $(y,\tau)$ of total length $X$.

\paragraph{1. Condition on the top line at grid times.} Take times $t_j=j\varepsilon$, $0\le j\le n$, $n\varepsilon=\tau$, and let $\cG_\varepsilon=\sigma(\mathfrak{h}^{nw}(\cdot,t_j):1\le j\le n)\subset\cF^{nw}_\tau$. It suffices to show $\E\Var(X\mid\cG_\varepsilon)\to0$ as $\varepsilon\to0$.

\paragraph{2. Resample one strip at a time.} The landscape restricted to the time strips $[t_{j-1},t_j]$ gives independent pieces $\xi_1,\dots,\xi_n$, and $\mathfrak{h}^{nw}(\cdot,t_j)$ is a function of $\mathfrak{h}^{nw}(\cdot,t_{j-1})$ and $\xi_j$. So given $\cG_\varepsilon$ the strips are conditionally independent, and the Efron--Stein inequality \cite{ES, Ste} applies conditionally:
\[
\Var(X\mid\cG_\varepsilon)\le\sum_j\E\big[(X-X^{(j)})_+^2\mid\cG_\varepsilon\big],
\]
where $X^{(j)}$ is the value of $X$ after strip $j$ is replaced by a conditionally independent copy. The modified landscape $\cL^{(j)}$ is again a directed landscape and it has the same top line at every grid time.

\paragraph{3. The key inequality.} This is the step that turns the resampling of a strip into a statement about a single time. We describe it in some detail; the proof is Lemma~\ref{lem:key}, and Figure~\ref{fig:key} in Section~\ref{sec:partIII} shows the paths involved. Fix a strip $j$ and let
\[
\bu=\pi(t_{j-1}),\qquad \bv=\pi(t_j)
\]
be the positions of the optimiser at the bottom and at the top of the strip. Three facts about the extended landscape are used.
\begin{itemize}
\item[(a)] \emph{Metric composition.} For $r<s<t$, $\cL(\bx,r;\by,t)=\max_{\bz}[\cL(\bx,r;\bz,s)+\cL(\bz,s;\by,t)]$, and the maximum is attained at the position at time $s$ of an optimiser.
\item[(b)] \emph{Several paths against one.} $\cL(\bx,s;\by,t)\le\sum_i\cL(x_i,s;y_i,t)$, because the left-hand side is a maximum over disjoint paths and the right-hand side drops the disjointness. In the other direction, any $k$ disjoint paths from $(x_i,s)$ to $(y_i,t)$ have total length at most $\cL(\bx,s;\by,t)$.
\item[(c)] \emph{The triangle inequality for the top line.} For $s<t$, $\mathfrak{h}^{nw}(y,t)\ge \mathfrak{h}^{nw}(x,s)+\cL(x,s;y,t)$, with equality when $(x,s)$ lies on a geodesic from $(0,0)$ to $(y,t)$.
\end{itemize}
The quantity that appears is the \emph{defect}
\[
m_k(\bz;r):=\sum_{i=1}^k\mathfrak{h}^{nw}(z_i,r)-\cL(0^k,0;\bz,r)\ \ge0,\qquad \bz\in\R^k_\le,
\]
which is non-negative by (b). It measures how much is lost at time $r$ by asking $k$ paths from the root to $z_1,\dots,z_k$ to be disjoint.

\emph{An upper bound for $X$.} By (a), applied at the two times $t_{j-1}$ and $t_j$ along the optimiser,
\[
X=\cL(0^k,0;\bu,t_{j-1})+\cL(\bu,t_{j-1};\bv,t_j)+\cL(\bv,t_j;y^k,\tau).
\]
For the middle term, (b) and then (c) give
\[
\cL(\bu,t_{j-1};\bv,t_j)\le\sum_i\cL(u_i,t_{j-1};v_i,t_j)\le\sum_i\big[\mathfrak{h}^{nw}(v_i,t_j)-\mathfrak{h}^{nw}(u_i,t_{j-1})\big].
\]
The first term is $\sum_i\mathfrak{h}^{nw}(u_i,t_{j-1})-m_k(\bu;t_{j-1})$ by the definition of the defect. The heights at time $t_{j-1}$ cancel, and
\begin{equation}\label{eq:strat-upper}
X\le\sum_i\mathfrak{h}^{nw}(v_i,t_j)-m_k(\bu;t_{j-1})+\cL(\bv,t_j;y^k,\tau).
\end{equation}

\emph{A lower bound for $X^{(j)}$.} Now work in the resampled landscape $\cL^{(j)}$. It agrees with $\cL$ on times in $[0,t_{j-1}]$ and on times in $[t_j,\tau]$, and it has the same top line $\mathfrak{h}^{nw}$ at the grid times, in particular at $t_{j-1}$ and $t_j$. Inside the strip it is different, and the optimiser of $\cL^{(j)}$ need not pass through $\bu$ or $\bv$. We do not need to know it: any admissible family of paths gives a lower bound for $X^{(j)}$. We build one from three pieces. Above the strip we keep $\pi$, from $(\bv,t_j)$ to $(y^k,\tau)$; its length there is $\cL(\bv,t_j;y^k,\tau)$, the same in both landscapes. Inside the strip we want $k$ disjoint paths ending at $v_1,\dots,v_k$ that are as long as (c) allows. For this let $g_i$ be a geodesic \emph{of $\cL^{(j)}$} from $(0,0)$ to $(v_i,t_j)$, and let
\[
u_i'=g_i(t_{j-1})
\]
be the point where it enters the strip. Since $(u_i',t_{j-1})$ lies on a geodesic from the root, (c) holds with equality in $\cL^{(j)}$: the part of $g_i$ inside the strip has length exactly $\mathfrak{h}^{nw}(v_i,t_j)-\mathfrak{h}^{nw}(u_i',t_{j-1})$. Here we used that the top line of $\cL^{(j)}$ at the two grid times is again $\mathfrak{h}^{nw}$. Below the strip we do not use the $g_i$, which may well coalesce there. Instead we take an optimiser from $(0^k,0)$ to $(\bu',t_{j-1})$; it has length $\cL(0^k,0;\bu',t_{j-1})=\sum_i\mathfrak{h}^{nw}(u_i',t_{j-1})-m_k(\bu';t_{j-1})$, again the same in both landscapes.

\emph{Suppose the parts of $g_1,\dots,g_k$ inside the strip are pairwise disjoint.} Then the three pieces fit together into $k$ disjoint paths from $(0^k,0)$ to $(y^k,\tau)$ in $\cL^{(j)}$, and by (a) and (b) their total length is a lower bound for $X^{(j)}$. The heights at time $t_{j-1}$ cancel as before, and
\begin{equation}\label{eq:strat-lower}
X^{(j)}\ge\sum_i\mathfrak{h}^{nw}(v_i,t_j)-m_k(\bu';t_{j-1})+\cL(\bv,t_j;y^k,\tau).
\end{equation}

\emph{Subtracting.} The first and last terms of \eqref{eq:strat-upper} and \eqref{eq:strat-lower} are identical, so
\[
X-X^{(j)}\le m_k(\bu';t_{j-1})-m_k(\bu;t_{j-1}).
\]
Everything that happens inside the strip has disappeared. This is the reason for conditioning on the top line at the grid times: the heights $\mathfrak{h}^{nw}(v_i,t_j)$ are common to $\cL$ and $\cL^{(j)}$. What is left is a comparison of the defect at the single time $t_{j-1}$, computed in the original landscape, at two points: the position $\bu$ of the optimiser, and the point $\bu'$. The resampled strip enters only through the location of $\bu'$.

\emph{Consequences.} A strip is short, so $\bu'$ is close to $\bu$. Paths of the landscape move by about $\varepsilon^{2/3}$ over a time $\varepsilon$, and with $\Delta$ equal to $\varepsilon^{2/3}$ up to a small power of $\varepsilon$ we get $|u_i'-v_i|\le3\Delta/8$ and $|v_i-u_i|\le\Delta/4$, hence $|u_i'-u_i|\le\Delta$ (Lemma~\ref{lem:reg}). Two things can then go wrong.
\begin{itemize}
\item The construction can fail because the parts of the $g_i$ inside the strip meet. Each of them stays within $3\Delta/8$ of its endpoint $v_i$, so this is excluded when the points $v_i=\pi_i(t_j)$ are more than $\Delta$ apart. The first bad event is therefore that two of the paths $\pi_i$ are within $\Delta$ of each other at time $t_j$.
\item The construction can succeed but give a positive bound. This requires that the defect at time $r=t_{j-1}$ can be increased by moving the points $\pi(r)$ by at most $\Delta$. The second bad event is
\[
E_k(r,\Delta):=\big\{m_k(\bz';r)>m_k(\pi(r);r)\text{ for some }\bz'\in\R^k_\le\text{ with }|z'_i-\pi_i(r)|\le\Delta\ \forall i\big\},\quad r=t_{j-1}.
\]
\end{itemize}
Outside the two bad events $X-X^{(j)}\le0$, so $(X-X^{(j)})_+=0$ and the strip contributes nothing to the Efron--Stein sum. No lower bound on $X-X^{(j)}$ is needed, because only the positive part enters; by the symmetry between $\cL$ and $\cL^{(j)}$ the same argument shows that in fact $X=X^{(j)}$ with high probability. On the bad events we use only the a priori bound that $|X-X^{(j)}|$ is of order $\varepsilon^{1/3}$ (Lemma~\ref{lem:apriori}), which reflects that the landscape changes by about $\varepsilon^{1/3}$ over a time $\varepsilon$.

\paragraph{4. The estimate.} Both bad events have probability at most $(\Delta\cdot\rho^{-2/3})^{1-\eta}$, where $\rho$ is the distance of the time from $\{0,\tau\}$. Summing over the strips gives, heuristically, $\E\Var(X\mid\cG_\varepsilon)\lesssim\sum_j\varepsilon^{2/3}(\varepsilon^{2/3}\rho_j^{-2/3})^{1-\eta}\approx\varepsilon^{1/3}$. The rigorous version, Theorem~\ref{thm:cond}, loses small powers of $\varepsilon$ and treats the strips near the two endpoints separately. It gives the bound $\varepsilon^{2\eta}$, which is all that is needed. Any exponent above $1/2$ in place of $1-\eta$ would do.

\paragraph{5. Why the estimate holds.} At a fixed time $r$ the defect $m_k$ is a minimum, over Gelfand--Tsetlin patterns, of sums of gaps between consecutive lines of $\fA_r$. The location $\pi(r)$ is the common top row of two such patterns, which together maximise an explicit function of two independent Airy line ensembles, one from each end. The entries of the two patterns are the \emph{beads}; in the bead configurations of Section~\ref{sec:partI} the common row is level $k$, the middle level. The event $E_k$ forces two beads to be within $\Delta$. The top $k$ lines of an Airy line ensemble are comparable to Brownian motions on compact windows, so everything reduces to: \emph{for $k$ disjoint paths across $2k$ independent Brownian motions, two beads of the optimiser are within $\Delta$ with probability at most $\Delta\log^{c}(1/\Delta)$.} This is Theorem~\ref{thm:beads}. Its proof compares the optimiser with configurations in which a few beads of a cluster are moved into a bead-free region. Whatever the shape of the cluster, such moves are available on both sides at every scale and each costs a factor (inner scale)/(outer scale).

\section{Proof of Theorem~\ref{thm:ALE}: bead configurations and Brownian estimates} \label{sec:partI}
\subsection{The bead problem}

Fix $k\ge2$. Levels are $\ell=1,\dots,2k-1$ and level $\ell$ carries $n_\ell=\min(\ell,2k-\ell)$ beads. A \emph{bead configuration} on a closed interval $I$ is a family $x=(x_{\ell,p})$, $1\le p\le n_\ell$, of points of $I$ such that
\begin{equation}\label{eq:interlace}
x_{\ell+1,p}\le x_{\ell,p}\le x_{\ell+1,p+1}\quad(\ell<k,\ 1\le p\le\ell),\qquad x_{\ell,p}\le x_{\ell+1,p}\le x_{\ell,p+1}\quad(\ell\ge k,\ 1\le p\le n_{\ell+1}).
\end{equation}
$\cD_k(I)$ is the set of bead configurations. For continuous functions $D=(D_1,\dots,D_{2k-1})$ on $I$ put
\[
\Psi_D(x)=\sum_{\ell=1}^{2k-1}\sum_{p=1}^{n_\ell}D_\ell(x_{\ell,p}).
\]
A \emph{bead} is an index $(\ell,p)$; its position is $x_{\ell,p}$. Two beads are different if their indices are.

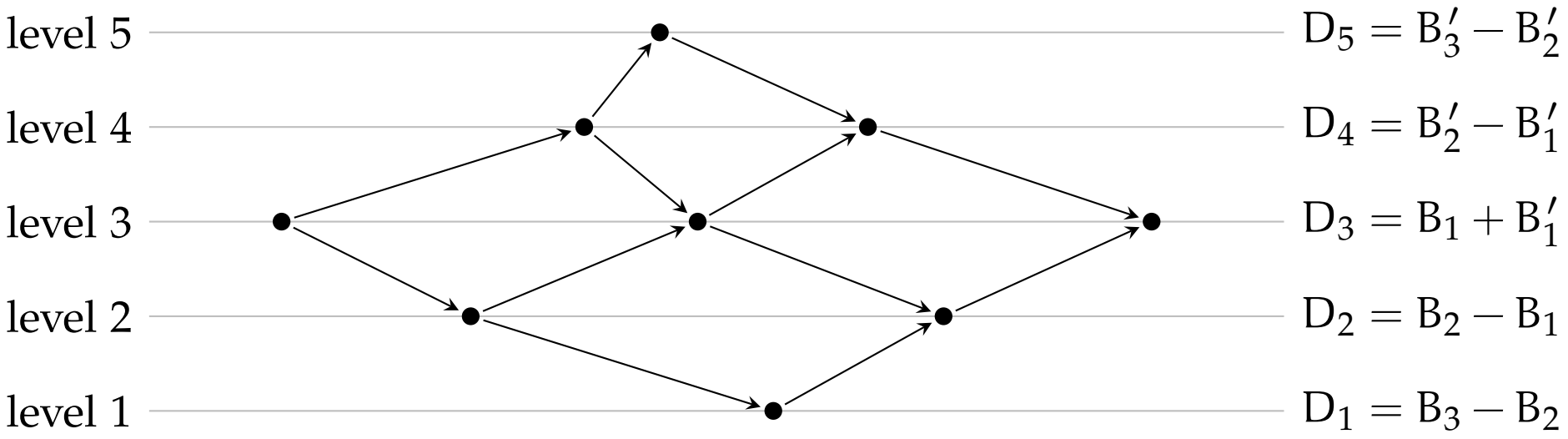
\begin{figure}[ht]
\centering
\begin{tikzpicture}[x=1.5cm,y=0.75cm,>=stealth]
\foreach \l/\name in {1/{$D_1=B_3-B_2$},2/{$D_2=B_2-B_1$},3/{$D_3=B_1+B_1'$},4/{$D_4=B_2'-B_1'$},5/{$D_5=B_3'-B_2'$}}{
  \draw[gray!50] (0.3,\l)--(6.3,\l);
  \node[left] at (0.3,\l) {\small level \l};
  \node[right] at (6.3,\l) {\small \name};
}
\coordinate (a11) at (3.6,1);
\coordinate (a21) at (2.0,2); \coordinate (a22) at (4.5,2);
\coordinate (a31) at (1.0,3); \coordinate (a32) at (3.2,3); \coordinate (a33) at (5.6,3);
\coordinate (a41) at (2.6,4); \coordinate (a42) at (4.1,4);
\coordinate (a51) at (3.0,5);
\foreach \s/\e in {a21/a11,a11/a22,a31/a21,a21/a32,a32/a22,a22/a33,a31/a41,a41/a32,a32/a42,a42/a33,a41/a51,a51/a42}{
  \draw[->,shorten >=3pt,shorten <=3pt] (\s)--(\e);
}
\foreach \p in {a11,a21,a22,a31,a32,a33,a41,a42,a51}{ \fill (\p) circle (2pt); }
\end{tikzpicture}
\caption{The bead pattern for $k=3$, with positions on the horizontal axis. Level $\ell$ carries $n_\ell$ beads and the function $D_\ell$. An arrow from one bead to another is one of the inequalities \eqref{eq:interlace}. In Section~\ref{sec:partII}, level $k$ is the vector $z$ of optimiser locations and the levels below and above it are two Gelfand--Tsetlin patterns. For $k=2$ there are four beads, with $x_{2,1}\le x_{1,1},x_{3,1}\le x_{2,2}$, and $\Psi_D$ is the function in \cite[Lemma~8.11]{DZ}.}
\label{fig:beads}
\end{figure}

\paragraph{Brownian case.} $B_1,\dots,B_k,B_1',\dots,B_k'$ are independent two-sided Brownian motions with diffusion coefficient $2$, and
\begin{equation}\label{eq:DBM}
D_k=B_1+B_1',\qquad D_{k-j}=B_{j+1}-B_j,\qquad D_{k+j}=B'_{j+1}-B'_j\qquad(1\le j\le k-1).
\end{equation}
Each $D_\ell$ is a Brownian motion with diffusion coefficient $4$. If $|\ell-\ell'|\ge2$ then $D_\ell$ and $D_{\ell'}$ are independent. If $|\ell-\ell'|=1$ their covariance is $-2$ per unit time. In path language, $\Psi_D$ is (up to a constant) the weight of $k$ disjoint paths across the $2k$ lines $B_k,\dots,B_1,B_1',\dots,B_k'$ and the beads are the jump times; this picture is not used in the proofs. Figure~\ref{fig:beads} shows the pattern for $k=3$.

\subsection{The event \texorpdfstring{$G_\Delta$}{G} and the theorem}

Let $\Delta\in(0,2^{-6}]$. Put $\kappa_m=2^m\Delta$ and let $m_*$ be the largest $m$ with $\kappa_m\le\tfrac12$. Let $u_i=i\Delta$ for the integers $i$ with $u_i\in[-1-2\Delta,1)$; there are at most $3/\Delta$ of them. Put
\[
J_m(i)=[u_i-\kappa_m,u_i+\kappa_m]\subset[-2,2],\qquad\Omega_m=16\sqrt{\kappa_m\log(1/\Delta)}.
\]
\paragraph{Oscillation.} For a real function $f$ and an interval $I$, the \emph{oscillation} of $f$ on $I$ is
\[
\osc_If=\sup_{x,y\in I}|f(x)-f(y)|=\sup_If-\inf_If.
\]
We record two facts. First, directly from the definition,
\begin{equation}\label{eq:oscinc}
f(x)-f(v)\le\osc_If\qquad\text{for all }x,v\in I.
\end{equation}
Second, let $B$ be a Brownian motion with diffusion coefficient $\sigma^2$, that is, $\operatorname{Var}(B(t)-B(s))=\sigma^2|t-s|$, and let $I=[a,a+L]$. Then for $\Omega\ge0$,
\begin{equation}\label{eq:oscBM}
\PP(\osc_IB>\Omega)\le2\exp\Big(-\frac{\Omega^2}{8\sigma^2L}\Big).
\end{equation}
Indeed, if $\osc_IB>\Omega$ then $|B(x)-B(y)|>\Omega$ for some $x,y\in I$, so $|B(x)-B(a)|>\Omega/2$ or $|B(y)-B(a)|>\Omega/2$. Hence $\sup_I(B-B(a))>\Omega/2$ or $\sup_I(B(a)-B)>\Omega/2$. By the reflection principle each supremum has the law of $|N|$ with $N$ centred Gaussian of variance $\sigma^2L$, and $\PP(|N|>u)\le\exp(-u^2/(2\sigma^2L))$ for $u\ge0$. Taking $u=\Omega/2$ and adding the two probabilities gives \eqref{eq:oscBM}.

The following events are defined for continuous $D=(D_\ell)$ on $[-2,2]$ and depend only on increments of $D$.
\begin{itemize}
\item $\cO$: $\ \osc_{J_m(i)}D_\ell\le\Omega_m$ for all $\ell$, all $i$ and all $1\le m\le m_*$.
\item For $1\le a<b\le m_*$, with $v=u_i+\kappa_a$ and $L=\kappa_b-\kappa_a$, $\ \mathsf R(i,a,b)$ is the event that (R1) or (R2) holds:
\begin{itemize}
\item[(R1)] there are levels $\ell_1,\ell_2$ with $|\ell_1-\ell_2|\ge2$ such that $\sup_{v\le y\le v+L}[D_{\ell}(y)-D_{\ell}(v)]\le\Omega_a$ for both $\ell=\ell_1$ and $\ell=\ell_2$;
\item[(R2)] there are levels $\ell,\ell'$ with $|\ell-\ell'|=1$ such that
$\sup_{v\le y_1\le y\le v+L}\big[D_\ell(y_1)-D_\ell(v)+D_{\ell'}(y)-D_{\ell'}(v)\big]\le2\Omega_a$.
\end{itemize}
\item With $v=u_i-\kappa_a$ and the same $L$, $\ \mathsf L(i,a,b)$ is the event that (L1) or (L2) holds:
\begin{itemize}
\item[(L1)] there are $\ell_1,\ell_2$ with $|\ell_1-\ell_2|\ge2$ such that $\sup_{v-L\le y\le v}[D_{\ell}(y)-D_{\ell}(v)]\le\Omega_a$ for both $\ell=\ell_1$ and $\ell=\ell_2$;
\item[(L2)] there are $\ell,\ell'$ with $|\ell-\ell'|=1$ such that
$\sup_{v-L\le y\le y_1\le v}\big[D_\ell(y)-D_\ell(v)+D_{\ell'}(y_1)-D_{\ell'}(v)\big]\le2\Omega_a$.
\end{itemize}
\item A \emph{run partition} is a partition of $\{1,\dots,m_*\}$ into at most $k^2-1$ intervals $[a_j,b_j]$ of consecutive integers (see Figure~\ref{fig:scales} for how these arise).
\[
G_i=\bigcup_{\text{run partitions}}\ \bigcap_{j:\,b_j>a_j}\big(\mathsf R(i,a_j,b_j)\cap\mathsf L(i,a_j,b_j)\big),\qquad G_\Delta=\cO^c\cup\bigcup_iG_i.
\]
\end{itemize}

\begin{theorem}\label{thm:beads}
Let $k\ge2$ and $\Delta\in(0,2^{-6}]$.
\begin{enumerate}
\item[(a)] (Deterministic.) Let $I\supseteq[-2,2]$ be a closed interval, $D$ continuous on $I$, and $x$ a maximiser of $\Psi_D$ over $\cD_k(I)$. If two different beads of $x$ are within $\Delta$ of each other and one of them is in $[-1,1)$, then $D|_{[-2,2]}\in G_\Delta$.
\item[(b)] (Probabilistic.) In the Brownian case \eqref{eq:DBM}, $\ \PP(D\in G_\Delta)\le C_k\,\Delta\,\log^{3k^2}(1/\Delta)$.
\end{enumerate}
\end{theorem}

\paragraph{How the proof works.}
Theorem~\ref{thm:beads} asks for a probability of order $\Delta$, up to logarithms, and there are of order $1/\Delta$ locations $u_i$.
So what has to be shown is that $G_i$ has probability of order $\Delta^2$ for each $i$.
Consider first a close pair that is isolated: the two beads lie in $J_1(i)$ and no other bead lies in $J_{m_*}(i)$.
Then the two beads may be moved, separately or together, anywhere in $J_{m_*}(i)$, and optimality says that the two functions $D_\ell$
that carry them do not exceed, throughout $J_{m_*}(i)$, the values they take in $J_1(i)$.
On $\cO$ these values are within $\Omega_1$ of the values at the endpoints of $J_1(i)$, so the events $\mathsf R(i,1,m_*)$ and $\mathsf L(i,1,m_*)$ hold:
on each side, two functions stay below a level of order $\sqrt{\Delta}$ for a distance of order $1$.
For Brownian motions this has probability of order $\Delta$ on each side, up to a logarithm, and so $\Delta^2$ in all.
A pair is needed for this. A single bead would constrain one function on each side and give only $\Delta$, which does not survive the sum over $i$.

In general, other beads lie in $J_{m_*}(i)$ and block these moves, and nothing is known about where they are.
The definition of $G_i$ is designed to make this irrelevant.
Let $S_m$ be the set of beads in $J_m(i)$. It contains the close pair; it increases with $m$, and since there are only $k^2$ beads, it changes at most $k^2-2$ times.
So the maximal intervals of $m$ on which $S_m$ is constant form a run partition.
On a run $[a,b]$ with $b>a$ the cluster $S_a$ lies in $J_a(i)$ and there are no beads in $J_b(i) \setminus J_a(i)$.
Lemma~\ref{lem:moves} shows that, whatever the cluster looks like, it has two beads that can be moved into this region on the right and two on the left.
On each side there are either two beads on non-adjacent levels, each moved alone, which gives (R1) on the right or (L1) on the left,
or two beads on adjacent levels moved together, which gives (R2) or (L2).
Thus $\mathsf R(i,a,b)$ and $\mathsf L(i,a,b)$ hold on every run, and this is part (a).

For part (b), each of these two events has probability of order $\Omega_a^2/\kappa_b$, that is, $2^{-(b-a)}$ up to a logarithm.
The event $\cO$ has served to express them through increments of $D$ outside $J_a(i)$, so the events of different runs concern disjoint regions and are independent.
Their probabilities multiply and the product telescopes: the exponents $b_j-a_j$ add up to $m_*$ minus the number of runs,
which gives $4^{-m_*}$, of order $\Delta^2$, times a constant depending only on $k$.
So the bound for an isolated pair holds for every arrangement of the other beads, and no analysis of the possible shapes of the cluster is needed.
The run partition is not known in advance, but there are at most $m_*^{k^2}$ of them, a power of $\log(1/\Delta)$, which is why $G_i$ is a union over run partitions.

The remaining subsections carry this out. The next three prove part (a): the order on beads, the moves of Lemma~\ref{lem:moves}, and the multi-scale argument itself, illustrated in Figure~\ref{fig:scales}.
The last two prove part (b).

\subsection{The order on beads}

Call the inequalities \eqref{eq:interlace} \emph{generating relations} and write $a\to b$ if ``$x_a\le x_b$'' is one of them. Every generating relation joins adjacent levels. Let $\preceq$ be the reflexive and transitive closure of $\to$. It is a partial order on beads (it is antisymmetric because there are configurations with all positions distinct), and $a\preceq b$ implies $x_a\le x_b$ in every configuration. The following lemma is clear.

\begin{lemma}\label{lem:order}
Two beads on the same level or on adjacent levels are comparable. Hence two incomparable beads are on levels differing by at least $2$.
\end{lemma}

\subsection{Moves that are always allowed}

The only information a maximiser $x$ provides is that $\Psi_D(x')\le\Psi_D(x)$ for every $x'\in\cD_k(I)$.
This is useful when $x'$ differs from $x$ in very few beads, because then all other terms cancel.
For instance, if $x'$ is obtained by moving one bead $c$ from $x_c$ to $y$, the inequality reads $D_{\ell(c)}(y)\le D_{\ell(c)}(x_c)$.
But it may be used only if $x'$ is again a bead configuration, that is, if the move does not violate \eqref{eq:interlace},
and that depends on where the neighbours of $c$ in the order $\preceq$ are.
So the question is which moves are admissible whatever the configuration looks like.

\begin{figure}[ht]
\centering
\begin{tikzpicture}[x=0.85cm,y=0.62cm,>=stealth,
  rel/.style={->,gray!70,shorten >=3pt,shorten <=3pt},
  mv/.style={->,very thick,red!75!black,shorten >=3.5pt,shorten <=3.5pt}]
\newcommand{\beadframe}{%
  \fill[gray!22] (1.3,0.45) rectangle (3.2,5.55);
  \fill[red!9] (3.2,0.45) rectangle (4.8,5.55);
  \foreach \l in {1,...,5}{ \draw[gray!45] (0,\l)--(7.8,\l); }
  \draw[gray] (1.3,0.45)--(1.3,5.55) (3.2,0.45)--(3.2,5.55);
  \draw[gray,densely dashed] (4.8,0.45)--(4.8,5.55);
  \node[below] at (1.3,0.45) {$\alpha$};
  \node[below] at (3.2,0.45) {$\beta$};
  \node[below] at (4.8,0.45) {$\beta'$};
  \node[above] at (2.25,5.55) {$J$};
  \node[above] at (4.0,5.55) {\small no beads};
  \foreach \s/\e in {a21/a11,a11/a22,a31/a21,a21/a32,a32/a22,a22/a33,a31/a41,a41/a32,a32/a42,a42/a33,a41/a51,a51/a42}{
    \draw[rel] (\s)--(\e);
  }
  \foreach \p in {a11,a21,a22,a31,a32,a33,a41,a42,a51}{ \fill (\p) circle (2pt); }
}
\begin{scope}
\foreach \l in {1,...,5}{ \node[left] at (0,\l) {\small$\ell=\l$}; }
\coordinate (a11) at (2.9,1);
\coordinate (a21) at (2.0,2); \coordinate (a22) at (5.4,2);
\coordinate (a31) at (0.5,3); \coordinate (a32) at (2.6,3); \coordinate (a33) at (7.3,3);
\coordinate (a41) at (1.7,4); \coordinate (a42) at (6.6,4);
\coordinate (a51) at (5.9,5);
\beadframe
\fill[red!75!black] (a11) circle (2.6pt) (a32) circle (2.6pt);
\draw[red!75!black,thick,fill=white] (4.3,1) circle (2.6pt) (4.1,3) circle (2.6pt);
\draw[mv] (a11)--(4.3,1);
\draw[mv] (a32)--(4.1,3);
\node[below,red!75!black] at (2.9,0.95) {$c$};
\node[above left,red!75!black] at (2.65,2.95) {$c'$};
\node[below,red!75!black] at (4.3,0.95) {$y$};
\node[align=center] at (3.9,-1.3) {\small(i) two maximal elements $c,c'$:\\\small either one moves alone};
\end{scope}
\begin{scope}[shift={(9.3,0)}]
\coordinate (a11) at (2.8,1);
\coordinate (a21) at (2.0,2); \coordinate (a22) at (6.3,2);
\coordinate (a31) at (1.6,3); \coordinate (a32) at (5.6,3); \coordinate (a33) at (7.4,3);
\coordinate (a41) at (5.1,4); \coordinate (a42) at (6.8,4);
\coordinate (a51) at (6.1,5);
\beadframe
\fill[red!75!black] (a11) circle (2.6pt) (a21) circle (2.6pt);
\draw[red!75!black,thick,fill=white] (4.4,1) circle (2.6pt) (3.8,2) circle (2.6pt);
\draw[mv] (a11)--(4.4,1);
\draw[mv] (a21)--(3.8,2);
\draw[->,red!75!black,thick,shorten >=3.5pt,shorten <=3.5pt] (3.8,2)--(4.4,1);
\node[below,red!75!black] at (2.8,0.95) {$c$};
\node[above,red!75!black] at (2.0,2.05) {$c_1$};
\node[below,red!75!black] at (4.4,0.95) {$y$};
\node[above,red!75!black] at (3.8,2.05) {$y_1$};
\node[align=center] at (3.9,-1.3) {\small(ii) unique maximal element $c$:\\\small the pair $c_1\to c$ moves together};
\end{scope}
\end{tikzpicture}
\caption{The right moves of Lemma~\ref{lem:moves} for $k=3$. Beads are drawn as in Figure~\ref{fig:beads}; grey arrows are the generating relations. The set $S$ consists of the beads in $J=[\alpha,\beta]$ (dark band) and there are no beads in $(\beta,\beta']$ (light band). Left: $S$ has the two maximal elements $c=(1,1)$ and $c'=(3,2)$, on levels $1$ and $3$. Every bead above $c$ or $c'$ in the order lies beyond $\beta'$, so each of them may be moved alone to any point of $(\beta,\beta']$; in the Brownian case $D_1$ and $D_3$ are independent. Right: $S$ has the unique maximal element $c=(1,1)$, and $c_1=(2,1)$ satisfies $c_1\to c$. The two may be moved to any $y_1\le y$ in $(\beta,\beta']$, keeping the relation between them (red arrow); they are on adjacent levels, so $D_2$ and $D_1$ are correlated. The left moves are the mirror image.}
\label{fig:moves}
\end{figure}
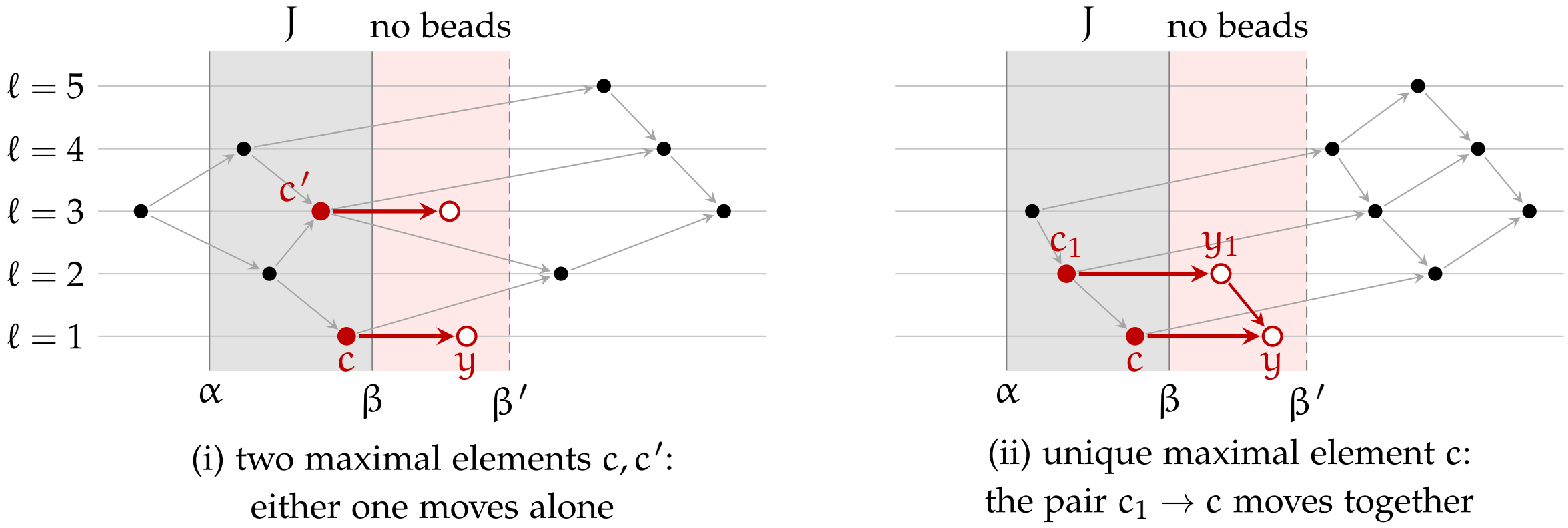

We need the answer in the situation described after Theorem~\ref{thm:beads}: a cluster $S$ of at least two beads lies in an interval $J$,
and next to $J$ on either side there is a region free of beads.
Lemma~\ref{lem:moves} shows that on each side such a cluster always has either two beads that may each be moved alone anywhere into the free region,
or two beads on adjacent levels that may be moved into it together; see Figure~\ref{fig:moves}.
The inequalities that optimality then gives are recorded in \eqref{eq:sR}--\eqref{eq:cL}, after the proof.

Let $x\in\cD_k(I)$, let $J=[\alpha,\beta]\subset I$, and let $S$ be the set of beads with position in $J$. Assume $|S|\ge2$. Maximal and minimal refer to $(S,\preceq)$.

\begin{lemma}\label{lem:moves}
\emph{Right moves.} Suppose $\beta'>\beta$, $\beta'\in I$, and no bead of $x$ has position in $(\beta,\beta']$.
\begin{enumerate}
\item[(i)] If $S$ has two different maximal elements $c,c'$, then their levels differ by at least $2$, and moving either of them to any point of $(\beta,\beta']$, leaving all other beads fixed, gives an element of $\cD_k(I)$.
\item[(ii)] If $S$ has a unique maximal element $c$, there is $c_1\in S$ with $c_1\to c$ (so on an adjacent level) such that for all $\beta<y_1\le y\le\beta'$, moving $c_1$ to $y_1$ and $c$ to $y$, leaving all other beads fixed, gives an element of $\cD_k(I)$.
\end{enumerate}
\emph{Left moves.} Suppose $\alpha'<\alpha$, $\alpha'\in I$, and no bead has position in $[\alpha',\alpha)$.
\begin{enumerate}
\item[(i$'$)] If $S$ has two different minimal elements, their levels differ by at least $2$ and either may be moved to any point of $[\alpha',\alpha)$.
\item[(ii$'$)] If $S$ has a unique minimal element $d$, there is $d_1\in S$ with $d\to d_1$ such that for all $\alpha'\le y\le y_1<\alpha$, $d$ may be moved to $y$ and $d_1$ to $y_1$.
\end{enumerate}
\end{lemma}

Figure~\ref{fig:moves} shows the two kinds of right moves.

\begin{proof}
We prove the statements for right moves; the others follow by reversing all inequalities.

\emph{Preliminary.} If $c$ is maximal in $S$ and $c\to e$, then $e\notin S$, so $x_e\notin J$. As $x_e\ge x_c\ge\alpha$, this gives $x_e>\beta$, and since $(\beta,\beta']$ has no beads, $x_e>\beta'$.

(i) $c$ and $c'$ are different maximal elements, hence incomparable, and Lemma~\ref{lem:order} gives the claim about levels. Move $c$ to $y\in(\beta,\beta']$. A generating relation not involving $c$ is unaffected. A relation $c\to e$ holds because $x_e>\beta'\ge y$. A relation $a\to c$ holds because $x_a\le x_c\le\beta<y$.

(ii) Let $c_1$ be a maximal element of $S\setminus\{c\}$. Since $c$ is the only maximal element of the finite poset $S$, we have $c_1\prec c$, so there is a chain $c_1\to e_1\to\dots\to c$ of generating relations. Then $x_{c_1}\le x_{e_1}\le x_c$, so $x_{e_1}\in J$ and $e_1\in S$. Also $e_1\succ c_1$, so by the choice of $c_1$, $e_1=c$. Thus $c_1\to c$. Next, if $c_1\to e$ and $e\ne c$ then $e\notin S$ (otherwise $e\in S\setminus\{c\}$ lies strictly above $c_1$), so $x_e>\beta'$ as in the preliminary step.

Now move $c_1$ to $y_1$ and $c$ to $y$, where $\beta<y_1\le y\le\beta'$. We verify that every generating relation involving a moved bead continues to hold. $c_1\to c$: $y_1\le y$. $c_1\to e$ with $e\ne c$: $y_1\le\beta'<x_e$. $c\to e$: $y\le\beta'<x_e$. $a\to c_1$: here $a\ne c$ by antisymmetry, so $a$ is not moved and $x_a\le x_{c_1}\le\beta<y_1$. $a\to c$ with $a\ne c_1$: $a$ is not moved and $x_a\le x_c\le\beta<y$.
\end{proof}

If $x$ maximises $\Psi_D$, no admissible move increases $\Psi_D$. Hence, in the four cases of Lemma~\ref{lem:moves},
\begin{align}
&\text{(i)}\quad D_{\ell(c)}(y)\le D_{\ell(c)}(x_c)\ \text{ for }\beta<y\le\beta',\text{ and the same for }c';\label{eq:sR}\\
&\text{(ii)}\quad D_{\ell(c_1)}(y_1)+D_{\ell(c)}(y)\le D_{\ell(c_1)}(x_{c_1})+D_{\ell(c)}(x_c)\ \text{ for }\beta<y_1\le y\le\beta';\label{eq:cR}\\
&\text{(i$'$)}\quad D_{\ell(d)}(y)\le D_{\ell(d)}(x_d)\ \text{ for }\alpha'\le y<\alpha,\text{ and the same for }d';\label{eq:sL}\\
&\text{(ii$'$)}\quad D_{\ell(d)}(y)+D_{\ell(d_1)}(y_1)\le D_{\ell(d)}(x_d)+D_{\ell(d_1)}(x_{d_1})\ \text{ for }\alpha'\le y\le y_1<\alpha.\label{eq:cL}
\end{align}

\subsection{Proof of Theorem~\ref{thm:beads}(a)}

Let $x$ be a maximiser with two different beads within $\Delta$, one of them in $[-1,1)$. The left one of the two lies in $[-1-\Delta,1)$; choose $i$ with this bead in $[u_i,u_{i+1})$. Then $u_i\in[-1-2\Delta,1)$ and both beads lie in $[u_i,u_i+2\Delta]\subset J_1(i)$.

\begin{figure}[ht]
\centering
\begin{tikzpicture}[x=0.82cm,y=0.5cm,>=stealth]
\fill[gray!22] (-2.7,-0.5) rectangle (2.7,7.6);
\fill[red!9] (-4.5,-0.5) rectangle (-2.7,7.6);
\fill[red!9] (2.7,-0.5) rectangle (4.5,7.6);
\draw[->] (-7,0)--(7,0);
\draw (0,0.18)--(0,-0.18);
\node[below] at (-0.25,-0.5) {\small$u_i$};
\draw[gray] (-2.7,-0.5)--(-2.7,7.6) (2.7,-0.5)--(2.7,7.6);
\draw[gray,densely dashed] (-4.5,-0.5)--(-4.5,7.6) (4.5,-0.5)--(4.5,7.6);
\node[below] at (2.7,-0.5) {\small$u_i+\kappa_a$};
\node[below] at (4.5,-0.5) {\small$u_i+\kappa_b$};
\node[below] at (-2.7,-0.5) {\small$u_i-\kappa_a$};
\node[below] at (-4.5,-0.5) {\small$u_i-\kappa_b$};
\foreach \m/\c in {1/black,2/black,3/red!75!black,4/red!75!black,5/red!75!black,6/black,7/black}{
  \pgfmathsetmacro{\p}{0.9*\m}
  \draw[thick,\c] (-\p,\m)--(\p,\m);
  \draw[thick,\c] (-\p,\m-0.22)--(-\p,\m+0.22) (\p,\m-0.22)--(\p,\m+0.22);
  \node[right] at (6.45,\m) {\small$J_{\m}(i)$};
}
\foreach \x in {0.2,0.65,2.3,-5.0}{
  \draw[gray,densely dotted] (\x,0)--(\x,7.6);
  \fill (\x,0) circle (2.3pt);
}
\foreach \m/\n in {1/2,2/2,3/3,4/3,5/3,6/4,7/4}{ \node at (8.3,\m) {\small$\n$}; }
\node at (8.3,8.1) {\small$|S_m|$};
\draw[decorate,decoration={brace,mirror,amplitude=4pt}] (8.75,0.7)--(8.75,2.3);
\draw[decorate,decoration={brace,mirror,amplitude=4pt},red!75!black] (8.75,2.7)--(8.75,5.3);
\draw[decorate,decoration={brace,mirror,amplitude=4pt}] (8.75,5.7)--(8.75,7.3);
\node[right] at (9.0,1.5) {\small$[1,2]$};
\node[right,red!75!black] at (9.0,4) {\small$[a,b]=[3,5]$};
\node[right] at (9.0,6.5) {\small$[6,7]$};
\draw[->,very thick,red!75!black] (2.85,8.3)--(4.4,8.3);
\draw[->,very thick,red!75!black] (-2.85,8.3)--(-4.4,8.3);
\node[above] at (3.6,8.4) {\small right moves};
\node[above] at (-3.6,8.4) {\small left moves};
\node[above] at (-1.3,7.6) {\small$J_a(i)$};
\node[below] at (0.9,-1.35) {\small close pair};
\draw[->,gray] (0.75,-1.4)--(0.45,-0.25);
\end{tikzpicture}
\caption{The multi-scale construction in the proof of Theorem~\ref{thm:beads}(a), not to scale: the half-length $\kappa_m=2^m\Delta$ of $J_m(i)$ doubles with $m$. The dots on the axis are the positions of the beads near $u_i$; the two in $J_1(i)$ are the close pair. $S_m$ is the set of beads in $J_m(i)$. Here $S_m$ changes at $m=3$ and at $m=6$, so the run partition is $\{[1,2],[3,5],[6,7]\}$. For the run $[a,b]=[3,5]$ the cluster $S_a=S_b$ lies in $J_a(i)$ (dark band) and there are no beads in $J_b(i)\setminus J_a(i)$ (light bands). Lemma~\ref{lem:moves} is applied with $J=J_a(i)$: the right moves into $(u_i+\kappa_a,u_i+\kappa_b]$ give the event $\mathsf R(i,a,b)$ and the left moves into $[u_i-\kappa_b,u_i-\kappa_a)$ give $\mathsf L(i,a,b)$. Both regions have length $L=\kappa_b-\kappa_a$.}
\label{fig:scales}
\end{figure}
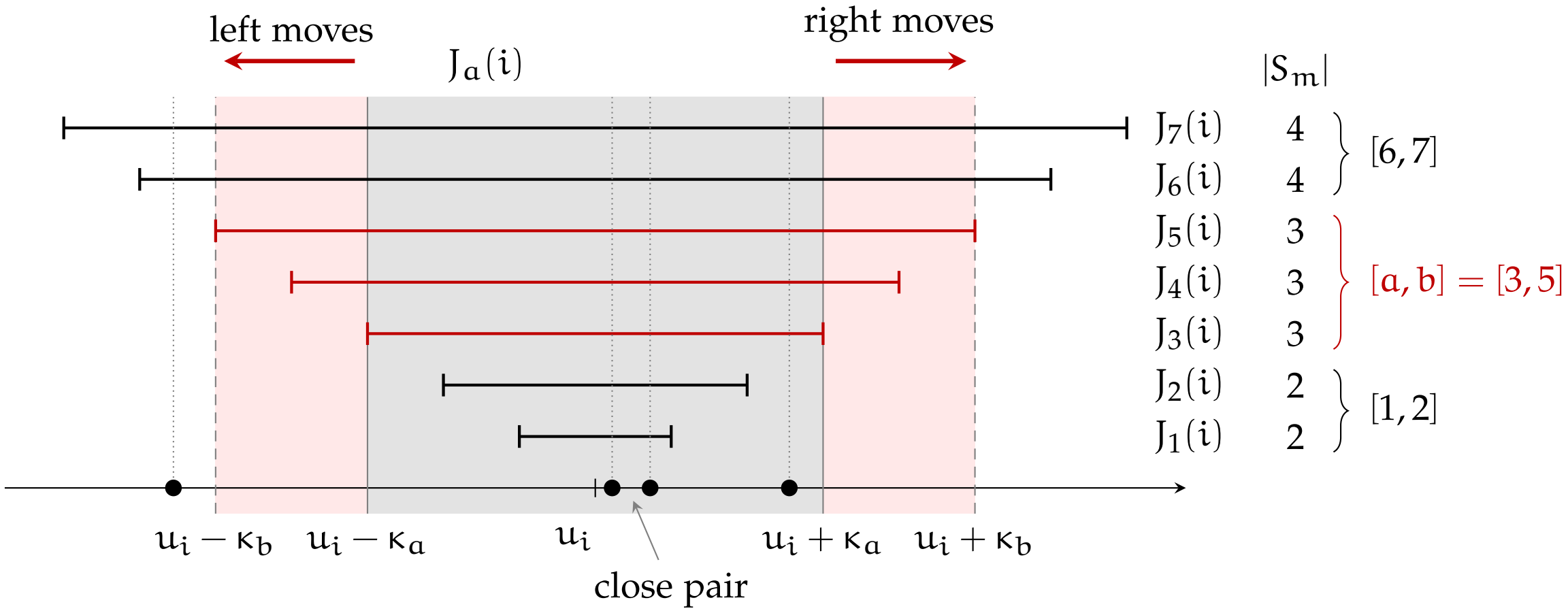

Suppose $D\in\cO$; we show $D\in G_i$. Let $S_m$ be the set of beads with position in $J_m(i)$, $1\le m\le m_*$. These sets increase with $m$ and $2\le|S_m|\le k^2$ (there are $k^2$ beads in total). So $S_m\ne S_{m-1}$ for at most $k^2-2$ values of $m$, and the maximal intervals of $m$ on which $S_m$ is constant form a run partition. Let $[a,b]$ be one of its intervals with $b>a$. Since $S_a=S_b$, no bead lies in $J_b(i)\setminus J_a(i)$. Figure~\ref{fig:scales} shows an example.

Apply the right-move part of Lemma~\ref{lem:moves} with $J=J_a(i)$, $S=S_a$, $\beta=v:=u_i+\kappa_a$ and $\beta'=u_i+\kappa_b=v+L$. In case (i), by \eqref{eq:sR} and continuity, for $v\le y\le v+L$,
\[
D_{\ell(c)}(y)-D_{\ell(c)}(v)\le D_{\ell(c)}(x_c)-D_{\ell(c)}(v)\le\osc_{J_a(i)}D_{\ell(c)}\le\Omega_a,
\]
where the second inequality is \eqref{eq:oscinc}, because $x_c$ and $v$ are in $J_a(i)$, and the third holds on $\cO$. The same holds for $c'$, and the two levels differ by at least $2$. This is (R1). In case (ii), by \eqref{eq:cR}, for $v\le y_1\le y\le v+L$,
\[
D_{\ell(c_1)}(y_1)-D_{\ell(c_1)}(v)+D_{\ell(c)}(y)-D_{\ell(c)}(v)\le\osc_{J_a(i)}D_{\ell(c_1)}+\osc_{J_a(i)}D_{\ell(c)}\le2\Omega_a,
\]
again by \eqref{eq:oscinc} applied to each of the two differences and by $\cO$, and the two levels are adjacent. This is (R2). So $\mathsf R(i,a,b)$ holds. The left-move part with $\alpha=u_i-\kappa_a$, $\alpha'=u_i-\kappa_b$ and \eqref{eq:sL}, \eqref{eq:cL} gives $\mathsf L(i,a,b)$ in the same way. Hence $D\in G_i$. \qed

\subsection{Probability estimates}

It remains to bound the probability of $G_\Delta$ in the Brownian case.
As explained after Theorem~\ref{thm:beads}, each of the events (R1), (R2), (L1), (L2) constrains two functions over a region of length $L$,
and we need a probability of order $\Omega_a^2/L$ for it.
In (R1) and (L1), the two functions are on non-adjacent levels, so they are independent and the two probabilities multiply (Lemma~\ref{lem:est}(a)).
In (R2) and (L2), they are on adjacent levels and are correlated; Pitman's theorem reduces the joint constraint to the persistence estimate
of Lemma~\ref{lem:persist}, which gives the same order (Lemma~\ref{lem:est}(b)).

\begin{lemma}[Persistence, {\cite[Corollary~21]{Bha}}]\label{lem:persist}
Let $\beta$ be a standard Brownian motion and $\chi$ an independent standard Bessel-$3$ process, both started at $0$. There is $C_\star$ such that for all $\omega,T>0$,
\[
\PP\Big(\max_{s\le T}\big(\sqrt3\,\beta_s+\chi_s\big)\le\omega\Big)\le C_\star\,\frac{\omega^2}{T}.
\]
\end{lemma}

\begin{proof}
Put $\delta=\omega/\sqrt T$. By Brownian scaling, which applies to $\beta$ and $\chi$ alike, the probability equals
\[
\PP\Big(\max_{s\le1}\big(\sqrt3\,\beta_s+\chi_s\big)\le\delta\Big).
\] By \cite[Corollary~21]{Bha} this is at most $C\delta^2$ for $\delta\le\delta_0$, for some constants $C$ and $\delta_0>0$. For $\delta>\delta_0$ it is at most $1\le\delta^2/\delta_0^2$. So the lemma holds with $C_\star=\max(C,\delta_0^{-2})$.
\end{proof}

\begin{lemma}\label{lem:est}
In the Brownian case, for $v\in\R$, $L>0$, $\Omega>0$:
\begin{enumerate}
\item[(a)] for every level $\ell$, $\ \PP\big(\sup_{v\le y\le v+L}[D_\ell(y)-D_\ell(v)]\le\Omega\big)\le\Omega/\sqrt{2\pi L}$;
\item[(b)] for levels with $|\ell-\ell'|=1$, $\ \PP\big(\sup_{v\le y_1\le y\le v+L}[D_\ell(y_1)-D_\ell(v)+D_{\ell'}(y)-D_{\ell'}(v)]\le\Omega\big)\le C_\star\Omega^2/L$.
\end{enumerate}
The same bounds hold for the suprema in (L1) and (L2).
\end{lemma}

\begin{proof}
(a) By the reflection principle, the supremum has the law of $|N|$ with $N$ centred Gaussian of variance $4L$.

(b) Write $\check f(t)=f(v+t)-f(v)$ and let $M$ be the running maximum of $\check D_\ell$. The supremum equals $\max_{t\le L}[\check D_{\ell'}(t)+M(t)]$. By Pitman's theorem \cite{Pit}, $2M-\check D_\ell=2\chi$ with $\chi$ a standard Bessel-$3$ process, that is, $M=\tfrac12\check D_\ell+\chi$. The process $\check D_{\ell'}+\tfrac12\check D_\ell$ has diffusion coefficient $4+1-2=3$, and its covariance with $\check D_\ell$ is $-2+\tfrac12\cdot4=0$ per unit time. The two are jointly Gaussian, so $\check D_{\ell'}+\tfrac12\check D_\ell=\sqrt3\beta$ with $\beta$ a standard Brownian motion independent of $\check D_\ell$, hence of $\chi$. Lemma~\ref{lem:persist} gives the bound.

The reflection $y\mapsto2v-y$ preserves the law of the increments and maps the suprema in (L1), (L2) to those in (a), (b).
\end{proof}

\subsection{Proof of Theorem~\ref{thm:beads}(b)}

\emph{The event $\cO^c$.} $J_m(i)$ has length $2\kappa_m$ and $D_\ell$ has diffusion coefficient $4$, so \eqref{eq:oscBM} with $\sigma^2=4$ and $L=2\kappa_m$ gives $\PP(\osc_{J_m(i)}D_\ell>\Omega_m)\le2\exp(-\Omega_m^2/(64\kappa_m))=2\Delta^4$, because $\Omega_m^2=256\,\kappa_m\log(1/\Delta)$. There are at most $(2k)(3/\Delta)\log_2(1/\Delta)$ triples $(\ell,i,m)$. Hence $\PP(\cO^c)\le C_k\Delta^2$.

\emph{The events $\mathsf R,\mathsf L$.} Let $1\le a<b\le m_*$. Then $L=\kappa_b-\kappa_a\ge\kappa_b/2$ and $\Omega_a^2=256\,\kappa_a\log(1/\Delta)$. For (R1) the two processes are independent, so Lemma~\ref{lem:est}(a) gives a probability of at most $\Omega_a^2/(2\pi L)$ for each pair of levels. For (R2) Lemma~\ref{lem:est}(b) gives at most $4C_\star\Omega_a^2/L$. With at most $(2k)^2$ pairs of levels,
\begin{equation}\label{eq:RL}
\PP(\mathsf R(i,a,b))\le C_k\log(1/\Delta)\,2^{-(b-a)},\qquad\PP(\mathsf L(i,a,b))\le C_k\log(1/\Delta)\,2^{-(b-a)}.
\end{equation}

\emph{Independence.} $\mathsf R(i,a,b)$ is determined by the increments of $D$ over $[u_i+\kappa_a,u_i+\kappa_b]$ and $\mathsf L(i,a,b)$ by those over $[u_i-\kappa_b,u_i-\kappa_a]$. For a fixed run partition, the intervals $[a_j,b_j]$ are disjoint sets of integers, so all these spatial intervals have disjoint interiors, and the events $\mathsf R(i,a_j,b_j)$, $\mathsf L(i,a_j,b_j)$, over all $j$, are independent.

\emph{Conclusion.} For a fixed run partition, by \eqref{eq:RL},
\[
\PP\Big(\bigcap_{j:\,b_j>a_j}\mathsf R(i,a_j,b_j)\cap\mathsf L(i,a_j,b_j)\Big)\le\prod_j\big(C_k\log(1/\Delta)\big)^2\,4^{-(b_j-a_j)} .
\]
There are at most $k^2-1$ intervals and $\sum_j(b_j-a_j)=m_*-\#\{\text{intervals}\}\ge m_*-k^2+1$. Also $2^{-m_*}=\Delta/\kappa_{m_*}<4\Delta$. So the product is at most $C_k'\log^{2k^2}(1/\Delta)\,\Delta^2$. The number of run partitions is at most $m_*^{k^2}\le\log_2^{k^2}(1/\Delta)$, and there are at most $3/\Delta$ indices $i$. Therefore
\[
\PP(G_\Delta)\le\PP(\cO^c)+\sum_i\PP(G_i)\le C_k\,\Delta\,\log^{3k^2}(1/\Delta).
\]
\qed

\section{Proof of Theorem~\ref{thm:ALE}: transfer to the Airy line ensemble} \label{sec:partII}
\subsection{Gelfand--Tsetlin form of the high-paths value} \label{sec:GT}

Recall from Section~\ref{sec:lines} the paths across lines $a_1,\dots,a_k$, the disjoint $k$-tuples from $(z_1^k,k)$ to $(\bz,1)$ and the high-paths function $H_k$ of \eqref{eq:Hk}.
For $\bz\in\R^k_\le$ let $\GT(\bz)$ be the set of arrays $w=(w_{j,p})$, $1\le j\le k-1$, $1\le p\le k-j$, with $w_{j-1,p}\le w_{j,p}\le w_{j-1,p+1}$, where $w_{0,p}:=z_p$. All entries lie in $[z_1,z_k]$ and $\GT(\bz)$ is compact.

\begin{lemma}\label{lem:GT}
Let $a_1,\dots,a_k$ be continuous functions on $\R$, not necessarily ordered, and $\bz\in\R^k_\le$. Then, with $H_k$ as in \eqref{eq:Hk},
\[
H_k(a;\bz)=\sum_{p=1}^ka_1(z_p)-\min_{w\in\GT(\bz)}\ \sum_{j=1}^{k-1}\sum_{p=1}^{k-j}(a_j-a_{j+1})(w_{j,p}).
\]
\end{lemma}

\begin{proof}
Immediately after time $z_1$ the $i$-th path of a disjoint $k$-tuple from $(z_1^k,k)$ to $(\bz,1)$ is on a line of index at most $i$, and a jump at the initial time has zero length. So we may regard it as a path from $(z_1,i)$ to $(z_i,1)$. Let $t_{i,j}$, $1\le j\le i-1$, be the time at which it jumps from line $j+1$ to line $j$, and put $t_{i,0}=z_i$. As in the proof of \cite[Proposition~5.9]{DZ}, its length plus $a_i(z_1)$ telescopes to
\[
a_1(z_i)-\sum_{j=1}^{i-1}(a_j-a_{j+1})(t_{i,j}),\qquad z_1\le t_{i,i-1}\le\dots\le t_{i,1}\le z_i .
\]
Disjointness is the condition $t_{i,j}\ge t_{i-1,j-1}$: path $i$ may be on line $j$ only after path $i-1$ has left it. With $w_{j,p}=t_{p+j,j}$ the constraints on the jump times are exactly $w\in\GT(\bz)$; compare the interlacing of jump times in \cite[Lemma~7.5]{DZ}. Summing over $i$ gives the formula.
\end{proof}

By (I3), $m_k(\bz;r)=\sum_i\mathfrak{h}^{nw}(z_i,r)-\cL(0^k,0;\bz,r)=\min_{w\in\GT(\bz)}\sum_{j,p}(\fA_{r,j}-\fA_{r,j+1})(w_{j,p})$. If a minimising $w$ for $\bz$ satisfies $z'_p\le w_{1,p}\le z'_{p+1}$ for all $p$, then $w\in\GT(\bz')$ and $m_k(\bz';r)\le m_k(\bz;r)$. Hence, for any minimising pattern $w$ for $\bz=\pi(r)$,
\begin{equation}\label{eq:Ek}
E_k(r,\Delta)\subset\big\{w_{1,p}-\pi_p(r)<\Delta\ \text{ or }\ \pi_{p+1}(r)-w_{1,p}<\Delta\ \text{ for some }p\big\}.
\end{equation}

\subsection{The optimiser at a fixed time as a bead maximiser}

By the rescaling in (I2) we may and do take $\tau=1$: the map $(x,t)\mapsto(\tau^{-2/3}x,\tau^{-1}t)$ sends optimisers to optimisers and leaves $\Delta\cdot\rho^{-2/3}$ unchanged. Fix $y\in\R$ and $r\in(0,1)$. Put $\cB=\fA_r$. For $\bx\in\R^j_\le$ write $\bar\bx=(y-x_j,\dots,y-x_1)$. Define $\tilde\fA$ and $\cB'$ by
\[
\sum_{i\le j}\tilde\fA_i(x)=\cL\big((y-x)^j,r;y^j,1\big)\quad(j\ge1),\qquad\cB'_i(x)=\tilde\fA_i(y-x).
\]

\begin{lemma}\label{lem:rep}
\begin{enumerate}
\item[(i)] $\tilde\fA\eqd\fA_{1-r}$, and $\tilde\fA$ is independent of $\fA_r$.
\item[(ii)] Almost surely, for all $\bz\in\R^k_\le$,
\[
\cL(0^k,0;\bz,r)=H_k(\cB;\bz),\qquad\cL(\bz,r;y^k,1)=\sum_p\cB_1'(z_p)-\min_{w'\in\GT(\bz)}\sum_{j,p}(\cB'_j-\cB'_{j+1})(w'_{j,p}).
\]
\item[(iii)] Let $D_k=\cB_1+\cB_1'$, $D_{k-j}=\cB_{j+1}-\cB_j$, $D_{k+j}=\cB'_{j+1}-\cB'_j$. If $\pi$ is an optimiser from $(0^k,0)$ to $(y^k,1)$ and $w,w'$ are minimising patterns in (ii) for $\bz=\pi(r)$, then $x$ given by $x_{k,p}=\pi_p(r)$, $x_{k-j,p}=w_{j,p}$, $x_{k+j,p}=w'_{j,p}$ maximises $\Psi_D$ over $\cD_k(\R)$.
\end{enumerate}
\end{lemma}

\begin{proof}
(i), (ii). By the symmetries (I2), $\tilde\cL(\mathbf a,s;\mathbf b,t):=\cL(\bar{\mathbf b},1-t;\bar{\mathbf a},1-s)$ is an extended directed landscape with root ensemble $\tilde\fA$ at time $1-r$. It depends only on $\cL$ on $[r,1]$, which gives (i) by (I1). Then (ii) is (I3) for $\cL$ and for $\tilde\cL$, with Lemma~\ref{lem:GT} and the row-wise bijection $w\mapsto\bar w$ from $\GT(\bar \bz)$ to $\GT(\bz)$. For $k=1$ this is the description of the position of a geodesic as the maximiser of a sum of two independent parabolic Airy processes, as in \cite[Section~2]{DSV}.

(iii). The two interlacing conditions in \eqref{eq:interlace} say exactly that the levels $k,k-1,\dots,1$ form a pattern in $\GT(\bz)$ and the levels $k,k+1,\dots,2k-1$ form another, where $\bz$ is level $k$. So by (ii) and Lemma~\ref{lem:GT}, $\max\{\Psi_D(x):x\in\cD_k(\R),\ x_{k,\cdot}=\bz\}=\cL(0^k,0;\bz,r)+\cL(\bz,r;y^k,1)$. By metric composition (I1) this is at most $\cL(0^k,0;y^k,1)$ with equality at $\bz=\pi(r)$.
\end{proof}

Let $\mathsf{Close}(r,\Delta)$ be the event that some maximiser of $\Psi_D$ over $\cD_k(\R)$ has two different beads within $\Delta$ of each other. To see measurability, restrict all bead positions to $[-M,M]$ and require a pair to be at distance at most $\Delta$. This gives a compact set, and $\mathsf{Close}(r,\Delta)$ occurs exactly when, for some integer $M\ge1$, the maximum on this set equals the unrestricted supremum. Both are measurable by continuity, taking suprema over countable dense subsets of their respective domains. By \eqref{eq:Ek} and Lemma~\ref{lem:rep}(iii), for every optimiser $\pi$,
\begin{equation}\label{eq:close}
E_k(r,\Delta)\ \cup\ \big\{\pi_{p+1}(r)-\pi_p(r)\le\Delta\text{ for some }p\big\}\ \subset\ \mathsf{Close}(r,\Delta).
\end{equation}
(For the second event note $\pi_p(r)\le w_{1,p}\le\pi_{p+1}(r)$.)

\begin{proposition}\label{prop:Hk}
Let $k\ge2$ and $\eta\in(0,1)$. There is $C=C_{k,\eta}$ such that for all $\tau>0$, $y\in\R$, $r\in(0,\tau)$ and $\Delta>0$, with $\rho=\min(r,\tau-r)$, we have $\PP(\mathsf{Close}(r,\Delta))\le C(\Delta\cdot\rho^{-2/3})^{1-\eta}$ for the endpoints $(0^k,0)$ and $(y^k,\tau)$.
\end{proposition}

The proof occupies the rest of this section. Take $\tau=1$. Under the flip $(x,t)\mapsto(y-x,1-t)$, the landscape $\cL$ becomes the landscape $\tilde\cL$ of the proof of Lemma~\ref{lem:rep}, optimisers from $(0^k,0)$ to $(y^k,1)$ are mapped to each other, bead configurations are reflected, and $\mathsf{Close}(r,\Delta)$ for $\cL$ becomes $\mathsf{Close}(1-r,\Delta)$ for $\tilde\cL$. So we may assume $r\le\tfrac12$. Put
\[
\lambda=\frac{1-r}{r}\ge1,\qquad\delta=\Delta r^{-2/3}.
\]
We may assume $\delta\le2^{-6}$.

\subsection{Rescaling} \label{sec:rescaling}

Let $\hat D_\ell(s)=r^{-1/3}D_\ell(ry+r^{2/3}s)$, and define, for $s\in\R$,
\begin{align*}
\cA_i(s)&=r^{-1/3}\cB_i(ry+r^{2/3}s)+(r^{1/3}y+s)^2,\\
\cA^\lambda_i(s)&=r^{-1/3}\cB'_i(ry+r^{2/3}s)+\lambda^{1/3}\big((1-r)^{1/3}y-\lambda^{-2/3}s\big)^2 .
\end{align*}
By the scaling in (I3), stationarity and reflection invariance (I5), $\cA$ is a stationary Airy line ensemble and $\cA^\lambda_i(s)=\lambda^{1/3}\cA'_i(\lambda^{-2/3}s)$ for a stationary Airy line ensemble $\cA'$ independent of $\cA$. The linear terms of the two parabolas cancel, so with a constant $c_0$,
\begin{equation}\label{eq:hatD}
\hat D_k(s)=\cA_1(s)+\cA^\lambda_1(s)-(1+\lambda^{-1})s^2-c_0,\quad\hat D_{k-j}=-(\cA_j-\cA_{j+1}),\quad\hat D_{k+j}=-(\cA^\lambda_j-\cA^\lambda_{j+1}).
\end{equation}
The map $x\mapsto(x-ry)r^{-2/3}$ sends maximisers of $\Psi_D$ to maximisers of $\Psi_{\hat D}$ and divides distances by $r^{2/3}$. So $\mathsf{Close}(r,\Delta)$ is the event that some maximiser of $\Psi_{\hat D}$ over $\cD_k(\R)$ has two different beads within $\delta$. The law of $\hat D$ (up to the additive constant) depends on $(r,y)$ only through $\lambda$.

Thus Proposition~\ref{prop:Hk} is a statement about the functions \eqref{eq:hatD} alone. We formulate it so as to include the limiting case $\lambda=\infty$, in which the second ensemble is Brownian; that case is used in Section~\ref{sec:beadestimate}.
For $\lambda\in[1,\infty)$ let $\cA$ and $\cA'$ be independent stationary Airy line ensembles and $\cA^\lambda_i(s)=\lambda^{1/3}\cA'_i(\lambda^{-2/3}s)$, as above. For $\lambda=\infty$ let $\cA^\infty_1,\dots,\cA^\infty_k$ be independent two-sided Brownian motions with diffusion coefficient $2$, independent of $\cA$, and read $\lambda^{-1}=0$.
Let $\hat D$ be given by \eqref{eq:hatD}, up to an additive constant in each coordinate, and let $\mathsf{Close}_\lambda(\delta)$ be the event that some maximiser of $\Psi_{\hat D}$ over $\cD_k(\R)$ has two different beads within $\delta$. It is measurable by the argument preceding \eqref{eq:close}.

\begin{proposition}\label{prop:hatD}
Let $k\ge2$ and $\eta\in(0,1)$. There is $C=C_{k,\eta}$ such that for all $\lambda\in[1,\infty]$ and $\delta\in(0,2^{-6}]$, we have $\PP(\mathsf{Close}_\lambda(\delta))\le C\delta^{1-\eta}$.
\end{proposition}

\subsection{Tail bounds and the location of the maximiser}

\begin{lemma}\label{lem:tails}
Let $\cA$ be a stationary Airy line ensemble. There are $C,c>0$ depending on $k$ such that the following hold.
\begin{itemize}
\item[(A1)] For $0<\sigma\le1$, $i\le k$, $m\ge0$: $\ \PP(\osc_{[0,\sigma]}\cA_i>m\sqrt\sigma)\le Ce^{-cm^2}$.
\item[(A2)] For $m\ge0$: $\ \PP(\sup_{[0,1]}\cA_1>m)\le Ce^{-cm^{3/2}}$ and $\PP(\inf_{[0,1]}\cA_k<-m)\le Ce^{-cm^{3/2}}$.
\end{itemize}
By stationarity, the same bounds hold on any translate of the intervals.
\end{lemma}

\begin{proof}
For Brownian motion with diffusion coefficient $2$, (A1) is \eqref{eq:oscBM}. It transfers to the line $\cA_i(s)-s^2$ of a parabolic Airy line ensemble by (I4) with $t=1$, and the parabola changes the oscillation on $[0,\sigma]$ by at most $\sqrt\sigma$, which replaces $m$ with $m-1$. (A2) follows from (I5) and (A1) with $\sigma=1$.
\end{proof}

\begin{lemma}\label{lem:loc}
There are $C,c>0$ depending on $k$ such that for all $\lambda\in[1,\infty]$ and $t\ge1$, the set of outcomes for which some maximiser $x$ of $\Psi_{\hat D}$ over $\cD_k(\R)$ has $\max_p|x_{k,p}|\ge t$ is contained in an event of probability at most $Ce^{-ct^{9/4}}$.
\end{lemma}

\begin{proof}
For $k=1$ this is \cite[Lemma~9.5]{DOV}, see also \cite[Lemma~2.13]{DSV}, with the exponent $3$ in place of $9/4$; we follow that argument. Let $x$ be a maximiser with level-$k$ row $\bz$, and put $T=\max_p|z_p|$, $T'=\max(T,k)$; all beads of $x$ lie in $[-T',T']$. By \eqref{eq:hatD} the ensemble $\cA^\lambda$ enters $\Psi_{\hat D}(x)$ through
$\sum_p\cA^\lambda_1(z_p)-\sum_{j,p}(\cA^\lambda_j-\cA^\lambda_{j+1})(x_{k+j,p})$. The levels above $k$ form a pattern in $\GT(\bz)$, and since $x$ is a maximiser this pattern minimises the sum of the gaps; so by Lemma~\ref{lem:GT} this quantity is $H_k(\cA^\lambda;\bz)$.
Compare $x$ with a configuration $x^*$ whose level-$k$ row is $\bz^*=(1,2,\dots,k)$, whose beads below level $k$ are $x^*_{k-j,p}=p$, and whose levels above $k$ form a minimising pattern for $\bz^*$. All its beads lie in $[1,k]$, and $\cA^\lambda$ enters $\Psi_{\hat D}(x^*)$ through $H_k(\cA^\lambda;\bz^*)$.
The gaps $\cA_j-\cA_{j+1}$ are non-negative, so the inequality $\Psi_{\hat D}(x)\ge\Psi_{\hat D}(x^*)$ gives
\[
T^2\le2k^3+k^2\,U_{T'}+k^2\,V+\big[H_k(\cA^\lambda;\bz)-H_k(\cA^\lambda;\bz^*)\big]_+ ,
\]
with $U_S=[\sup_{[-S,S]}\cA_1]_+$ and $V=[-\inf_{[1,k]}\cA_k]_+$. For the last term let $O_S=\max_{i\le k}\osc_{[-S,S]}\cA^\lambda_i$. For continuous lines $a_1,\dots,a_k$ and $\bz\in[-S,S]^k$ with $z_1 \le \dots \le z_k$, we claim that
$|H_k(a;\bz)-\sum_{i\le k}a_i(0)|\le\tfrac12k(k+1)\max_{i \le k}\osc_{[-S,S]}a_i$. Indeed, as in the proof of Lemma~\ref{lem:GT} the $i$-th path of a disjoint $k$-tuple may be regarded as a path from $(z_1,i)$ to $(z_i,1)$, and then
$a_i(z_1)-a_i(0)$ plus its length is a sum of $i$ increments, one of each of the lines $a_i,a_{i-1},\dots,a_1$, between points of $[-S,S]$. Applying the claim to $\bz$ and to $\bz^*$ gives
\begin{equation}\label{eq:T2}
T^2\le2k^3+k^2\,U_{T'}+k^2\,V+2k^2\,O_{T'}:
\end{equation}
the parabola in $\hat D_k$ must be paid for by the fluctuations.

Let $t\ge8k^2$ and suppose $T\in[S/2,S)$ with $S=2^{j+1}t$, $j\ge0$. Then by \eqref{eq:T2} one of $U_S$, $V$, $O_S$ is at least $\theta S^2$, where $\theta=1/(20k^2)$. By Lemma~\ref{lem:tails}(A2) and a union over at most $2S+1$ unit intervals, $\PP(U_S\ge\theta S^2)+\PP(V\ge\theta S^2)\le CSe^{-cS^3}$. For $O_S$ with $\lambda=\infty$, \eqref{eq:oscBM} gives $\PP(O_S\ge\theta S^2)\le2k\exp(-\theta^2S^3/32)$. For $\lambda<\infty$, note that $\osc_{[-S,S]}\cA^\lambda_i=\lambda^{1/3}\osc_{[-S_1,S_1]}\cA'_i$ with $S_1=S\lambda^{-2/3}$. If $2S_1\le1$, (A1) with $\sigma=2S_1$ and $m=\theta S^{3/2}/\sqrt2$ gives probability at most $Ce^{-cS^3}$. If $2S_1>1$ then $\lambda^{1/3}<(2S)^{1/2}$, the oscillation of $\cA'_i$ is at most $\sup\cA'_1-\inf\cA'_k$ over $[-S_1,S_1]$, and (A2) with a union over at most $2S+1$ unit intervals gives probability at most $CS\exp(-cS^{9/4})$. Summing over $j\ge0$ gives the bound for $t\ge8k^2$; for smaller $t$ we enlarge $C$. Since \eqref{eq:T2} holds for every maximiser, the union of these events contains the set in the statement.
\end{proof}

\subsection{Comparison with Brownian motions on a window}

For $n\in\Z$ let $\mathsf Q_n$ be the law of the increments over $[n-2,n+2]$, shifted to $[-2,2]$, of the $2k$ functions
\[
s\mapsto\cA_i(s)-s^2,\qquad s\mapsto\cA^\lambda_i(s)-\lambda^{-1}s^2\qquad(1\le i\le k).
\]
Here and below, the increments of a function $f$ over an interval $[a,b]$ are the function $f-f(a)$ on $[a,b]$. Let $\mathsf W_n$ be the law of the increments over $[-2,2]$ of $2k$ independent Brownian motions with diffusion coefficient $2$, the first $k$ with drift $-2(n-2)$ and the last $k$ with drift $-2(n-2)/\lambda$. These drifts are the slopes of the two parabolas at the left endpoint $n-2$ of the window. For $n=2$ there is no drift, and we write $\mathsf W=\mathsf W_2$.

\begin{lemma}\label{lem:compare}
There is $C=C_k$ such that for all $\lambda\in[1,\infty]$, $n\in\Z$, $q>1$ and every measurable set $A$ of increments,
\[
\mathsf Q_n(A)\le C\,\mathsf W_n(A)\le C\,e^{8k(q-1)(n-2)^2}\,\mathsf W(A)^{1-1/q}.
\]
\end{lemma}

\begin{proof}
For $\lambda=\infty$, the last $k$ functions are Brownian motions without drift, and the argument below applies to the first $k$ functions alone. Let $\lambda<\infty$. Write $\cP=\cA-s^2$ and $\cP'=\cA'-s^2$, independent parabolic Airy line ensembles, and put $a=n-2$. By stationarity of $\cA$ and $\cA'$, the increments over $[a,a+4]$ of the first $k$ functions have the law of $(F_i(u)-2au)_{i\le k,\,u\in[0,4]}$, and those of the last $k$ functions have the law of $(F'_i(u)-2a\lambda^{-1}u)_{i\le k,\,u\in[0,4]}$, where
\[
F_i(u)=\cP_i(u)-\cP_i(0),\qquad F'=\Theta_\lambda\big(\cP'-\cP'(0)\big),\qquad\Theta_\lambda f(u)=\lambda^{1/3}f(\lambda^{-2/3}u).
\]
The map $\Theta_\lambda$ acts on paths on $[0,4]$, because $\lambda^{-2/3}[0,4]\subset[0,4]$, and by Brownian scaling it preserves the measure $\mu_{k,4}$ of (I4). So by (I4) each of $F$ and $F'$ has a law with density at most $C_{k,4}$ with respect to $\mu_{k,4}$. They are independent, and adding the drifts maps $\mu_{k,4}\otimes\mu_{k,4}$ to $\mathsf W_n$. This gives the first inequality with $C=C_{k,4}^2$.

The second is the Cameron--Martin formula. For a Brownian motion $B$ with diffusion coefficient $2$ on an interval of length $4$, the law with drift $\mu$ has density $Z=\exp(\tfrac\mu2(B(2)-B(-2))-\mu^2)$ with respect to the law without drift, and $\|Z\|_{L^q}=\exp((q-1)\mu^2)$. For the $2k$ independent motions, the densities multiply, the squared drifts sum to $4k(n-2)^2(1+\lambda^{-2})\le8k(n-2)^2$, and H\"older's inequality gives the claim.
\end{proof}

\subsection{Proof of Propositions~\ref{prop:hatD} and~\ref{prop:Hk}}

Let $\lambda\in[1,\infty]$ and $\delta\in(0,2^{-6}]$. For $n\in\Z$ let $G^{(n)}_\delta$ be the event that $s\mapsto\hat D(n+s)$, $s\in[-2,2]$, lies in $G_\delta$; recall that $G_\delta$ depends only on increments, so additive constants play no role. By \eqref{eq:hatD}, this is an event of the increments over $[n-2,n+2]$ of the $2k$ functions in the definition of $\mathsf Q_n$: the gaps are differences of these functions, and $\hat D_k$ is the sum of the two first ones minus a constant.

\emph{Covering.} Let $x$ be a maximiser of $\Psi_{\hat D}$ over $\cD_k(\R)$ with two different beads within $\delta$. All beads lie in $[x_{k,1},x_{k,k}]$. Choose $n$ with one of the two beads in $[n-1,n+1)$. By Theorem~\ref{thm:beads}(a), applied to the translate by $n$ with $I=\R$, the event $G_\delta^{(n)}$ occurs. So for every integer $N\ge2$,
\[
\mathsf{Close}_\lambda(\delta)\subset\bigcup_{|n|\le N}G^{(n)}_\delta\ \cup\ \big\{\text{some maximiser has }\max_p|x_{k,p}|\ge N-1\big\}.
\]

\emph{One window.} Under $\mathsf W$ the functions $\hat D$ have the Brownian law \eqref{eq:DBM}. Lemma~\ref{lem:compare} with $q=2/\eta$ and Theorem~\ref{thm:beads}(b) give
\[
\PP(G^{(n)}_\delta)\le C e^{C(n-2)^2}\big(\delta\log^{3k^2}(1/\delta)\big)^{1-\eta/2}.
\]

\emph{Sum.} Put $L=\log(1/\delta)$ and $N=\lceil L^\alpha\rceil$ with $4/9<\alpha<1/2$. Since $N^2=o(L)$, summing the one-window bound over $|n|\le N$ gives at most $\delta^{1-\eta/2}e^{o(L)}\le\delta^{1-\eta}$ for small $\delta$. Since $(N-1)^{9/4}/L\to\infty$, Lemma~\ref{lem:loc} bounds the remaining term by $Ce^{-c(N-1)^{9/4}}\le C\delta$. Enlarging $C$ for the remaining $\delta$ proves Proposition~\ref{prop:hatD}. Proposition~\ref{prop:Hk} follows by Section~\ref{sec:rescaling}, since for $\delta>2^{-6}$ its bound is trivial. \qed

\section{Proof of Theorem~\ref{thm:ALE}: completion} \label{sec:partIII}
Fix $k\ge2$, $y\in\R$, $\tau>0$ and $X=\cL(0^k,0;y^k,\tau)$. Constants may depend on $k,y,\tau$. Fix $\eta\in(0,1/54]$; this lies in the range $\eta<1/30$ required by (I6), and the same $\eta$ is used in Proposition~\ref{prop:Hk}. The reader may take $\eta=1/54\approx0.0185$ throughout. Let $\varepsilon=\tau/n$ and $t_j=j\varepsilon$.

\subsection{Strips and resampling}

We want to resample the landscape in one time strip while keeping the top line fixed at all grid times. This is possible because the profiles $\mathfrak{h}^{nw}(\cdot,t_j)$ form a Markov chain driven by the independent strips: each is a function of the previous one and of the landscape in the strip between them.

Let $\xi_j$ be the restriction of $\cL$ (its one-path and $k$-path values) to pairs of times $t_{j-1}\le s<t\le t_j$, a random continuous function on its domain, which we regard as an element of a Polish space. We work with the one-path and $k$-path coordinates throughout this section. By (I1) the $\xi_j$ are independent, and by metric composition at the grid times $\cL$ restricted to times in $[0,\tau]$ is a function of them; we write $\cL=\Gamma(\xi_1,\dots,\xi_n)$. All maps here are measurable, since by continuity the suprema may be taken over rational points.

Put $h_j=\mathfrak{h}^{nw}(\cdot,t_j)$. Then
\[
h_1=\xi_1(0,0;\cdot,t_1),\qquad h_j(x)=\max_{z}\big[h_{j-1}(z)+\xi_j(z,t_{j-1};x,t_j)\big]\quad(j\ge2),
\]
so $h_j=F_j(h_{j-1},\xi_j)$ for measurable maps $F_j$. Let $\cG=\sigma(h_1,\dots,h_n)$.

\begin{lemma}\label{lem:condind}
Let $\xi_1,\dots,\xi_n$ be independent random elements of Polish spaces, $\zeta_0$ a constant, and $\zeta_j=F_j(\zeta_{j-1},\xi_j)$ with $F_j$ measurable into Polish spaces. Let $\kappa_j(\varphi,\psi;\cdot)$ be a regular conditional distribution of $\xi_j$ given $(\zeta_{j-1},\zeta_j)=(\varphi,\psi)$. Then, given $\sigma(\zeta_1,\dots,\zeta_n)$, the $\xi_j$ are conditionally independent and $\xi_j$ has conditional law $\kappa_j(\zeta_{j-1},\zeta_j;\cdot)$.
\end{lemma}

\begin{proof}
This is standard. Since $\xi_n$ is independent of $\xi_1,\dots,\xi_{n-1}$ and $\zeta_n=F_n(\zeta_{n-1},\xi_n)$, the conditional law of $\xi_n$ given $\xi_1,\dots,\xi_{n-1}$ and $\zeta_n$ is $\kappa_n(\zeta_{n-1},\zeta_n;\cdot)$,
and given $\zeta_{n-1}$ the variable $\zeta_n$ is conditionally independent of $\xi_1,\dots,\xi_{n-1}$. The claim follows by induction on $n$.
\end{proof}

Enlarge the probability space to carry $\xi_1',\dots,\xi_n'$ such that, given $(\xi_1,\dots,\xi_n)$, they are independent and $\xi'_j$ has law $\kappa_j(h_{j-1},h_j;\cdot)$. Put
\[
\cL^{(j)}=\Gamma(\xi_1,\dots,\xi_{j-1},\xi_j',\xi_{j+1},\dots,\xi_n),\qquad X^{(j)}=\cL^{(j)}(0^k,0;y^k,\tau).
\]

\begin{lemma}\label{lem:resample}
\begin{enumerate}
\item[(i)] $(\cL,\cL^{(j)})\eqd(\cL^{(j)},\cL)$. In particular $\cL^{(j)}$ has the law of $\cL$ restricted to $[0,\tau]$.
\item[(ii)] Almost surely $\cL^{(j)}(0,0;\cdot,t_i)=h_i$ for every $i$, and $\cL^{(j)}=\cL$ on pairs of times in $[0,t_{j-1}]$ and on pairs of times in $[t_j,\tau]$.
\item[(iii)] $\Var(X\mid\cG)\le\sum_{j=1}^n\E\big[(X-X^{(j)})_+^2\mid\cG\big]$.
\end{enumerate}
\end{lemma}

\begin{proof}
By Lemma~\ref{lem:condind}, given $\cG$ the variables $\xi_1,\dots,\xi_n,\xi_j'$ are independent and $\xi_j'$ has the same conditional law as $\xi_j$. Exchanging $\xi_j$ and $\xi_j'$ therefore preserves the conditional law given $\cG$, and hence the joint law of these variables with $(h_1,\dots,h_n)$. This gives (i). Since $h_i=\cL(0,0;\cdot,t_i)$ is a measurable function $\Phi_i(\xi_1,\dots,\xi_n)$, the same exchange gives $\Phi_i(\dots,\xi_j',\dots)=h_i$ almost surely. The rest of (ii) is clear from the definition. (iii) is the Efron--Stein inequality \cite{ES, Ste} under the conditional law given $\cG$, for which the coordinates are independent and $\xi_j'$ is an independent copy of $\xi_j$; it gives the bound $\tfrac12\sum_j\E[(X-X^{(j)})^2\mid\cG]$, and $(X,X^{(j)})$ is conditionally exchangeable.
\end{proof}

By Lemma~\ref{lem:resample}(i), every almost sure property of $\cL$ on $[0,\tau]$ that is used below also holds almost surely for $\cL^{(j)}$: metric composition, the existence of geodesics, the inequalities in (I1), and the bounds (I6), in which $R(\cL)$ becomes $R(\cL^{(j)})$.

\subsection{The key inequality}

Recall $m_k(\bz;r)=\sum_i\mathfrak{h}^{nw}(z_i,r)-\cL(0^k,0;\bz,r)$.

\begin{lemma}[Key inequality]\label{lem:key}
Let $1<j<n$, let $\pi$ be an optimiser of $\cL$ from $(0^k,0)$ to $(y^k,\tau)$, and put $\bu=\pi(t_{j-1})$, $\bv=\pi(t_j)$. Suppose $v_1<\dots<v_k$ and $g_1,\dots,g_k$ are geodesics of $\cL^{(j)}$ from $(0,0)$ to $(v_i,t_j)$ whose restrictions to $[t_{j-1},t_j]$ are pairwise disjoint, and put $u_i'=g_i(t_{j-1})$. Then $\bu'\in\R^k_\le$ and
\[
X-X^{(j)}\le m_k(\bu';t_{j-1})-m_k(\bu;t_{j-1}).
\]
\end{lemma}

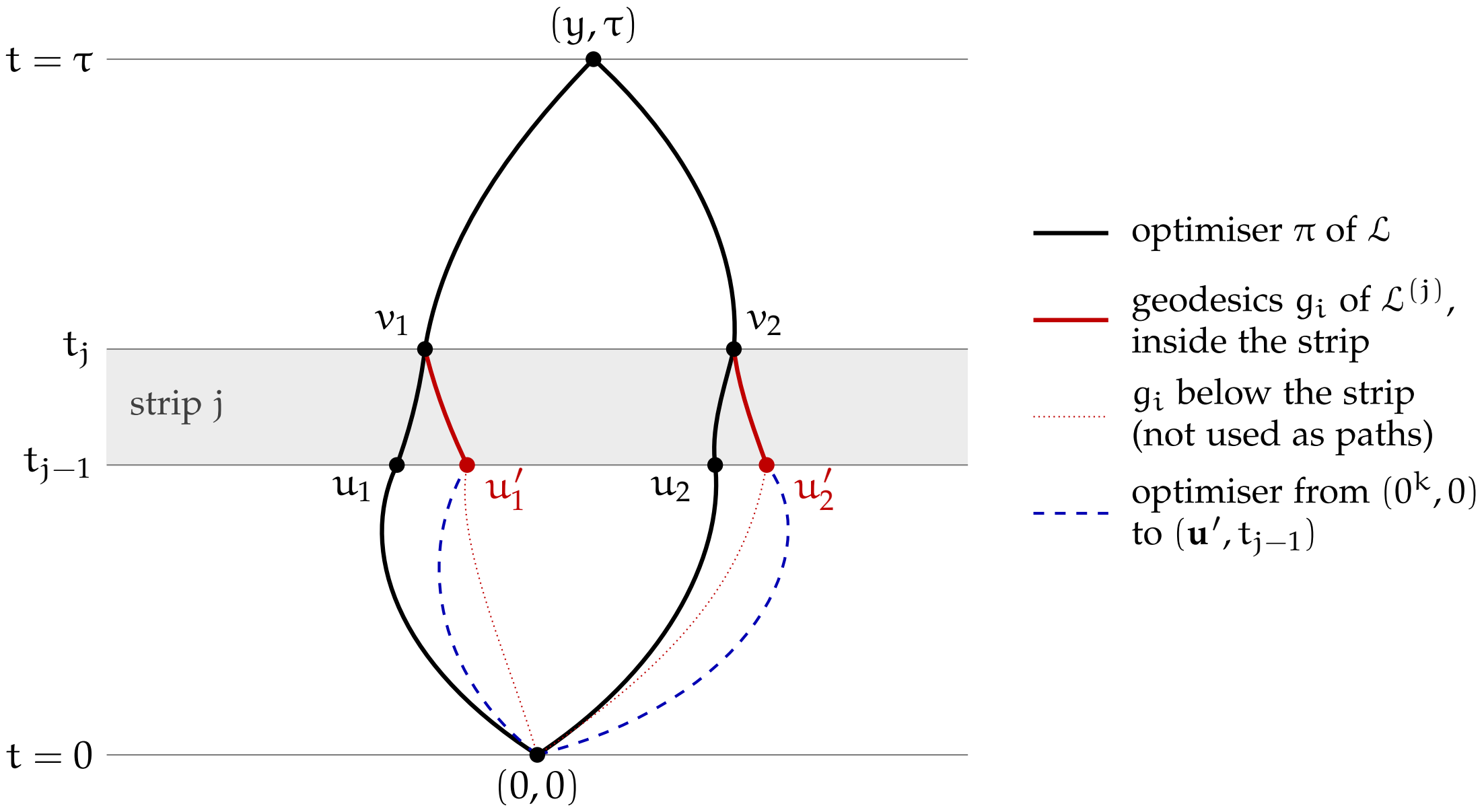
\begin{figure}[ht]
\centering
\begin{tikzpicture}[x=0.92cm,y=0.95cm,>=stealth,
  opt/.style={very thick,black},
  res/.style={very thick,red!75!black},
  cmp/.style={thick,blue!70!black,dashed},
  root/.style={thin,red!75!black,densely dotted}]
\fill[gray!15] (-4.6,3.0) rectangle (4.6,4.2);
\foreach \y/\lab in {0/{$t=0$},3.0/{$t_{j-1}$},4.2/{$t_j$},7.2/{$t=\tau$}}{
  \draw[gray] (-4.6,\y)--(4.6,\y);
  \node[left] at (-4.6,\y) {\lab};
}
\node[right,gray!50!black] at (-4.5,3.6) {\small strip $j$};
\draw[opt] (0,0) .. controls (-1.6,1.0) and (-1.9,2.2) .. (-1.5,3.0)
              .. controls (-1.35,3.4) and (-1.25,3.8) .. (-1.2,4.2)
              .. controls (-1.0,5.4) and (-0.2,6.4) .. (0.6,7.2);
\draw[opt] (0,0) .. controls (1.4,0.9) and (2.0,2.1) .. (1.9,3.0)
              .. controls (1.85,3.4) and (2.0,3.8) .. (2.1,4.2)
              .. controls (2.2,5.4) and (1.4,6.5) .. (0.6,7.2);
\draw[res] (-0.75,3.0) .. controls (-0.95,3.4) and (-1.1,3.8) .. (-1.2,4.2);
\draw[res] (2.45,3.0) .. controls (2.3,3.4) and (2.15,3.8) .. (2.1,4.2);
\draw[root] (0,0) .. controls (-0.3,1.0) and (-0.9,2.2) .. (-0.75,3.0);
\draw[root] (0,0) .. controls (1.9,1.2) and (2.3,2.2) .. (2.45,3.0);
\draw[cmp] (0,0) .. controls (-1.2,0.9) and (-1.25,2.2) .. (-0.75,3.0);
\draw[cmp] (0,0) .. controls (2.4,0.6) and (3.1,2.2) .. (2.45,3.0);
\foreach \p in {(0,0),(0.6,7.2),(-1.5,3.0),(1.9,3.0),(-1.2,4.2),(2.1,4.2)}{\fill \p circle (2.2pt);}
\foreach \p in {(-0.75,3.0),(2.45,3.0)}{\fill[red!75!black] \p circle (2.2pt);}
\node[below] at (0,0) {$(0,0)$};
\node[above] at (0.6,7.2) {$(y,\tau)$};
\node[left] at (-1.6,2.75) {$u_1$};
\node[left] at (1.8,2.75) {$u_2$};
\node[right,red!75!black] at (-0.7,2.75) {$u_1'$};
\node[right,red!75!black] at (2.6,2.75) {$u_2'$};
\node[above left] at (-1.2,4.2) {$v_1$};
\node[above right] at (2.1,4.2) {$v_2$};
\begin{scope}[shift={(5.3,5.4)}]
\draw[opt] (0,0)--(0.8,0); \node[right,align=left] at (0.9,0) {\small optimiser $\pi$ of $\cL$};
\draw[res] (0,-0.9)--(0.8,-0.9); \node[right,align=left] at (0.9,-0.9) {\small geodesics $g_i$ of $\cL^{(j)}$,\\[-2pt]\small inside the strip};
\draw[root] (0,-1.9)--(0.8,-1.9); \node[right,align=left] at (0.9,-1.9) {\small $g_i$ below the strip\\[-2pt]\small (not used as paths)};
\draw[cmp] (0,-2.9)--(0.8,-2.9); \node[right,align=left] at (0.9,-2.9) {\small optimiser from $(0^k,0)$\\[-2pt]\small to $(\bu',t_{j-1})$};
\end{scope}
\end{tikzpicture}
\caption{The key inequality for $k=2$; time runs upwards. Black: the optimiser $\pi$ of $\cL$, passing through $\bu$ at time $t_{j-1}$ and $\bv$ at time $t_j$. Red: the geodesics $g_i$ of the resampled landscape $\cL^{(j)}$ from $(0,0)$ to $(v_i,t_j)$; they cross time $t_{j-1}$ at $u_i'$. The competitor for $X^{(j)}$ consists of an optimiser from $(0^k,0)$ to $(\bu',t_{j-1})$ (blue, dashed), the solid red segments inside the strip, and $\pi$ above the strip. Below the strip the $g_i$ may coalesce; only the fact that they are geodesics from the root is used there, which makes the length of the solid red segment equal to $\mathfrak{h}^{nw}(v_i,t_j)-\mathfrak{h}^{nw}(u_i',t_{j-1})$. The length of the black segment of $\pi_i$ inside the strip is at most $\mathfrak{h}^{nw}(v_i,t_j)-\mathfrak{h}^{nw}(u_i,t_{j-1})$. In Section~\ref{sec:completion} the same picture applies with the root replaced by the line $t=-\tau$: the paths start from points of the initial condition there; see Lemma~\ref{lem:key-st}.}
\label{fig:key}
\end{figure}

Figure~\ref{fig:key} shows the paths in the proof.

\begin{proof}
The restricted paths are disjoint and continuous and end at $v_1\le\dots\le v_k$, so they are ordered and $\bu'\in\R^k_\le$. Since $g_i$ is a geodesic from the root, the length of its restriction to the strip is $\cL^{(j)}(0,0;v_i,t_j)-\cL^{(j)}(0,0;u_i',t_{j-1})=\mathfrak{h}^{nw}(v_i,t_j)-\mathfrak{h}^{nw}(u_i',t_{j-1})$ by Lemma~\ref{lem:resample}(ii). By (I1) for $\cL^{(j)}$, first metric composition and then the lower bound by disjoint paths,
\[
X^{(j)}\ge\cL(0^k,0;\bu',t_{j-1})+\sum_i\big[\mathfrak{h}^{nw}(v_i,t_j)-\mathfrak{h}^{nw}(u_i',t_{j-1})\big]+\cL(\bv,t_j;y^k,\tau),
\]
where the first and third terms are the same in $\cL$ and $\cL^{(j)}$. For $\cL$, the optimiser passes through $\bu$ and $\bv$, and $\cL(\bu,t_{j-1};\bv,t_j)\le\sum_i\cL(u_i,t_{j-1};v_i,t_j)\le\sum_i[\mathfrak{h}^{nw}(v_i,t_j)-\mathfrak{h}^{nw}(u_i,t_{j-1})]$ by (I1) and metric composition for $\mathfrak{h}^{nw}$. So
\[
X\le\cL(0^k,0;\bu,t_{j-1})+\sum_i\big[\mathfrak{h}^{nw}(v_i,t_j)-\mathfrak{h}^{nw}(u_i,t_{j-1})\big]+\cL(\bv,t_j;y^k,\tau).
\]
Subtract.
\end{proof}

\subsection{Regularity}\label{sec:reg}

The bounds of (I6) hold with a random constant. We need this constant to be a function of the landscape, so that the same bounds are available for the resampled landscapes $\cL^{(j)}$. We define it as follows.

\paragraph{Notation.} Let $\Lambda$ denote a possible value of $\cL$ on $[0,\tau]$: a continuous function of $(\bx,s;\by,t)$ with $0\le s<t\le\tau$ and $\bx,\by\in\R^m_\le$, for $m=1$ and $m=k$. Put $\cK_\Lambda(\bx,s;\by,t)=\Lambda(\bx,s;\by,t)+\sum_i(x_i-y_i)^2/(t-s)$. A \emph{composition triple} of $\Lambda$ is a triple of points $(\bx,r)$, $(\bz,s)$, $(\by,t)$ with $0\le r<s<t\le\tau$ and
\[
\Lambda(\bx,r;\bz,s)+\Lambda(\bz,s;\by,t)=\Lambda(\bx,r;\by,t).
\]
For such a triple write $\tilde\bz=\frac{t-s}{t-r}\,\bx+\frac{s-r}{t-r}\,\by$ for the linear interpolation at time $s$. For $\Lambda=\cL$ and $m=1$, the composition triples are exactly the triples of points lying in this order on a geodesic.

\paragraph{Definition of $R$.} With $G$ and $\eta$ as in (I6), and $c$ the constant in the transversal bound there, let
\begin{align*}
R_1(\Lambda)&=\sup\ \frac{|\cK_\Lambda(\bx,s;\by,t)|}{G(\bx,\by,s,t)^\eta\,(t-s)^{1/3}},\\
R_2(\Lambda)&=\sup\ \frac{\|\bz-\tilde\bz\|}{c\,G(\bx,\by,r,t)^\eta\,(t-s)^{1/3}(s-r)^{1/3}}.
\end{align*}
The first supremum is over all arguments, for $m=1$ and $m=k$. The second is over all composition triples of $\Lambda$, for $m=1$ and $m=k$. A supremum over an empty set is $0$. Finally
\[
R(\Lambda)=1+\max\big(R_1(\Lambda),R_2(\Lambda)\big).
\]
By construction, both bounds of (I6) hold for $\Lambda$ on $[0,\tau]$ with $R(\Lambda)$ in place of the random constants (and $\le$ in place of $<$).

It is straightforward to show that $R$ is a measurable function of $\Lambda$: the suprema may be taken over compact sets of parameters, on which the set of composition triples is closed.

\paragraph{Tail and resampling.} By (I6), $R(\cL)$ is at most one plus the maximum of the random constants there (for one path and for $k$ paths), so $\PP(R(\cL)>m)\le ce^{-dm}$ for all $m>0$. Put $R=R(\cL)$ and $R_{(j)}=R(\cL^{(j)})$. By Lemma~\ref{lem:resample}(i), they have the same law.

\paragraph{Other time intervals.} The same definitions apply to a landscape $\Lambda$ on a time interval $[t_0,t_0+\tau]$: we let $R(\Lambda)$ be the functional above evaluated at the time shift of $\Lambda$ by $-t_0$.
In the original time variables, this replaces $|s|$ by $s-t_0$ in $G$. By the stationarity in (I2), the tail bound for $R(\cL)$ is unchanged. This is used in Section~\ref{sec:window} with $t_0=-\tau$.

\begin{lemma}\label{lem:modulus}
Let $f:[s_0,s_1]\to\R^k$ with $\|f\|\le K$, and let $\delta>0$, $A>0$. Suppose that $\|f(s)-\tfrac12(f(s-\delta')+f(s+\delta'))\|\le A\delta'^{2/3}$ whenever $\delta'=2^m\delta$, $m\ge0$, and $[s-\delta',s+\delta']\subset[s_0,s_1]$. Then for $s_0\le s<s+\delta\le s_1$ with $\delta\le(s_1-s_0)/4$,
\[
\|f(s+\delta)-f(s)\|\le5A\delta^{2/3}+\frac{8K\delta}{s_1-s_0}.
\]
\end{lemma}

\begin{proof}
Suppose $s\le(s_0+s_1)/2$; otherwise reflect time. Let $d_m=f(s+2^m\delta)-f(s)$. The hypothesis at the point $s+2^m\delta$ with $\delta'=2^m\delta$ gives $\|d_m-\tfrac12d_{m+1}\|\le A(2^m\delta)^{2/3}$ as long as $s+2^{m+1}\delta\le s_1$. Let $M$ be the largest integer with $s+2^M\delta\le s_1$. Then $\|d_0\|\le2^{-M}\|d_M\|+A\delta^{2/3}\sum_{m<M}2^{-m/3}\le2^{-M}\cdot2K+5A\delta^{2/3}$, and $2^{M+1}\delta>s_1-s\ge(s_1-s_0)/2$.
\end{proof}

\paragraph{Choice of parameters.} Put
\[
K=\varepsilon^{-2\eta},\qquad\Delta=\varepsilon^{2/3-10\eta},\qquad a_0=\tfrac13+6\eta .
\]
$K$ bounds the optimiser on the event $\{R\le\varepsilon^{-\eta}\}$. $\Delta$ is the spatial resolution: it must exceed the displacements across one strip, which Lemma~\ref{lem:reg} bounds by multiples of $\varepsilon^{2/3-8\eta}$. Strips within $\varepsilon^{a_0}$ of the times $0$ and $\tau$ are treated separately. There are about $\varepsilon^{a_0-1}$ of them and each contributes at most $\varepsilon^{2/3-4\eta}$, so $a_0$ must exceed $\tfrac13+4\eta$; and $a_0\le\tfrac13+6\eta$ keeps the term $K\varepsilon^{1-a_0}$ in the proof of Lemma~\ref{lem:reg}(ii) below $\Delta/4$.

\begin{lemma}\label{lem:reg}
There is $\varepsilon_0>0$ such that for $\varepsilon<\varepsilon_0$ the following hold for a directed landscape $\cL$ on $[0,\tau]$ with $R(\cL)\le\varepsilon^{-\eta}$.
\begin{enumerate}
\item[(i)] Every optimiser $\pi$ from $(0^k,0)$ to $(y^k,\tau)$ satisfies $\sup_s\|\pi(s)\|\le K$ and $\|\pi(t_j)-\pi(t_{j-1})\|\le\Delta/4$ for all $j$.
\item[(ii)] If $t_j\ge\varepsilon^{a_0}$ and $|v|\le K$, every geodesic $g$ from $(0,0)$ to $(v,t_j)$ satisfies $|g(s)-v|\le3\Delta/8$ for all $s\in[t_{j-1},t_j]$.
\end{enumerate}
\end{lemma}

\begin{proof}
Write $R=R(\cL)$. Restrictions of optimisers are optimisers, so the transversal bound of (I6) applies to any three times along $\pi$ or $g$.

(i) With times $(0,s,\tau)$: $\|\pi(s)-(s/\tau)y^k\|\le cRG(0^k,y^k,0,\tau)^\eta\tau^{2/3}$, and $G(0^k,y^k,0,\tau)$ is a constant. So $\sup\|\pi\|\le C+C\varepsilon^{-\eta}\le K$. With times $(s-\delta',s,s+\delta')$, $\delta'\in[\varepsilon,\tau]$: here $G\le(1+2kK(2\delta')^{-2/3})(1+\tau/(2\delta'))(1+|\log2\delta'|)\le CK\varepsilon^{-2}$, so the second difference is at most $cR(CK\varepsilon^{-2})^\eta\delta'^{2/3}\le\varepsilon^{-4\eta}\delta'^{2/3}$. Lemma~\ref{lem:modulus} on $[0,\tau]$ with $\delta=\varepsilon$ gives $\|\pi(t_j)-\pi(t_{j-1})\|\le5\varepsilon^{2/3-4\eta}+8K\varepsilon/\tau\le\Delta/4$.

(ii) We prove the estimate for a geodesic $g$ from $(x,0)$ to $(v,D)$ whenever $|x|\le2K$, $|v|\le K$ and $\varepsilon^{a_0}\le D\le\tau$. Here $G(x,v,0,D)\le(1+3K\varepsilon^{-2/3})(1+|\log D|)\le C\varepsilon^{-1}$ for small $\varepsilon$. The transversal bound on $[0,D]$ therefore gives $\sup|g|\le2K+CR\varepsilon^{-\eta}D^{2/3}\le CK$.
As in (i), on any subinterval of length at least $\varepsilon$ we have $G\le CK\varepsilon^{-2}$ and $cRG^\eta\le\varepsilon^{-4\eta}$. Applying Lemma~\ref{lem:modulus} to $g$ on $[0,D]$ with $\delta=\varepsilon\le D/4$ gives
\[
|g(D-\varepsilon)-v|\le5\varepsilon^{2/3-4\eta}+CK\varepsilon/D .
\]
On $[D-\varepsilon,D]$ the transversal bound gives a deviation of at most $\varepsilon^{2/3-4\eta}$ from the linear interpolation between $g(D-\varepsilon)$ and $v$. Since $K\varepsilon/D\le\varepsilon^{2/3-8\eta}$, we get $\sup_{[D-\varepsilon,D]}|g-v|\le C\varepsilon^{2/3-8\eta}\le3\Delta/8$ for small $\varepsilon$. Take $x=0$ and $D=t_j$.
\end{proof}

\begin{lemma}[A priori bound]\label{lem:apriori}
For every $q<\infty$ there is $C_q$ with $\|(X-X^{(j)})_+\|_{L^q}\le C_q\,\varepsilon^{1/3-2\eta}$ for all $j$ and all $\varepsilon\le\tau/4$.
\end{lemma}

\begin{proof}
Let $\bu=\pi(t_{j-1})$, $\bv=\pi(t_j)$ (so $\bu=0^k$ if $j=1$ and $\bv=y^k$ if $j=n$). By metric composition in $\cL$ and in $\cL^{(j)}$ and Lemma~\ref{lem:resample}(ii),
\[
X-X^{(j)}\le\cL(\bu,t_{j-1};\bv,t_j)-\cL^{(j)}(\bu,t_{j-1};\bv,t_j)=\cK(\bu,t_{j-1};\bv,t_j)-\cK^{(j)}(\bu,t_{j-1};\bv,t_j),
\]
where at the first and last strips we omit the zero-duration prefix and suffix, respectively. The last equality holds since the quadratic terms are the same. By (I6) each term is at most $R\,G^\eta\varepsilon^{1/3}$, respectively $R_{(j)}G^\eta\varepsilon^{1/3}$, with $G=G(\bu,\bv,t_{j-1},t_j)\le(1+2k\sup\|\pi\|\varepsilon^{-2/3})(1+\tau/\varepsilon)(1+|\log\varepsilon|)$ and $\sup\|\pi\|\le C(1+R)$ as in the proof of Lemma~\ref{lem:reg}(i). So $(X-X^{(j)})_+\le C(R+R_{(j)})(1+R)^\eta\varepsilon^{1/3-2\eta}$, and $R$, $R_{(j)}$ have exponential tails.
\end{proof}

\subsection{The theorem}

\begin{theorem}\label{thm:cond}
Let $0<\eta\le1/54$; for instance $\eta=1/54\approx0.0185$ works. Then $\E\Var(X\mid\cG)\le C\varepsilon^{2\eta}$ for all small $\varepsilon$, where $\cG=\cG_\varepsilon$. Consequently $X$ is $\cF^{nw}_\tau$-measurable.
\end{theorem}

\begin{proof}
By Lemma~\ref{lem:resample}(iii), $\E\Var(X\mid\cG)\le\sum_j\E(X-X^{(j)})_+^2$. Let $\mathcal J$ be the set of $j$ with $t_{j-1}\ge\varepsilon^{a_0}$ and $\tau-t_j\ge\varepsilon^{a_0}$, and $\rho_j=\min(t_{j-1},\tau-t_j)$.

\emph{Boundary strips.} There are at most $2\varepsilon^{a_0-1}+2$ indices $j\notin\mathcal J$. By Lemma~\ref{lem:apriori} with $q=2$ their total contribution is at most $C\varepsilon^{a_0-1}\varepsilon^{2/3-4\eta}=C\varepsilon^{2\eta}$.

\emph{Bulk strips.} Let $j\in\mathcal J$ and consider the event
\[
\Gamma_j=\{\max(R,R_{(j)})\le\varepsilon^{-\eta}\}\cap\mathsf{Close}(t_{j-1},\Delta)^c\cap\mathsf{Close}(t_j,\Delta)^c .
\]
On $\Gamma_j$ take any optimiser $\pi$ and put $\bu=\pi(t_{j-1})$, $\bv=\pi(t_j)$. By \eqref{eq:close}, the $v_i$ are more than $\Delta$ apart and $E_k(t_{j-1},\Delta)$ does not occur for $\pi$. Lemma~\ref{lem:reg}(i) gives $|v_i|\le K$ and $|u_i-v_i|\le\Delta/4$. If $g_i$ is a geodesic of $\cL^{(j)}$ from the root to $(v_i,t_j)$, then by Lemma~\ref{lem:reg}(ii) it stays within $3\Delta/8$ of $v_i$ throughout the strip. Thus the $g_i$ are disjoint there and $|u_i'-u_i|<\Delta$ for $u'_i=g_i(t_{j-1})$. Lemma~\ref{lem:key} now gives $X-X^{(j)}\le m_k(\bu';t_{j-1})-m_k(\bu;t_{j-1})\le0$.

By Proposition~\ref{prop:Hk} at $t_{j-1}$ and $t_j$ and the common tail bound for $R$ and $R_{(j)}$,
\[
\PP(\Gamma_j^c)\le2ce^{-d\varepsilon^{-\eta}}+2C(\Delta\cdot\rho_j^{-2/3})^{1-\eta}\le3C(\Delta\cdot\rho_j^{-2/3})^{1-\eta}
\]
for small $\varepsilon$; note $\Delta\cdot\rho_j^{-2/3}\le\varepsilon^{2/3-10\eta-2a_0/3}<1$. By H\"older's inequality with exponents $p=1/\eta$ and $p/(p-1)$, and Lemma~\ref{lem:apriori} with $q=2p$,
\[
\E(X-X^{(j)})_+^2\le\|(X-X^{(j)})_+\|_{L^{2p}}^2\,\PP(\Gamma_j^c)^{1-\eta}\le C\varepsilon^{2/3-4\eta}\,(\Delta\cdot\rho_j^{-2/3})^{1-2\eta}.
\]
Since $\sum_{j\in\mathcal J}\rho_j^{-(2/3)(1-2\eta)}\le2\sum_{i=1}^n(i\varepsilon)^{-2/3+4\eta/3}\le C\varepsilon^{-1}$, the bulk strips contribute at most
\[
C\varepsilon^{2/3-4\eta}\cdot\varepsilon^{(2/3-10\eta)(1-2\eta)}\cdot\varepsilon^{-1}\le C\varepsilon^{1/3-16\eta}.
\]
For $\eta\le1/54$ this is at most $C\varepsilon^{2\eta}$.

\emph{Conclusion.} $\cG_\varepsilon\subset\cF^{nw}_\tau$, so $\E\Var(X\mid\cF^{nw}_\tau)\le\E\Var(X\mid\cG_\varepsilon)\le C\varepsilon^{2\eta}$ for all small $\varepsilon=\tau/n$. Hence $\Var(X\mid\cF^{nw}_\tau)=0$ almost surely and $X$ is $\cF^{nw}_\tau$-measurable.
\end{proof}

\begin{proof}[Proof of Theorem~\ref{thm:ALE}]
By Theorem~\ref{thm:cond}, \eqref{eq:goal} holds for all $k\ge2$, $y\in\R$ and $\tau>0$; for $k=1$ it holds by the definition of $\cF^{nw}_\tau$. For fixed $\tau$, intersect the full-probability events for all $k$ and rational $y$. Continuity recovers each partial sum at every $y$, and successive differences recover the lines as random elements of the compact-open function space.
\end{proof}

\section{Proof of Theorem~\ref{thm:ensemble}: setup and strategy} \label{sec:setup}
The proof of Theorem~\ref{thm:ensemble}, in this section and the next two, runs parallel to the proof of Theorem~\ref{thm:ALE} in Sections~\ref{sec:strategy}--\ref{sec:partIII},
and we cite from those sections whatever can be used without change, most importantly the estimate for bead configurations across Brownian motions, Theorem~\ref{thm:beads}.
Three things are different. The high-paths identity for the Airy line ensemble is replaced by its Brownian analogue (B3).
The estimate for the optimiser at a fixed time becomes simpler, because one of the two line ensembles involved is exactly Brownian.
And there is a new source of randomness: over a finite time window $[-\tau,0]$ the lower lines of $\fB_{-\tau}$ are independent of the top line during the window.
Their influence on $\fB_0$ disappears as $\tau \to \infty$, which we deduce from the existence of the limit \eqref{eqn:Wk}.

To keep the parallel visible we reuse the notation of Sections~\ref{sec:strategy}--\ref{sec:partIII} with new meanings: the symbols $X$, $X^{(j)}$, $\cG$, $h_j$, $\xi_j$, $\cL^{(j)}$, $R$, $G$,
the defect $m_k$ and the events $\mathsf{Close}(r,\Delta)$ are redefined below for the stationary setting. The parameters $\eta$, $K$, $\Delta$ and $a_0$ are the same.

\subsection{Reduction}
Let $T \in \R$ and let $\cL^T(\bx,s;\by,t) = \cL(\bx,s+T;\by,t+T)$, which has the law of $\cL$ by (I2). By \eqref{eqn:Wk} and \eqref{eqn:fB} its stationary line ensemble at time $0$ is $\fB_T$, and its Busemann function \eqref{eqn:W} is
$(x,s) \mapsto W(x,s+T) - W(0,T)$, whose increments over $\R \times (-\infty,0]$ generate $\cF^W_T$. So it suffices to prove Theorem~\ref{thm:ensemble} for $T=0$.
The lines of $\fB_0$ are continuous and determined by their partial sums, so the theorem is equivalent to: for all $k \ge 1$ and $y \in \R$,
\begin{equation}\label{eq:goal-st}
X = X_k(y):=\cW_k(y^k,0) = \sum_{i \le k} \fB_{0,i}(y) \quad\text{is $\cF^W_0$-measurable.}
\end{equation}
For $k=1$ this holds because $\cW_1(y,0) = W(y,0) - W(0,0)$.

\subsection{The window} \label{sec:window}
Fix $k \ge 2$ and $y \in \R$ for the rest of the proof. Fix also $\tau > 0$; we work on the time window $[-\tau,0]$, and let $\tau \to \infty$ only at the very end. Put
\[
B = (B_1,\dots,B_k), \qquad B_i = \fB_{-\tau,i}, \qquad \beta = (B_2,\dots,B_k).
\]
By (B2) and (I1), $B_1,\dots,B_k$ are independent Brownian motions with diffusion coefficient $2$, and they are independent of $\cL$ restricted to $[-\tau,0]$.
We think of $B$ as an initial condition at time $-\tau$. Let $H_m$ be the high-paths function of Section~\ref{sec:lines}; it uses the first $m$ lines of $B$, and $H_1(B;z) = B_1(z)$. For $m \in \{1,k\}$ and $\bz \in \R^m_\le$ define
\begin{equation} \label{eq:fh}
\fh_m(\bz,-\tau) = H_m(B;\bz), \qquad \fh_m(\bz,r) = \max_{\bx \in \R^m_\le} \big[ H_m(B;\bx) + \cL(\bx,-\tau;\bz,r) \big] \quad (-\tau < r \le 0),
\end{equation}
and write $\mathfrak{h}^{Br} = \fh_1$, so that $\mathfrak{h}^{Br}(x,-\tau) = B_1(x)$ and $\mathfrak{h}^{Br}(x,r) = \max_z [B_1(z) + \cL(z,-\tau;x,r)]$. Thus $\mathfrak{h}^{Br}$ is the KPZ fixed point started from $B_1$ at time $-\tau$, and $\fh_k$ is its analogue for $k$ disjoint paths,
started from the high-paths function $H_k(B;\cdot)$.
The superscript refers to the Brownian initial condition $B_1$ at time $-\tau$; the dependence on $\tau$ is suppressed. Let
\[
R_B = \sup_{x \in \R}\ \max_{i \le k}\ \frac{|B_i(x)|}{(1+|x|)^{3/4}} .
\]
Bounding the supremum of $|B_i|$ over $[-2^{j+1},2^{j+1}]$ by the reflection principle and summing over $j \ge 0$ gives $\PP(R_B > m) \le Ce^{-cm^2}$ for $m \ge 0$.

\paragraph{Regularity on the window.} Fix $\eta \in (0,1/54]$, as in Section~\ref{sec:partIII}. A \emph{landscape on $[-\tau,0]$} is the restriction of $\cL$, its one-path and $k$-path values, to times $-\tau \le s<t \le 0$.
We use the bounds of (I6) for such a landscape in the form given in Section~\ref{sec:reg}, for the time interval $[-\tau,0]$: $R = R(\cL) \ge 1$ is the functional defined there, $G$ denotes the function of (I6) with $|s|$ replaced by $s+\tau$,
and both bounds of (I6) hold with $R$ in place of the random constants. The transversal bound applies to composition triples, in particular to three points on an optimiser.

For $r \in \R$ and $\bz \in \R^k_\le$ define the \emph{defect} of $\fB_r$ at $\bz$,
\begin{equation} \label{eq:defect}
m_k(\bz;r) = \min_{w \in \GT(\bz)} \sum_{j=1}^{k-1} \sum_{p=1}^{k-j} (\fB_{r,j} - \fB_{r,j+1})(w_{j,p}) = \sum_{p=1}^k \fB_{r,1}(z_p) - H_k(\fB_r;\bz),
\end{equation}
where the second equality is Lemma~\ref{lem:GT}. It is the counterpart of the defect $m_k$ of Section~\ref{sec:strategy}; unlike there, it may be negative, because the lines of $\fB_r$ are not ordered.

\begin{lemma} \label{lem:setup}
\begin{enumerate}
\item[(i)] For $m \in \{1,k\}$ and $\bx \in \R^m_\le$, $|H_m(B;\bx)| \le k^2 R_B (1+\|\bx\|_\infty)^{3/4}$. The maximum in \eqref{eq:fh} is attained.
\item[(ii)] For $-\tau \le r < r' \le 0$ and $\bz' \in \R^m_\le$, $\ \fh_m(\bz',r') = \max_{\bz \in \R^m_\le} [\fh_m(\bz,r) + \cL(\bz,r;\bz',r')]$, and the maximum is attained.
\item[(iii)] Almost surely, for all $r \in [-\tau,0]$, $x \in \R$ and $\bz \in \R^k_\le$,
\[
\mathfrak{h}^{Br}(x,r) = W(x,r) - W(0,-\tau), \qquad \cW_k(\bz,r) = \fh_k(\bz,r) - \fh_k(0^k,r),
\]
and consequently $\sum_{i \le k} \mathfrak{h}^{Br}(z_i,r) - \fh_k(\bz,r) = m_k(\bz;r) + c(r)$, where $c(r) = k\,\mathfrak{h}^{Br}(0,r) - \fh_k(0^k,r)$ does not depend on $\bz$.
\end{enumerate}
Parts (i) and (ii) use only that $B$ is continuous with $R_B < \infty$ and that $\cL$ satisfies (I1) and the first bound on $[-\tau,0]$.
\end{lemma}

\begin{proof}
(i) By Lemma~\ref{lem:GT}, $H_m(B;\bx)$ is a sum of $m$ values of $B_1$ minus a sum of $m(m-1)/2$ values of differences $B_j - B_{j+1}$, all at points of $[x_1,x_m]$. This gives the bound, since $m + m(m-1) \le k^2$.
By the first bound, $\cL(\bx,-\tau;\bz,r) \le -\|\bx-\bz\|^2/(r+\tau) + R\,G(\bx,\bz,-\tau,r)^\eta (r+\tau)^{1/3}$ and $G(\bx,\bz,-\tau,r) \le C(1+\|\bx\|_1)$ with $C$ depending on $\bz$ and $r$.
The function $\bx \mapsto H_m(B;\bx)$ is continuous by Lemma~\ref{lem:GT}, because $\GT(\bx)$ is compact and depends continuously on $\bx$. So the function maximised in \eqref{eq:fh} is continuous and tends to $-\infty$ as $\|\bx\| \to \infty$.

(ii) For $r = -\tau$ this is the definition. For $r > -\tau$, insert the metric composition (I1) at time $r$ into \eqref{eq:fh} for $(\bz',r')$ and exchange the two maxima. The maximum over $\bz$ is attained at the position at time $r$ of an optimiser from
$(\bx^*,-\tau)$ to $(\bz',r')$, where $\bx^*$ is a maximiser in \eqref{eq:fh}.

(iii) By (B3) at time $-\tau$, $H_m(B;\bx) = \cW_m(\bx,-\tau)$ for all $\bx$, for $m=1$ and $m=k$. For $m=1$ this reads $B_1(z) = W(z,-\tau) - W(0,-\tau)$, and \eqref{eqn:Wevolution} with $s=-\tau$ gives the first identity.
For $m=k$ and $r > -\tau$, (B4) with $s=-\tau$ and $t=r$ gives $\cW_k(\bz,r) = M_k(\bz) - M_k(0^k)$ with $M_k = \fh_k(\cdot,r)$; for $r=-\tau$ the second identity is (B3) and $H_k(B;0^k)=0$.
For the last claim, the first identity gives $\mathfrak{h}^{Br}(z,r) - \mathfrak{h}^{Br}(0,r) = W(z,r) - W(0,r) = \fB_{r,1}(z)$, and the second identity with (B3) at time $r$ gives $\fh_k(\bz,r) - \fh_k(0^k,r) = H_k(\fB_r;\bz)$. Subtract and use \eqref{eq:defect}.
\end{proof}

By Lemma~\ref{lem:setup}(iii) at $r=0$,
\begin{equation} \label{eq:XyX0}
X = X^y - X^0, \qquad\text{where}\quad X^y := \fh_k(y^k,0)
\end{equation}
and $X^0$ is the same quantity for the endpoint $0$ in place of $y$. From now on all statements about $X^y$ are made for an arbitrary endpoint $y \in \R$; they will be applied to the endpoint $y$ of \eqref{eq:goal-st} and to the endpoint $0$.

An \emph{optimiser for $X^y$} is a pair $(\bx^*,\pi)$, where $\bx^*$ is a maximiser in \eqref{eq:fh} for $(\bz,r) = (y^k,0)$, $m=k$, and $\pi = (\pi_1,\dots,\pi_k)$ is an optimiser of $\cL$ from $(\bx^*,-\tau)$ to $(y^k,0)$; we put $\pi(-\tau) = \bx^*$.
Optimisers for $X^y$ exist by Lemma~\ref{lem:setup}(i) and (I1).

\begin{lemma} \label{lem:optimiser}
Let $(\bx^*,\pi)$ be an optimiser for $X^y$. Then for every $r \in [-\tau,0)$, the point $\pi(r)$ maximises $\bz \mapsto \fh_k(\bz,r) + \cL(\bz,r;y^k,0)$ over $\R^k_\le$, and the maximum is $X^y$. Moreover, for $-\tau \le r<r'<0$,
$\ \fh_k(\pi(r'),r') = \fh_k(\pi(r),r) + \cL(\pi(r),r;\pi(r'),r')$.
\end{lemma}

\begin{proof}
By Lemma~\ref{lem:setup}(ii), $\fh_k(\bz,r) + \cL(\bz,r;y^k,0) \le X^y$ for all $\bz$. Since $\pi$ is an optimiser of $\cL$,
\[
X^y = H_k(B;\bx^*) + \cL(\bx^*,-\tau;\pi(r),r) + \cL(\pi(r),r;y^k,0) \le \fh_k(\pi(r),r) + \cL(\pi(r),r;y^k,0) \le X^y .
\]
So equality holds throughout, which gives the first claim and
\[
\fh_k(\pi(r),r) = H_k(B;\bx^*) + \cL(\bx^*,-\tau;\pi(r),r).
\]
The second claim follows from this identity at $r$ and at $r'$, and from the composition along the optimiser,
\[
\cL(\bx^*,-\tau;\pi(r'),r') = \cL(\bx^*,-\tau;\pi(r),r) + \cL(\pi(r),r;\pi(r'),r').
\]
\end{proof}

\subsection{Strategy} \label{sec:strategy-st}
The strategy is that of Section~\ref{sec:strategy}. Let $\varepsilon = \tau/n$, $t_j = -\tau + j\varepsilon$ for $0 \le j \le n$, and
\[
\cG = \cG_{\varepsilon,\tau} = \sigma\big( B_1,\ \mathfrak{h}^{Br}(\cdot,t_1),\dots,\mathfrak{h}^{Br}(\cdot,t_n) \big).
\]
By Lemma~\ref{lem:setup}(iii), $\mathfrak{h}^{Br}(\cdot,t_j) = W(\cdot,t_j) - W(0,-\tau)$, so $\cG \subset \cF^W_0$, and it suffices to show that $\E\Var(X \mid \cG_{\varepsilon,\tau})$ is small when $\varepsilon$ is small and $\tau$ is large.
Given $\cG$, the landscape in the time strips $[t_{j-1},t_j]$ gives conditionally independent pieces, and there is one more independent block, the lower lines $\beta$. The Efron--Stein inequality bounds $\Var(X \mid \cG)$ by the sum of the mean squared changes of $X$ when one block is resampled.
The strips are treated as before: resampling strip $j$ changes $X^y$ by at most a difference of the defect $m_k(\cdot\,;t_{j-1})$ at two nearby points (Section~\ref{sec:completion}), and this vanishes unless two beads of a bead maximiser at time $t_{j-1}$ or $t_j$ are close, which has probability at most $(\Delta|t_j|^{-2/3})^{1-\eta}$ (Section~\ref{sec:beadestimate}).
The block $\beta$ contributes $\tfrac12 \E(X - X^{(\beta)})^2$, where $X^{(\beta)}$ is $X$ computed with an independent copy of $\beta$. This does not depend on $\varepsilon$, and it tends to zero as $\tau \to \infty$, because by \eqref{eqn:Wk} $X$ is the almost sure limit of functions of $\cL$ on $[-\tau,0]$ alone.

\section{Proof of Theorem~\ref{thm:ensemble}: the bead estimate} \label{sec:beadestimate}
In this section $k \ge 2$, $y \in \R$ and a time $r<0$ are fixed; the window $[-\tau,0]$ plays no role. Let
\[
F_r(\bz) = H_k(\fB_r;\bz) + \cL(\bz,r;y^k,0), \qquad \bz \in \R^k_\le .
\]
By Lemma~\ref{lem:setup}(iii), if $-\tau < r < 0$ then almost surely $F_r$ differs from $\bz \mapsto \fh_k(\bz,r) + \cL(\bz,r;y^k,0)$ by a constant, so by Lemma~\ref{lem:optimiser} the position at time $r$ of an optimiser for $X^y$ is a maximiser of $F_r$.
For $\bx\in\R^j_\le$ write $\bar\bx=(y-x_j,\dots,y-x_1)$. Define $\tilde\fA$ and $\cB'$ by
\[
\sum_{i\le j}\tilde\fA_i(x)=\cL\big((y-x)^j,r;y^j,0\big)\quad(j\ge1),\qquad\cB'_i(x)=\tilde\fA_i(y-x).
\]

\begin{lemma}\label{lem:rep-st}
\begin{enumerate}
\item[(i)] $\tilde\fA\eqd\fA_{|r|}$, and $\tilde\fA$ is independent of $\fB_r$.
\item[(ii)] Almost surely, for all $\bz\in\R^k_\le$,
$\ \cL(\bz,r;y^k,0)=\sum_p\cB_1'(z_p)-\min_{w'\in\GT(\bz)}\sum_{j,p}(\cB'_j-\cB'_{j+1})(w'_{j,p})$.
\item[(iii)] Let $D_k=\cB_1'+\fB_{r,1}$, $D_{k-j}=\cB'_{j+1}-\cB'_j$, $D_{k+j}=\fB_{r,j+1}-\fB_{r,j}$ for $1 \le j \le k-1$. Then for all $\bz$, the maximum of $\Psi_D(x)$ over the bead configurations $x \in \cD_k(\R)$ with level $k$ equal to $\bz$ is $F_r(\bz)$.
Consequently, if $\bz$ maximises $F_r$, and $w,w'$ are minimising patterns for $\bz$ in \eqref{eq:defect} and in (ii), then $x$ given by $x_{k,p}=z_p$, $x_{k-j,p}=w'_{j,p}$, $x_{k+j,p}=w_{j,p}$ maximises $\Psi_D$ over $\cD_k(\R)$.
\end{enumerate}
\end{lemma}

In (iii) the Airy lines are placed on the levels below $k$ and the Brownian lines on the levels above, so that $D$ has the form used in Section~\ref{sec:partII}; the bead problem is symmetric in the two sides.

\begin{proof}
(i), (ii). This is Lemma~\ref{lem:rep}(i),(ii) with the time interval $[r,1]$ there replaced by $[r,0]$, and the proof is the same: by (I2), $\tilde\cL(\mathbf a,s;\mathbf b,t):=\cL(\bar{\mathbf b},-t;\bar{\mathbf a},-s)$ is an extended directed landscape whose
time-indexed Airy line ensemble at time $|r|$ is $\tilde\fA$. It depends only on $\cL$ on $[r,0]$, while $\fB_r$ is a function of $\cL$ on $(-\infty,r]$, which gives (i) by (I1). Then (ii) is the high-paths identity (I3) for $\tilde\cL$, with Lemma~\ref{lem:GT} and the row-wise bijection $w\mapsto\bar w$ from $\GT(\bar\bz)$ to $\GT(\bz)$.

(iii). As in the proof of Lemma~\ref{lem:rep}(iii), a bead configuration with level $k$ equal to $\bz$ is a pair of patterns $w',w \in \GT(\bz)$, on the levels below and above $k$, and for it
\[
\Psi_D(x) = \sum_p \fB_{r,1}(z_p) - \sum_{j,p} (\fB_{r,j} - \fB_{r,j+1})(w_{j,p}) + \sum_p \cB'_1(z_p) - \sum_{j,p} (\cB'_j - \cB'_{j+1})(w'_{j,p}).
\]
Maximising over $w$ gives $H_k(\fB_r;\bz)$ by Lemma~\ref{lem:GT}, and maximising over $w'$ gives $\cL(\bz,r;y^k,0)$ by (ii).
\end{proof}

Let $\mathsf{Close}(r,\Delta)$ be the event that some maximiser of $\Psi_D$ over $\cD_k(\R)$ has two different beads within $\Delta$ of each other. It is measurable by the argument preceding \eqref{eq:close}.

\begin{lemma} \label{lem:close}
Let $\Delta > 0$ and let $\bz$ be a maximiser of $F_r$. Suppose that
\begin{enumerate}
\item[(a)] $z_{p+1} - z_p \le \Delta$ for some $p$, or
\item[(b)] $m_k(\bz';r) > m_k(\bz;r)$ for some $\bz' \in \R^k_\le$ with $|z_i' - z_i| \le \Delta$ for all $i$.
\end{enumerate}
Then $\mathsf{Close}(r,\Delta)$ occurs.
\end{lemma}

\begin{proof}
Let $w,w'$ and $x$ be as in Lemma~\ref{lem:rep-st}(iii), so that $x$ maximises $\Psi_D$. In case (a) the beads $(k,p)$ and $(k,p+1)$ are within $\Delta$. In case (b), if $z'_p\le w_{1,p}\le z'_{p+1}$ held for all $p$, then $w$ would belong to $\GT(\bz')$, and \eqref{eq:defect} would give
$m_k(\bz';r)\le m_k(\bz;r)$. So $w_{1,p} < z'_p \le z_p + \Delta$ or $w_{1,p} > z'_{p+1} \ge z_{p+1} - \Delta$ for some $p$. Since $z_p \le w_{1,p} \le z_{p+1}$, the bead $(k+1,p)$ is within $\Delta$ of the bead $(k,p)$ or of the bead $(k,p+1)$.
\end{proof}

\begin{proposition}\label{prop:close}
Let $k\ge2$ and $\eta\in(0,1)$. There is $C=C_{k,\eta}$ such that for all $y\in\R$, $r<0$ and $\Delta>0$, we have $\PP(\mathsf{Close}(r,\Delta))\le C(\Delta\cdot|r|^{-2/3})^{1-\eta}$.
\end{proposition}

This is the counterpart of Proposition~\ref{prop:Hk}. There the bound involves the distance of $r$ to both endpoints of the time interval; here only the distance $|r|$ to the final time appears.

\begin{proof}
Put $\rho = |r|$ and $\delta = \Delta \rho^{-2/3}$; we may assume $\delta \le 2^{-6}$. Let $\hat D_\ell(s)=\rho^{-1/3}D_\ell(y+\rho^{2/3}s)$, and define, for $s\in\R$ and $i \le k$,
\[
\cA_i(s)=\rho^{-1/3}\cB'_i(y+\rho^{2/3}s)+s^2 ,\qquad
\cA^\infty_i(s)=\rho^{-1/3}\big[\fB_{r,i}(y+\rho^{2/3}s) - \fB_{r,i}(y)\big].
\]
By (B2) and Brownian scaling, $\cA^\infty_1,\dots,\cA^\infty_k$ are independent Brownian motions with diffusion coefficient $2$. Since $\cB'_i(y+\rho^{2/3}s) = \tilde\fA_i(-\rho^{2/3}s)$, the scaling in (I3) and the reflection invariance in (I5) show that $\cA$ is a stationary Airy line ensemble,
and it is independent of $\cA^\infty$ by Lemma~\ref{lem:rep-st}(i). Up to an additive constant in each coordinate,
\[
\hat D_k(s)=\cA_1(s)+\cA^\infty_1(s)-s^2,\qquad\hat D_{k-j}=-(\cA_j-\cA_{j+1}),\qquad\hat D_{k+j}=-(\cA^\infty_j-\cA^\infty_{j+1}),
\]
which is \eqref{eq:hatD} with $\lambda=\infty$. The map $x\mapsto(x-y)\rho^{-2/3}$ sends maximisers of $\Psi_D$ to maximisers of $\Psi_{\hat D}$ and divides distances by $\rho^{2/3}$. So $\mathsf{Close}(r,\Delta)$ is the set $\mathsf{Close}_\infty(\delta)$ of Section~\ref{sec:rescaling},
and the claim is Proposition~\ref{prop:hatD} with $\lambda=\infty$.
\end{proof}

\section{Proof of Theorem~\ref{thm:ensemble}: completion} \label{sec:completion}
We keep the setup of Section~\ref{sec:window}: $k \ge 2$, the window $[-\tau,0]$, the initial lines $B = (B_1,\beta)$, the functions $\mathfrak{h}^{Br}$ and $\fh_k$, and $X = X^y - X^0$. Constants may depend on $k$, $y$ and $\tau$.
The exponent $\eta\in(0,1/54]$ was fixed in Section~\ref{sec:window}; the same $\eta$ is used in Proposition~\ref{prop:close}. Let $\varepsilon=\tau/n$ and $t_j=-\tau+j\varepsilon$, $0 \le j \le n$.

\subsection{Blocks and resampling}
Let $\xi_j$ be the restriction of $\cL$ (its one-path and $k$-path values) to pairs of times $t_{j-1}\le s<t\le t_j$, a random continuous function on its domain, which we regard as an element of a Polish space. By (I1) the $\xi_j$ are independent of each other and of $B$,
and by metric composition at the grid times $\cL$ on $[-\tau,0]$ is a function of them; we write $\cL=\Gamma(\xi_1,\dots,\xi_n)$. All maps here are measurable, since by continuity the suprema may be taken over rational points.
So the random objects in play are functions of the $n+2$ independent blocks
\[
B_1,\qquad \beta = (B_2,\dots,B_k),\qquad \xi_1,\ \dots,\ \xi_n .
\]
Put $h_0 = B_1$ and $h_j=\mathfrak{h}^{Br}(\cdot,t_j)$. By Lemma~\ref{lem:setup}(ii) with $m=1$,
\[
h_j(x)=\max_{z}\big[h_{j-1}(z)+\xi_j(z,t_{j-1};x,t_j)\big],
\]
so $h_j=F_j(h_{j-1},\xi_j)$ for measurable maps $F_j$. Recall $\cG=\sigma(h_0,h_1,\dots,h_n)$.
Let $\kappa_j(\varphi,\psi;\cdot)$ be a regular conditional distribution of $\xi_j$ given $(h_{j-1},h_j)=(\varphi,\psi)$.

\begin{lemma}\label{lem:blocks}
Given $\cG$, the variables $\beta,\xi_1,\dots,\xi_n$ are conditionally independent, $\beta$ has its unconditional law, and $\xi_j$ has conditional law $\kappa_j(h_{j-1},h_j;\cdot)$.
\end{lemma}

\begin{proof}
Apply Lemma~\ref{lem:condind} to the independent variables $\xi_0 := B_1,\xi_1,\dots,\xi_n$ and the chain $h_0 = \xi_0$, $h_j = F_j(h_{j-1},\xi_j)$. It shows that, given $\cG$, the $\xi_j$ are conditionally independent with the stated conditional laws.
The block $\beta$ is independent of $(B_1,\xi_1,\dots,\xi_n)$, and $\cG$ is generated by functions of these variables. So given $\cG$, $\beta$ is independent of $(\xi_1,\dots,\xi_n)$ and has its unconditional law.
\end{proof}

Enlarge the probability space to carry $\beta'$ and $\xi_1',\dots,\xi_n'$ such that, given $(B,\xi_1,\dots,\xi_n)$, they are independent, $\beta'$ has the law of $\beta$, and $\xi'_j$ has law $\kappa_j(h_{j-1},h_j;\cdot)$. Put
\[
\cL^{(j)}=\Gamma(\xi_1,\dots,\xi_{j-1},\xi_j',\xi_{j+1},\dots,\xi_n).
\]
The quantity $X^y$ is a measurable function of the blocks, $X^y = \Phi_y(B_1,\beta,\cL)$. Let
\begin{align*}
X^{y,(j)} &= \Phi_y(B_1,\beta,\cL^{(j)}), & X^{(j)} &= X^{y,(j)} - X^{0,(j)}, \\
X^{y,(\beta)} &= \Phi_y(B_1,\beta',\cL), & X^{(\beta)} &= X^{y,(\beta)} - X^{0,(\beta)}.
\end{align*}
Similarly $\mathfrak{h}^{Br,(j)}$ and $\fh^{(j)}_k$ denote the functions \eqref{eq:fh} computed from $B$ and $\cL^{(j)}$.

\begin{lemma}\label{lem:resample-st}
\begin{enumerate}
\item[(i)] $(B,\cL,\cL^{(j)})\eqd(B,\cL^{(j)},\cL)$ and $(B_1,\beta,\beta',\cL) \eqd (B_1,\beta',\beta,\cL)$. In particular $\cL^{(j)}$ has the law of $\cL$ on $[-\tau,0]$ and is independent of $B$.
\item[(ii)] Almost surely $\mathfrak{h}^{Br,(j)}(\cdot,t_i)=h_i$ for every $i$, and $\cL^{(j)}=\cL$ on pairs of times in $[-\tau,t_{j-1}]$ and on pairs of times in $[t_j,0]$. Consequently $\fh^{(j)}_k(\cdot,r) = \fh_k(\cdot,r)$ for $r \le t_{j-1}$.
\item[(iii)] $\Var(X\mid\cG)\le\tfrac12\,\E\big[(X-X^{(\beta)})^2\mid\cG\big]+\tfrac12\sum_{j=1}^n\E\big[(X-X^{(j)})^2\mid\cG\big]$.
\end{enumerate}
\end{lemma}

\begin{proof}
This is proved as Lemma~\ref{lem:resample}, with Lemma~\ref{lem:blocks} in place of Lemma~\ref{lem:condind}. Given $\cG$, the block $\beta$ may be exchanged with $\beta'$ in the same way as $\xi_j$ with $\xi_j'$,
and $h_i$ is now a measurable function of $(B_1,\xi_1,\dots,\xi_n)$, with $h_0 = B_1$. For (iii) we use the Efron--Stein inequality (I7) for the blocks $\beta,\xi_1,\dots,\xi_n$.
\end{proof}

By Lemma~\ref{lem:resample-st}(i), every almost sure property of $(B,\cL)$ on $[-\tau,0]$ that is used below also holds almost surely for $(B,\cL^{(j)})$: the properties (I1), the two regularity bounds with $R(\cL^{(j)})$ in place of $R(\cL)$,
and Lemma~\ref{lem:setup}(i),(ii) for $\mathfrak{h}^{Br,(j)}$ and $\fh^{(j)}_k$.

\subsection{The key inequality}

\begin{lemma}[Key inequality]\label{lem:key-st}
Let $1<j<n$, let $(\bx^*,\pi)$ be an optimiser for $X^y$, and put $\bu=\pi(t_{j-1})$, $\bv=\pi(t_j)$. Suppose $v_1<\dots<v_k$ and $g_1,\dots,g_k$ are pairwise disjoint paths on $[t_{j-1},t_j]$ with $g_i(t_j) = v_i$ and
\begin{equation} \label{eq:fulllength}
\|g_i\|_{\cL^{(j)}} = \mathfrak{h}^{Br}(v_i,t_j) - \mathfrak{h}^{Br}(u_i',t_{j-1}), \qquad u_i' := g_i(t_{j-1}).
\end{equation}
Then $\bu'\in\R^k_\le$ and, almost surely,
\[
X^y-X^{y,(j)}\le m_k(\bu';t_{j-1})-m_k(\bu;t_{j-1}).
\]
\end{lemma}

\begin{proof}
The paths are disjoint and continuous and end at $v_1 < \dots < v_k$, so they are ordered and $\bu'\in\R^k_\le$. By Lemma~\ref{lem:setup}(ii) for $\cL^{(j)}$, applied at the times $t_j$ and $t_{j-1}$, then the lower bound by disjoint paths in (I1) and \eqref{eq:fulllength},
\[
X^{y,(j)}\ge\fh_k(\bu',t_{j-1})+\sum_i\big[\mathfrak{h}^{Br}(v_i,t_j)-\mathfrak{h}^{Br}(u_i',t_{j-1})\big]+\cL(\bv,t_j;y^k,0),
\]
where by Lemma~\ref{lem:resample-st}(ii) the first and third terms are the same for $\cL$ and $\cL^{(j)}$. For $\cL$, Lemma~\ref{lem:optimiser} gives $X^y = \fh_k(\bu,t_{j-1}) + \cL(\bu,t_{j-1};\bv,t_j) + \cL(\bv,t_j;y^k,0)$, and
$\cL(\bu,t_{j-1};\bv,t_j)\le\sum_i\cL(u_i,t_{j-1};v_i,t_j)\le\sum_i[\mathfrak{h}^{Br}(v_i,t_j)-\mathfrak{h}^{Br}(u_i,t_{j-1})]$ by (I1) and Lemma~\ref{lem:setup}(ii) with $m=1$. So
\[
X^y\le\fh_k(\bu,t_{j-1})+\sum_i\big[\mathfrak{h}^{Br}(v_i,t_j)-\mathfrak{h}^{Br}(u_i,t_{j-1})\big]+\cL(\bv,t_j;y^k,0).
\]
Subtracting, $X^y - X^{y,(j)}$ is at most the value of $\bz \mapsto \sum_i \mathfrak{h}^{Br}(z_i,t_{j-1}) - \fh_k(\bz,t_{j-1})$ at $\bu'$ minus its value at $\bu$. By Lemma~\ref{lem:setup}(iii) this function equals $m_k(\cdot\,;t_{j-1})$ up to an additive constant.
\end{proof}

The next lemma provides the paths $g_i$. In Lemma~\ref{lem:key} they are parts of geodesics from the root; here they are parts of geodesics from the initial condition.

\begin{lemma}\label{lem:strippath}
Let $2 \le j \le n$ and $v \in \R$. Let $x^*$ be a maximiser of $x \mapsto B_1(x) + \cL^{(j)}(x,-\tau;v,t_j)$, and let $g$ be a geodesic of $\cL^{(j)}$ from $(x^*,-\tau)$ to $(v,t_j)$.
Then, almost surely, the restriction of $g$ to $[t_{j-1},t_j]$ has $\cL^{(j)}$-length $\mathfrak{h}^{Br}(v,t_j) - \mathfrak{h}^{Br}(g(t_{j-1}),t_{j-1})$.
\end{lemma}

\begin{proof}
Put $u' = g(t_{j-1})$ and $\ell = \cL^{(j)}(u',t_{j-1};v,t_j)$, which is the length of the restriction of $g$ by (I1). By the choice of $x^*$, the composition along the geodesic $g$, and Lemma~\ref{lem:setup}(ii) for $\cL^{(j)}$ with $m=1$,
\[
\mathfrak{h}^{Br,(j)}(v,t_j) = B_1(x^*) + \cL^{(j)}(x^*,-\tau;u',t_{j-1}) + \ell \le \mathfrak{h}^{Br,(j)}(u',t_{j-1}) + \ell \le \mathfrak{h}^{Br,(j)}(v,t_j).
\]
So $\ell = \mathfrak{h}^{Br,(j)}(v,t_j) - \mathfrak{h}^{Br,(j)}(u',t_{j-1})$. By Lemma~\ref{lem:resample-st}(ii), $\mathfrak{h}^{Br,(j)} = \mathfrak{h}^{Br}$ at the times $t_{j-1}$ and $t_j$.
\end{proof}

\subsection{Regularity}\label{sec:reg-st}
Let $R=R(\cL)$ and $R_{(j)}=R(\cL^{(j)})$, with $R(\cdot)$ the functional of Section~\ref{sec:window}. By Lemma~\ref{lem:resample-st}(i) they have the same law. The constant $R_B$ of Section~\ref{sec:window} controls the initial condition; it is the same for $\cL$ and $\cL^{(j)}$.
The parameters are those of Section~\ref{sec:reg}:
\[
K=\varepsilon^{-2\eta},\qquad\Delta=\varepsilon^{2/3-10\eta},\qquad a_0=\tfrac13+6\eta .
\]
The first lemma locates the starting points of optimisers and geodesics; it has no counterpart in Section~\ref{sec:reg}, where all paths start at the root.

\begin{lemma}\label{lem:start}
The following hold for $B$ and a landscape $\cL$ on $[-\tau,0]$, with $R = R(\cL)$.
\begin{enumerate}
\item[(i)] There is a constant $C$ such that every optimiser $(\bx^*,\pi)$ for $X^y$ satisfies $\sup_{s \in [-\tau,0]} \|\pi(s)\| \le C(1+R+R_B)^2$.
\item[(ii)] There is $\varepsilon_0 > 0$ such that the following holds if $\varepsilon < \varepsilon_0$, $R \le \varepsilon^{-\eta}$ and $R_B \le \varepsilon^{-\eta}$. Let $m \in \{1,k\}$, $r \in [t_1,0]$ and $\bz \in \R^m_\le$ with $\|\bz\|_\infty \le K$.
Then every maximiser $\bx^*$ in \eqref{eq:fh} satisfies $\|\bx^* - \bz\| \le (r+\tau)^{1/2}\varepsilon^{-3\eta/2}$.
\end{enumerate}
\end{lemma}

\begin{proof}
Let $\bx^*$ be a maximiser in \eqref{eq:fh} for $(\bz,r)$, and put $T' = r+\tau$ and $d = \|\bx^*-\bz\|$. The value at $\bx^*$ of the function maximised in \eqref{eq:fh} is at least its value at $\bz$. By Lemma~\ref{lem:setup}(i) and the first bound this gives
\begin{equation} \label{eq:startbound}
\frac{d^2}{T'} \le k^2 R_B \big[(1+\|\bx^*\|_\infty)^{3/4} + (1+\|\bz\|_\infty)^{3/4}\big] + R\,\big[G(\bx^*,\bz,-\tau,r)^\eta + G(\bz,\bz,-\tau,r)^\eta\big]\,T'^{1/3},
\end{equation}
where $G(\bx,\bz,-\tau,r) = (1 + (\|\bx\|_1 + \|\bz\|_1)/T'^{2/3})(1+|\log T'|)$.

(i) Take $\bz = y^k$ and $r=0$. Then $\|\bx^*\|_\infty \le |y| + d$ and both values of $G$ are at most $C(1+d)$, so \eqref{eq:startbound} gives $d^2 \le C(R+R_B)(1+d)^{3/4}$ and hence $d \le C(1+R+R_B)$.
By the transversal bound with the times $(-\tau,s,0)$, the optimiser deviates from its linear interpolation by at most $cR\,G(\bx^*,y^k,-\tau,0)^\eta \tau^{2/3} \le CR(1+d)$. So $\sup_s \|\pi(s)\| \le \|\bx^*\| + \|y^k\| + CR(1+d) \le C(1+R+R_B)^2$.

(ii) Here $T' \ge \varepsilon$, $\|\bz\|_1 \le kK$, $\|\bx^*\|_\infty \le K + d$ and $\|\bx^*\|_1 \le kK + \sqrt k\, d$. For small $\varepsilon$ both values of $G$ are at most $\varepsilon^{-1}(1+d)$, so the right-hand side of \eqref{eq:startbound} is at most
\[
2k^2\varepsilon^{-\eta}(1+K+d)^{3/4} + 2\tau^{1/3}\varepsilon^{-2\eta}(1+d)^\eta .
\]
If $d \ge K$, this is at most $C\varepsilon^{-2\eta}d^{3/4}$, so $d^{5/4} \le C\varepsilon^{-2\eta}$, which contradicts $d \ge K = \varepsilon^{-2\eta}$ for small $\varepsilon$. So $d < K$, and then the displayed quantity is at most $C\varepsilon^{-5\eta/2}$. Hence $d^2 \le C T'\varepsilon^{-5\eta/2} \le T'\varepsilon^{-3\eta}$ for small $\varepsilon$.
\end{proof}

\begin{lemma}\label{lem:reg-st}
There is $\varepsilon_0>0$ such that for $\varepsilon<\varepsilon_0$ the following hold for $B$ and a landscape $\cL$ on $[-\tau,0]$ with $R(\cL)\le\varepsilon^{-\eta}$ and $R_B \le \varepsilon^{-\eta}$.
\begin{enumerate}
\item[(i)] Every optimiser $(\bx^*,\pi)$ for $X^y$ satisfies $\sup_s\|\pi(s)\|\le K$ and $\|\pi(t_j)-\pi(t_{j-1})\|\le\Delta/4$ for all $1 \le j \le n$.
\item[(ii)] Let $t_j + \tau\ge\varepsilon^{a_0}$ and $|v|\le K$. Let $x^*$ be a maximiser of $x \mapsto B_1(x) + \cL(x,-\tau;v,t_j)$ and $g$ a geodesic from $(x^*,-\tau)$ to $(v,t_j)$. Then $|g(s)-v|\le3\Delta/8$ for all $s\in[t_{j-1},t_j]$.
\end{enumerate}
\end{lemma}

\begin{proof}
Write $R=R(\cL)$. We follow the proof of Lemma~\ref{lem:reg}, on the time interval $[-\tau,0]$, and indicate only what changes.

(i) For small $\varepsilon$ we have $|y| \le K$, so Lemma~\ref{lem:start}(ii) with $\bz = y^k$ and $r=0$ gives $\|\bx^* - y^k\| \le \tau^{1/2}\varepsilon^{-3\eta/2}$. The optimiser $\pi$ runs from $(\bx^*,-\tau)$ to $(y^k,0)$.
By the transversal bound with the times $(-\tau,s,0)$, in which now $G \le C(1+\|\bx^*\|_1) \le C\varepsilon^{-3\eta/2}$, we get $\sup_s\|\pi(s)\|\le C\varepsilon^{-3\eta/2}\le K$.
The bound on the second differences of $\pi$ and the application of Lemma~\ref{lem:modulus} are as in the proof of Lemma~\ref{lem:reg}(i).

(ii) Put $D=t_j+\tau$. By Lemma~\ref{lem:start}(ii) with $m=1$, $|x^*-v|\le D^{1/2}\varepsilon^{-3\eta/2}$, so $|x^*|\le2K$ for small $\varepsilon$. After shifting time by $\tau$, the estimate in the proof of Lemma~\ref{lem:reg}(ii) applies with $x=x^*$ and gives $\sup_{[t_{j-1},t_j]}|g-v|\le3\Delta/8$.
\end{proof}

\begin{lemma}[A priori bound]\label{lem:apriori-st}
For every $q<\infty$ there is $C_q$ with $\|(X^y-X^{y,(j)})_+\|_{L^q}\le C_q\,\varepsilon^{1/3-2\eta}$ for all $1 \le j \le n$ and all $\varepsilon\le\tau/4$.
\end{lemma}

\begin{proof}
We follow the proof of Lemma~\ref{lem:apriori}. Let $(\bx^*,\pi)$ be an optimiser for $X^y$ and $\bu=\pi(t_{j-1})$, $\bv=\pi(t_j)$, so that $\bu=\bx^*$ if $j=1$ and $\bv=y^k$ if $j=n$.
By Lemma~\ref{lem:optimiser} for $\cL$, and by Lemma~\ref{lem:setup}(ii) for $\cL^{(j)}$ with Lemma~\ref{lem:resample-st}(ii),
\[
X^y-X^{y,(j)}\le\cL(\bu,t_{j-1};\bv,t_j)-\cL^{(j)}(\bu,t_{j-1};\bv,t_j) \le (R+R_{(j)})\,G^\eta\varepsilon^{1/3}
\]
by the first bound for $\cL$ and for $\cL^{(j)}$. Here $G=G(\bu,\bv,t_{j-1},t_j)\le(1+2k\sup\|\pi\|\varepsilon^{-2/3})(1+\tau/\varepsilon)(1+|\log\varepsilon|)$ and $\sup\|\pi\|\le C(1+R+R_B)^2$ by Lemma~\ref{lem:start}(i).
So $(X^y-X^{y,(j)})_+\le C(R+R_{(j)})(1+R+R_B)^{2\eta}\varepsilon^{1/3-2\eta}$, and $R$, $R_{(j)}$, $R_B$ have exponential tails.
\end{proof}

\subsection{The lower lines}

\begin{lemma}\label{lem:lower}
$\E(X - X^{(\beta)})^2 \to 0$ as $\tau \to \infty$.
\end{lemma}

Here $X = \cW_k(y^k,0)$ does not depend on $\tau$, while $B$, $\beta'$ and hence $X^{(\beta)}$ do; $X^{(\beta)}$ does not depend on $\varepsilon$.

\begin{proof}
Let $\mathcal Z_\tau$ be the $\sigma$-field of the landscape on $[-\tau,0]$. Given $B_1$ and $\mathcal Z_\tau$, the lower lines $\beta,\beta'$ are independent copies, so the same holds for $X$ and $X^{(\beta)}$. Hence
\[
\tfrac12\,\E(X-X^{(\beta)})^2=\E\Var(X\mid B_1,\mathcal Z_\tau)\le\E\Var(X\mid\mathcal Z_\tau).
\]
By (B2), $X\in L^2$, and by (B1), $X$ is measurable with respect to $\bigvee_{n\ge1}\mathcal Z_n$. Thus the right-hand side decreases to zero by $L^2$ martingale convergence.
\end{proof}

\subsection{The theorem}

\begin{theorem}\label{thm:cond-st}
Let $0<\eta\le1/54$ and $\tau > 0$. There is $C = C_{k,y,\tau}$ such that for all small $\varepsilon = \tau/n$, with $\cG = \cG_{\varepsilon,\tau}$,
\[
\E\Var(X\mid\cG)\le \tfrac12\,\E(X - X^{(\beta)})^2 + C\varepsilon^{2\eta}.
\]
\end{theorem}

\begin{proof}
By Lemma~\ref{lem:resample-st}(iii) it suffices to show that $\sum_j \E(X-X^{(j)})^2 \le C\varepsilon^{2\eta}$. Now
\[
(X - X^{(j)})^2 \le 2(X^y - X^{y,(j)})^2 + 2(X^0 - X^{0,(j)})^2, \qquad \E(X^y - X^{y,(j)})^2 = 2\,\E(X^y - X^{y,(j)})_+^2,
\]
the second because the pair $(X^y,X^{y,(j)})$ is exchangeable by Lemma~\ref{lem:resample-st}(i).
So it suffices to show, for every endpoint $y$, that
\begin{equation} \label{eq:stripsum}
\sum_{j=1}^n \E(X^y-X^{y,(j)})_+^2 \le C\varepsilon^{2\eta}.
\end{equation}
This is proved as the corresponding bound in the proof of Theorem~\ref{thm:cond}, with the following changes. Let $\mathcal J$ be the set of $j$ with $t_{j-1} + \tau\ge\varepsilon^{a_0}$ and $|t_j|\ge\varepsilon^{a_0}$, and put $\rho_j=|t_j|$.
The strips $j \notin \mathcal J$ are treated by Lemma~\ref{lem:apriori-st}. For $j\in\mathcal J$, so that $1<j<n$, let $\Gamma_j$ be the event that $R$, $R_{(j)}$ and $R_B$ are at most $\varepsilon^{-\eta}$
and that neither $\mathsf{Close}(t_{j-1},\Delta)$ nor $\mathsf{Close}(t_j,\Delta)$ occurs, these events being defined for the endpoint $y$. We claim that $X^y\le X^{y,(j)}$ almost surely on $\Gamma_j$.

Let $(\bx^*,\pi)$ be an optimiser for $X^y$ and $\bu=\pi(t_{j-1})$, $\bv=\pi(t_j)$. By Lemma~\ref{lem:reg-st}(i) for $\cL$, $|v_i|\le K$ and $|u_i-v_i|\le\Delta/4$. As noted at the beginning of Section~\ref{sec:beadestimate}, $\bv$ is a maximiser of $F_{t_j}$ and $\bu$ is a maximiser of $F_{t_{j-1}}$.
Since $\mathsf{Close}(t_j,\Delta)$ does not occur, Lemma~\ref{lem:close}(a) gives $v_{p+1} - v_p > \Delta$ for all $p$. For each $i$ let $x_i^*$ be a maximiser of $x \mapsto B_1(x) + \cL^{(j)}(x,-\tau;v_i,t_j)$, which exists by Lemma~\ref{lem:setup}(i), and $g_i$ a geodesic of $\cL^{(j)}$ from $(x_i^*,-\tau)$ to $(v_i,t_j)$.
By Lemma~\ref{lem:reg-st}(ii) for $\cL^{(j)}$, $|g_i(s)-v_i|\le3\Delta/8$ on $[t_{j-1},t_j]$. Since the $v_i$ are more than $\Delta$ apart, the restrictions of the $g_i$ to the strip are pairwise disjoint, and by Lemma~\ref{lem:strippath} they satisfy \eqref{eq:fulllength}.
Lemma~\ref{lem:key-st} gives $X^y-X^{y,(j)}\le m_k(\bu';t_{j-1})-m_k(\bu;t_{j-1})$ with $|u_i'-u_i|\le3\Delta/8+\Delta/4<\Delta$. Since $\mathsf{Close}(t_{j-1},\Delta)$ does not occur, Lemma~\ref{lem:close}(b) shows that the right-hand side is at most $0$.

By Proposition~\ref{prop:close} at the times $t_{j-1}$ and $t_j$, where $|t_{j-1}| \ge \rho_j$, and the tails of $R$ and $R_B$, we have $\PP(\Gamma_j^c)\le3C(\Delta\cdot\rho_j^{-2/3})^{1-\eta}$ for small $\varepsilon$.
From here the application of H\"older's inequality and the summation over $j$ are those of the proof of Theorem~\ref{thm:cond}, and give \eqref{eq:stripsum}.
\end{proof}

\begin{proof}[Proof of Theorem~\ref{thm:ensemble}]
By Section~\ref{sec:setup} it suffices to prove \eqref{eq:goal-st} for $k \ge 2$. Fix $\eta = 1/54$. For every $\tau>0$ and every small $\varepsilon = \tau/n$ we have $\cG_{\varepsilon,\tau}\subset\cF^W_0$, so by Theorem~\ref{thm:cond-st},
\[
\E\Var(X\mid\cF^W_0)\le\E\Var(X\mid\cG_{\varepsilon,\tau})\le \tfrac12\,\E(X - X^{(\beta)})^2 + C_{k,y,\tau}\,\varepsilon^{2\eta}.
\]
Letting $\varepsilon \to 0$ gives $\E\Var(X\mid\cF^W_0)\le \tfrac12\,\E(X - X^{(\beta)})^2$ for every $\tau > 0$, and letting $\tau \to \infty$ gives $\E\Var(X\mid\cF^W_0) = 0$ by Lemma~\ref{lem:lower}. Hence $X = X_k(y)$ is $\cF^W_0$-measurable.
Intersect the full-probability events for all $k$ and rational $y$. Continuity recovers each partial sum $\sum_{i \le k}\fB_{0,i}$ at every $y$, and successive differences recover the lines as random elements of the space of continuous functions.
\end{proof}

\section{Proofs of Theorems~\ref{thm:nwstrip}, \ref{thm:landscape} and \ref{thm:strip} and of Corollary~\ref{cor:Brownian}} \label{sec:consequences}

\subsection{Proof of Theorem~\ref{thm:landscape}}
Let $T \in \R$. For points $p = (x,t)$ and $p' = (x',t')$ with $t,t' \le T$, (W) gives $W(p) - W(p') = \lim_{s \to -\infty} [\cL(0,s;x,t) - \cL(0,s;x',t')]$, which is measurable with respect to $\cL$ on times in $(-\infty,T]$.
So $\cF^W_T \subset \sigma(\cL(x,s;y,t): s<t \le T)$. Conversely, $\fB_T$ is $\cF^W_T$-measurable by Theorem~\ref{thm:ensemble}, and $\cL$ restricted to times in $(-\infty,T]$ is a measurable function of $\fB_T$ by (B2) at time $T$. This proves the first statement.

For the second, the first statement shows that $\cL(x,s;y,t)$ is measurable with respect to $\cF^W_t \subset \sigma(W(p): p \in \R^2)$ for every $(x,s;y,t) \in \R^4_\uparrow$, and conversely $W$ is a measurable function of $\cL$ by (W). \qed

\subsection{Proof of Theorem~\ref{thm:strip}}
We use the following conditional version of \cite[Lemma~6.11]{DV24}.

\begin{lemma} \label{lem:removepast}
Let $Y$ and $Z$ be independent random elements of Polish spaces, $w$ a measurable function of $Y$, and $\mathcal{C}$ a $\sigma$-field with $\sigma(w) \subset \mathcal{C} \subset \sigma(w,Z)$. If $Z$ is measurable with respect to $\sigma(Y) \vee \mathcal{C}$, then $Z$ is measurable with respect to $\mathcal{C}$.
\end{lemma}

\begin{proof}
Let $f,g$ be bounded measurable functions and let $a$ be a bounded $\mathcal{C}$-measurable variable, so that $a = a(w,Z)$. Since $Z$ is independent of $Y$ and $w$ is a function of $Y$,
$\E[g(Y) \mid w,Z] = \gamma(w)$, where $\gamma(w) = \E[g(Y) \mid w]$. Therefore $\E[f(Z)g(Y)a] = \E[f(Z)\,a\,\gamma(w)]$. As $\gamma(w)$ is $\mathcal{C}$-measurable, this says
$\E[f(Z)g(Y) \mid \mathcal{C}] = \gamma(w)\,\E[f(Z) \mid \mathcal{C}]$, and with $f=1$ it says $\E[g(Y) \mid \mathcal{C}] = \gamma(w)$. So $Y$ and $Z$ are conditionally independent given $\mathcal{C}$, and hence
$\E[f(Z) \mid \sigma(Y) \vee \mathcal{C}] = \E[f(Z) \mid \mathcal{C}]$. By assumption, the left-hand side is $f(Z)$.
\end{proof}

Let $S<T$. Let $Y$ be the restriction of $\cL$ to times in $(-\infty,S]$ and $Z$ the restriction of $\cL$ to times $S \le s < t \le T$, regarded as random elements of Polish spaces; they are independent by (I1). Let
\[
w = W(\cdot,S) - W(0,S), \qquad \mathcal{C} = \sigma \big( W(p) - W(p') : p,p' \in \R \times [S,T] \big).
\]
By (W), $w$ is a measurable function of $Y$, and clearly $\sigma(w) \subset \mathcal{C}$. By \eqref{eqn:Wevolution}, $W(x,t) - W(0,S) = \max_z [w(z) + \cL(z,S;x,t)]$ for $t \in (S,T]$, so $\mathcal{C} \subset \sigma(w,Z)$.
An increment $W(p) - W(p')$ with $p,p' \in \R \times (-\infty,T]$ is a sum of at most two increments, each over $\R \times (-\infty,S]$ or over $\R \times [S,T]$, obtained by passing through the point $(0,S)$, and increments over $\R \times (-\infty,S]$ are functions of $Y$.
So $\cF^W_T \subset \sigma(Y) \vee \mathcal{C}$, and $Z$ is $\cF^W_T$-measurable by Theorem~\ref{thm:landscape}. By Lemma~\ref{lem:removepast}, $Z$ is $\mathcal{C}$-measurable, which is the inclusion in the theorem.
It follows that $\mathcal{C} = \sigma(w) \vee \sigma(Z)$, and $w$ is independent of $Z$ because it is a function of $Y$. \qed

\subsection{Proof of Theorem~\ref{thm:nwstrip}} \label{sec:nwstrip}
The argument is that of Theorem~\ref{thm:strip}, with the following changes. Let $0<S<T$. Now $Y$ is the restriction of $\cL$ to times $0 \le s<t \le S$, while $Z$ is as before,
\[
w = \mathfrak{h}^{nw}(\cdot,S) - \mathfrak{h}^{nw}(0,S), \qquad \mathcal{C} = \sigma \big( \mathfrak{h}^{nw}(p) - \mathfrak{h}^{nw}(p') : p,p' \in \R \times [S,T] \big),
\]
and $\cF^{nw}_T$ and Theorem~\ref{thm:main} take the place of $\cF^W_T$ and Theorem~\ref{thm:landscape}.
The inclusion $\mathcal{C} \subset \sigma(w,Z)$ holds because $\mathfrak{h}^{nw}(x,t) - \mathfrak{h}^{nw}(0,S) = \max_z [w(z) + \cL(z,S;x,t)]$ for $t \in (S,T]$, by metric composition (I1).
The inclusion $\cF^{nw}_T \subset \sigma(Y) \vee \mathcal{C}$ holds because $\mathfrak{h}^{nw}(x,t)$ is a function of $Y$ for $t \le S$, and for $t \in (S,T]$ it is the sum of $\mathfrak{h}^{nw}(0,S)$, a function of $Y$, and an increment over $\R \times [S,T]$.
The rest is unchanged. \qed


\subsection{Proof of Corollary~\ref{cor:Brownian}}
Apply Theorem~\ref{thm:strip} with $S=0$ and $T=\tau$, and let $Z$ be the restriction of $\cL$ to times $0 \le s<t \le \tau$ and $w_0 = W(\cdot,0) - W(0,0) = W(\cdot,0)$. For a continuous function $b$ on $\R$ of at most linear growth define
\[
\mathcal{V}(b,Z)(x,t) = \sup_{z \in \R}\, \big[ b(z) + Z(z,0;x,t) \big], \qquad x \in \R,\ 0<t \le \tau .
\]
By \eqref{eqn:Wevolution}, $\mathcal{V}(w_0,Z)(x,t) = W(x,t)$ for $0<t\le\tau$, so the increments of $W$ over $\R \times [0,\tau]$ are functions of the pair $(w_0,\mathcal{V}(w_0,Z))$. By Theorem~\ref{thm:strip} and the Doob--Dynkin lemma there is a measurable map $\Psi$ such that
\[
Z = \Psi\big(w_0, \mathcal{V}(w_0,Z)\big) \quad \text{almost surely}.
\]
This is a property of the law of the pair $(w_0,Z)$. Now $w_0 = \fB_{0,1}$ is a Brownian motion with diffusion coefficient $2$ by (B2), and it is a function of $\cL$ on times in $(-\infty,0]$, hence independent of $Z$. So $(w_0,Z) \eqd (b,Z)$, and therefore
$Z = \Psi(b,\mathcal{V}(b,Z))$ almost surely. By \eqref{eqn:variationalrepresentation}, $\mathcal{V}(b,Z)(x,t) = \fh(x,t;b)$ for $0<t\le\tau$.
So $Z$ is a measurable function of $b$ and of $\fh(x,t;b)$, $x \in \R$, $0<t\le\tau$.

Finally, $b$ is itself a function of the KPZ fixed point evolution $\fh(\cdot\,;b)$. Since $W$ is continuous by (W), almost surely $\mathcal{V}(w_0,Z)(x,1/n) = W(x,1/n) \to w_0(x)$ for all $x$.
This is again a property of the law of the pair, so almost surely $\fh(x,1/n;b) \to b(x)$ for all rational $x$, which determines the continuous function $b$. \qed

\section*{Acknowledgements}
The author sincerely thanks B\'alint Vir\'ag for discussions on the subject of this paper
and for his encouragement in pursuing this project. The paper arose out of a years-long discussion
that B\'alint and the author have had on the subject, and it is a pleasure to thank him for sharing his thoughts.

\section*{AI usage declaration}
The article was written with the help of Claude Fable 5.2 acting like a coauthor.
It helped carry out several technical proofs, checked the correctness of our arguments,
and performed a literature search. The author takes responsibility for the validity of proofs and the clarity of exposition.

\end{document}